\documentclass[reqno]{amsart}
\usepackage{amsmath, amssymb, amsthm, fancyhdr, verbatim, graphicx}
\usepackage{enumerate}
\usepackage[all]{xy}
\usepackage[dvipsnames]{xcolor}
\usepackage{mathrsfs}
\usepackage{tikz-cd}
\usepackage{framed}
\usepackage[hidelinks, pagebackref]{hyperref}
\usepackage[capitalise]{cleveref}
\hypersetup{colorlinks=true, linkcolor=magenta,citecolor=cyan}
\usepackage[titletoc]{appendix}
\usepackage{bbm}
\usepackage{lipsum}
\usepackage{adjustbox}
\usepackage{mathfyz}
\usepackage{mathzyw}
\usepackage{envi}
\usepackage{stmaryrd}
\usepackage{leftindex}
\usepackage[english]{babel}
\usepackage{array} 

\usepackage[foot]{amsaddr}

\numberwithin{equation}{section}

\makeatletter
\def\th@remark{%
  \thm@headfont{\bfseries}%
  \normalfont
  \thm@preskip \thm@preskip 
  \thm@postskip\thm@preskip
}
\def\imod#1{\allowbreak\mkern5mu({\operator@font mod}\,\,#1)}
\makeatother

\title[Number of Generators]{Number of Generators of Tensor Powers and Other Operations on Modules}

\author{Uriya First$^*$}
\address{$^*$Department of Mathematics, University of Haifa
}
\email{ufirst@univ.haifa.ac.il}

\author{Mitchell Lee}

\author{Liam May$^\dagger$}
\address{$^\dagger$Department of Mathematics, Massachusetts Institute of Technology
}
\email{liammay2@mit.edu}

\author{Nikola Spirovski$^\dagger$}
\email{nikola28@mit.edu}

\DeclareMathOperator{\Par}{Par} 
\DeclareMathOperator{\Kdim}{Kdim} 
\DeclareMathOperator{\Pf}{Pf} 
\DeclareMathOperator{\Skew}{Skew} 

\newcommand{\proj}[1]{{\cal P}({#1})} 
\newcommand{\vecsp}[1][]{{\mathsf{Vec}}_{#1}} 
\newcommand{\VB}{{\mathsf{VB}}} 

\newcommand{\vphi}{\varphi}
\newcommand{\calO}{{\mathcal O}}
\newcommand{\calM}{{\mathcal M}}

\newcommand{\partof}{\dashv} 

\makeatletter
\NewDocumentCommand{\extp}{e{^}}{%
  \mathop{\mathpalette\extp@{#1}}\nolimits
}
\NewDocumentCommand{\extp@}{mm}{%
  \bigwedge\nolimits\IfValueT{#2}{^{\extp@@{#1}#2}}%
  \IfValueT{#1}{\kern-2\scriptspace\nonscript\kern2\scriptspace}%
}
\newcommand{\extp@@}[1]{%
  \mkern
    \ifx#1\displaystyle-1.8\else
    \ifx#1\textstyle-1\else
    \ifx#1\scriptstyle-1\else
    -0.5\fi\fi\fi
  \thinmuskip
}
\makeatletter

\begin{document}

\begin{abstract}
A result of Swan says that if a rank-$1$ projective module can be generated
by $r$ elements, then so are all of its tensor powers.
We study how more general functors $S$ affect the number
of generators when applied to projective modules $P$ of rank $n$ that are generated by $n+t$ elements.
When the base ring contains an infinite field, we find the best-possible upper bound on the number of generators of $S(P)$ for all $n$, $t$ and \emph{polynomial} functors $S$.
For example, $P^{\otimes k}$ (resp.\ $P^{\oplus k}$, $S^k P$, $\extp^2 P$)
can be generated by $n^k+nt$ (resp.\ $nk+t\min\{n,k\}$, ${n+k-1\choose k}+nt$, ${n\choose 2}+2\lfloor \frac{n}{2} \rfloor t$) elements, and this cannot be improved in general if $k\geq 2$.
We also establish partial results for   operations on several projective modules, 
each having a prescribed rank and number of generators,
and in particular find the optimal upper
bound on the number of generators of direct sum and tensor product of different projective modules. 

The optimality of our upper bounds is shown using the theory of symmetric functions and its relation to
Chow rings of  Grassmannians.
We introduce a logarithmic plethysm operation on symmetric polynomials and reduce
the optimality of   our upper bounds to computing some coefficients in the Schur-basis expansion
of such logarithmic plethysms. We determine the entire Schur-basis expansion in special cases,
and in general, relate the relevant coefficients to the degree of certain complex projective varieties,
which generalize classical determinantal varieties.
\end{abstract}

\maketitle

\vspace{-0.9cm}

\tableofcontents

\vspace{-0.9cm}

\section{Introduction}\label{sec:intro}

Throughout, let $R$ be a (commutative, unital) ring, and let $P$
be a projective $R$-module of finite rank $n$. We denote
by $\gen(P)$ the smallest $m\in \Z_{\geq 0}$ such that $P$  can be generated by $m$ elements.

The starting point of this paper is a result of Swan which, for a rank-$1$ projective
$R$-module $L$,
bounds the number of generators of $L^{\otimes k}$ in terms of $\gen(L)$.

\begin{prop}[Swan {\cite[Lm.~3.4]{Bloch1989_zero_cycles_num_generators}}]
	\label{PR:Swans_trick}
	Let $L$ be a rank-$1$ projective module over  $R$. If $\gen(L)\leq r $, then $\gen(L^{\otimes k})\leq r$.
\end{prop}

This significantly improves the naive upper bound $\gen(L^{\otimes k})\leq r^k$.
We recall the proof of Proposition~\ref{PR:Swans_trick} in Section~\ref{sec:num-of-gens},
and also show that it cannot be improved in general,
that is, for every $r,k\in\NN$, there   is a ring $R$ and a rank-$1$ projective $R$-module 
$L$ with $\gen(L)\leq r$ such that
$\gen(L^{\otimes k})=r$ (Example~\ref{EX:Swans-trick-optimal}).

Swan's result raises the question of how tensor power and other operations, e.g.,
$k$-fold direct sum, exterior power, and symmetric power, 
affect
the number of generators when applied to  a projective module 
of fixed rank  
and number of generators. 
This work is a systematic study of this problem.
In particular, we find optimal upper bounds on the number of generators
for all \emph{polynomial} functors, provided the base ring $R$ contains
an infinite field.

\subsection{Main Results} 
\label{subsec:main-results}

Let
$\VB_n$ be the category whose objects are rank-$n$ vector bundles over schemes 
and whose
morphisms are specializations; see \S\ref{subsec:VBn-dfn} for a precise definition. 
We consider functors $S:\VB_n\to \VB_N$ that are compatible with
the forgetful functors from
$\VB_n$ and $\VB_N$ to schemes.
Since rank-$n$ vector bundles over $\Spec R$  are equivalent to rank-$n$
projective $R$-modules,
what this means in practice is that for every ring $R$, the functor $S$ takes  rank-$n$ projective     
$R$-modules to rank-$N$ projective $R$-modules and is compatible 
with base-change of the ring $R$. Furthermore, $S$ is only required to be
defined on isomorphisms of rank-$n$ projective modules.
By applying $S$ to the $\ZZ$-module $\ZZ^n$ and its automorphisms, 
we see that  $S$ gives rise to a morphism of $\ZZ$-group 
schemes $\rho_S:\GL_n\to \GL_N$. We say that $S:\VB_n\to \VB_N$ is \emph{polynomial} 
if $\rho_S$ extends to a morphism $\Mat_{n\times n}\to \Mat_{N\times N}$,
where $\Mat_{n\times n}$ is the affine space of $n\times n $ matrices over $\ZZ$.
For example, tensor power, exterior power, symmetric power, and all Schur
functors\footnote{
	Here, a Schur functor means a finite direct sum of Schur functors associated
	to partitions.
}  are polynomial in this sense, whereas taking duals is not.
Note that $S^0$ --- the $0$th symmetric power functor ---
takes every $R$-module $P$ to $R$ and every $R$-homomorphism to $\id_R$.

Our main result is:

\begin{thm}\label{TH:main}
	Let $S:\VB_n\to \VB_N$ be a polynomial functor,
	and let $P$ be a rank-$n$ projective module over a ring $R$ containing a field $K$ with
	at least $ \lfloor\frac{n+t}{2}\rfloor-1$ elements ($t\in \ZZ_{\geq 0}$).
	If $\gen(P)\leq n+t$, then
	\begin{equation}\label{EQ:main-upper-bound}
	\gen(SP)\leq 
	N+\begin{cases}
	kt & \text{$S\cong \id^{\oplus k}\oplus (S^0)^{\oplus r}$, $0\leq k<n$, $r\in\ZZ_{\geq0}$} \\
	(n-1)t & \text{$S\cong \extp^2\oplus (S^0)^{\oplus r}$, $n\geq 3$ is odd, $r\in \ZZ_{\geq 0}$} \\
	(n-1)t & \text{$S\cong \extp^{n-1}\oplus (S^0)^{\oplus r}$,  $n\geq 4$, $r\in \ZZ_{\geq 0}$} \\
	nt & \text{otherwise}.	
	\end{cases}
	\end{equation}
	Moreover, for all $S$, $n$, $t$ and $K$ as above, there are examples
	of $R$ and $P$ for which   equality holds. In these examples, 
	$R$ can be taken to be smooth over $K$.\footnote{
		See Proposition~\ref{PR:poly-char-dir-sum-and-ext-power} for a simple
		way to tell if $S$ is naturally isomorphic
		to $  \id^{\oplus k}\oplus (S^0)^{\oplus r}$,
		$  \extp^2\oplus (S^0)^{\oplus r}$, or
		$  \extp^{n-1}\oplus (S^0)^{\oplus r}$.
	}
\end{thm}

For example, given $k\geq 2$, the theorem implies that 
\begin{align*}
& \gen(P^{\otimes k})\leq n^k+nt, & & 
\gen(S^k P)\leq {\textstyle{n+k-1\choose k}}+nt, 
\\
& 
\gen(P^{\oplus k})\leq nk+t\min\{n,k\},
& &
\gen(\textstyle{\extp^{2}} P )\leq {\textstyle{n\choose 2}}+\textstyle{2\lfloor \frac{n}{2}\rfloor} t,
\end{align*}
and that all these  
are optimal. This should be compared with the corresponding naive upper bounds, which are $(n+t)^k$, ${n+t+k-1\choose k}$, $k(n+t)$, and  ${n+t\choose 2}$, respectively.

The assumption on $|K|$ in Theorem~\ref{TH:main} is needed
only for the case  $S\cong \extp^2\oplus (S^0)^{\oplus r}$, and only for the upper bound statement.
Moreover, the upper-bound part of the theorem also applies to rank-$n$
vector bundles generated by $n+t$ global sections, provided the base
scheme $X$ is over an infinite field; see \S\ref{subsec:proof-of-main}. 
We conjecture that the assumption 
that $R$ or $X$ is over a sufficiently large field can be removed (Conjecture~\ref{CJ:basic_bound_general}),
and offer some evidence of this in 
Theorems~\ref{thm:UB_DirectSum}, \ref{thm:UB_EXT_n}, \ref{thm:UB_EXT_2}.

We also consider operations on several projective modules, each having a prescribed rank and number
of generators.
In more detail,
let  $P_1,\dots,P_r$ be projective modules over $R$
with $\rank(P_i)=n_i$ and $\gen(P_i)\leq n_i+t_i$ for all $i=1,\dots,r$. 
Similarly to our setting with one projective module,
we consider functors taking $r$-tuples of projective modules (over the same ring) with ranks $ n_1,\dots,n_r $
to a rank-$N$ projective module, and which are compatible with base-change; see \S\ref{subsec:VBn-dfn} for a rigorous
definition.
When $R$ contains a field, we show in Theorem~\ref{TH:basic_bound}
that every such functor $S$ satisfies 
\begin{equation}\label{EQ:basic-bound-family-intro}
\gen S(P_1,\dots,P_r)\leq N+n_1t_1+\dots + n_rt_r,
\end{equation}
and that this upper bound is optimal for `most' \emph{polynomial} functors (Corollary~\ref{CR:lower-bound-for-n-essential}, Proposition~\ref{PR:n-essen-crit-multi}). 
This is also true for globally generated vector bundles over a scheme $X$, provided that $X$ is over an infinite field,
and $S$ takes globally generated vector bundles to globally generated vector bundles.

We do not attempt to find the optimal upper bounds on $\gen S(P_1,\dots,P_r)$ for a general $S$
like we do in the case $r=1$, 
but we do resolve the cases where $S$
is the direct sum functor or the tensor product functor. In the former case,
as one may expect,
the naive upper
bound $\gen(P_1\oplus \dots\oplus P_r)\leq \sum_{i=1}^r(n_i+t_i)$ (which is often better than \eqref{EQ:basic-bound-family-intro}) 
cannot be improved in general
(Proposition~\ref{PR:dir-sum-diff}).
The case of tensor product is   the following theorem.

\begin{thm}\label{TH:main-tensor}
	Let $n_1\leq \dots \leq n_r$ ($r\geq 2$) be natural numbers
	and let $t_1,\dots,t_r\in \ZZ_{\geq 0}$.
	Suppose that $R$ contains a field, and let $P_1,\dots,P_r$ be projective modules over $R$
	with $\rank(P_i)=n_i$ and $\gen(P_i)\leq n_i+t_i$.
	Then
	\[\gen(P_1\otimes\dots \otimes P_r)\leq n_1\cdots n_r+\sum_{i=1}^{r-1} n_it_i+ t_r\min\{ n_1\cdots n_{r-1}, n_r\}.\]
	Moreover, for all $n_1,\dots,n_r,t_1,\dots,t_r$, there are examples of $R,P_1,\dots,P_r$
	for which equality holds. In these examples, $R$ can be taken to be smooth over any prescribed field.
\end{thm}

As before, Theorem~\ref{TH:main-tensor} is also true for globally generated vector bundles over a scheme over an infinite field. We conjecture that it is true over any scheme, and offer some evidence
in Theorem~\ref{TH:UB-tensor}.

\subsection{Proof Strategy for Theorem~\ref{TH:main} and Additional Results}

Fix integers $m\geq n\geq 1$  and put $t=m-n$.
There exists a \emph{generic $m$-generated  rank-$n$  projective module} $P_{n,m}$ over a ring $R_{n,m}$, which has the property
that any rank-$n$ projective module $P$ with $\gen(P)\leq m=n+t$ is a specialization of $P_{n,m}$. 
This construction goes back at least as far as \cite{Raynaud1965_universal_proj_module}, and
is recalled in \S\ref{subsec:generic_bun}.
Finding the optimal upper bound on $\gen S(P)$ when $\rank P=n$ and $\gen P\leq n+t$ 
amounts to finding   $\gen S(P_{n,m})$.

In order to upper-bound  $\gen S(P_{n,m})$, 
one can use a theorem of Forster \cite{Forster1964}, which says that a rank-$n$ projective module
over a noetherian ring of Krull dimension $d$ can be generated by $n+d$ elements.
When applied to $S(P_{n,m})$, it implies that $\gen S(P_{n,m})\leq N+2nt+1$, hence $\gen SP\leq N+2nt+1$
for general $P/R$ with 
$\rank P=n$ and $\gen(P)\leq n+t$  (Theorem~\ref{TH:basic_bound}(iii)).
However, when $R$ contains a field $K$, we can tensor $P_{n,m}/R_{n,m}$ with $K$
and use
a recent improvement of Forster's theorem by Asok--Opie--Shin--Syed \cite{Asok2026_efficient_generation_projective_modules_preprint}
to establish the better bound  
\[\gen S(P)\leq N+ nt, \] 
which is \eqref{EQ:basic-bound-family-intro} for $r=1$;
see  Theorem~\ref{TH:basic_bound}(ii).
In addition,
by replacing $P_{n,m}/R_{n,m}$ with the \emph{universal $(n+t)$-generated rank-$n$ vector bundle}
(see \S\ref{subsec:univ_bun})
and applying a folklore variant of Forster's bound for schemes of finite
type over an infinite field 
(e.g., \cite[Thm.~7.7]{First2024_highly_versal_tors}), we also show
that $\gen S(V)\leq N+nt$ for any rank-$n$ vector bundle $V/X$ generated by $n+t$ global sections,
provided that $X$ is over an infinite field and $S$ preserves the property
of being  globally generated; see
Theorem~\ref{TH:basic_bound}(i).

The upper bound $\gen S(P)\leq N+nt$, holding when $R$ contains a field, 
implies the upper bound of Theorem~\ref{TH:main} for almost all polynomial functors $S$. 
The remaining exceptional cases are dealt with directly, by   exhibiting an explicit generating
set for $S(P)$ in each case; see Section~\ref{sec:more-upper}. 
These constructions  
require mild assumptions on $R$, which are satisfied if $R$ contains a sufficiently large field,
or if a sufficiently large integer is invertible in $R$.

Let us move on to how we lower-bound $\gen S(P_{n,m})$ when $S:\VB_n\to \VB_N$ is \emph{polynomial}.
To that end, we fix a field $K$ and replace $R_{n,m}$ and $P_{n,m}$ with
$R_{n,m,K}:=R_{n,m}\otimes_{\Z} K$ and $P_{n,m,K}:=P_{n,m}\otimes_{\Z} K$.
After this change, $R_{n,m}$ is a smooth $K$-ring, and its Chow ring is well-defined.
For simplicity, assume henceforth that $S$ is a Schur functor $S^g$ associated to a Schur positive symmetric polynomial $g$ in $n$ variables $x_1,\dots,x_n$ (see \S\S\ref{subsec:Schur_functors}--\ref{subsec:multisim}).
This  means in particular that $S$ is defined for projective modules of any rank and any morphism between
them (not just isomorphisms as in \S\ref{subsec:main-results}).

We first show in Proposition~\ref{PR:Segre_obstruction} that Segre classes obstruct generation by too few elements.
Formally,  
for every rank-$N$ projective module $Q$ over a ring $R$ that is smooth over $K$,
if $s_r(Q)$ --- the $r$-th Segre class of $Q$ --- is nonzero in $\CH^r(\Spec R)$, then $\gen(Q)\geq N+r$. This obstruction seems to be known to experts, but appeared
in the literature only for line bundles, e.g., \cite[Cor.~3.16]{Murthy1994_zero_cycles_and_proj_modules} and \cite[Lm.~5.4]{First2024_torsors_versal_aff_var_preprint}. See \cite{Asok2026_efficient_generation_projective_modules_preprint} for other obstructions to generation 
of projective modules by few elements.

In order to apply the Segre-class obstruction to $Q=S^g(P_{n,m})$, 
we describe in Section~\ref{sec:plethysm}  
the Segre classes of $S^g(P)$ for a general rank-$n$ projective module $P$ over a $K$-smooth ring $R$.
This leads to studying a new \emph{logarithmic plethysm} operation as follows. 
Recall that for every symmetric polynomial
$f$  in countably many variables, one can attach to  $P$ a \emph{characteristic class}
$f(P)\in \CH^*(\Spec R)$ defined by substituting the Chern roots of $P$ into $f$.\footnote{
	The operation $(f,P)\mapsto f(P)$ is called \emph{Chern plethysm} in \cite{BilleyRhoadesTewari2021}.
	Here we follow the earlier sources  
	\cite{Edidin1997_char_classes},	
	\cite{Totaro1999_Chow_ring_of_class_space} 
	which call the classes
	$f(P)$ characteristic classes of $P$.
}
For example, the Segre class $s_m(P)$ is $h_m(P)$, where $h_m$ is the complete
symmetric homogeneous polynomial of degree $m$.
The expression $f(P)$ also makes sense when $f$ is a symmetric polynomial in  just $n=\rank P$ variables.
We show (Theorem~\ref{TH:Segre_classes_of_Schur_func}) that $f(S^g(P))=h(P)$,
where $h$ is a symmetric polynomial in $x_1,\dots,x_n$ obtained by writing $g $
as a sum of monomials $g=\sum_{i=1}^r x_1^{a_{i1}}\cdots x_n^{a_{in}}$
and substituting  the expressions   $\{a_{i1} x_1+\dots +a_{in} x_n\}_{i=1,\dots,r}$, which may
be thought of as logarithms of the monomials,
into $f$. We denote 
$h=f\{g \}$
and call the operation $(f,g)\mapsto f \{g\}$ \emph{logarithmic plethysm}.
(For comparison, the ordinary plethysm $f[g]$ is obtained by substituting the monomials
of $g$ into $f$.)
The observation that 
\[f(S^g(P))=(f\{g \})(P)\] 
appeared implicitly in the literature,
usually for specific $g$ and $f$, e.g., see \cite{Lascoux1978_Chern_classes_ten_prod},
\cite[Cor.~7.2]{Pragacz1996},
\cite{BilleyRhoadesTewari2021}, \cite[Dfn.~2.2]{Libman2024_comb_reps_Chern_plethysm}.

At this point,  we have reduced the statement $\gen S^g(P_{n,m})\geq N+r$ 
into showing that $(h_r\{g\})(P_{n,m})=s_r(S^gP_{n,m})\neq 0$ in $\CH^*(\Spec R_{n,m})$. The Chow ring of $R_{n,m}$ turns out to be
isomorphic to the Chow ring of $\Gr(n,m)_K$ --- the Grassmannian of $n$-spaces
in an $m$-space over $K$ --- and under this isomorphism, the characteristic classes
of $P_{n,m}$ are the corresponding classes of the dual of the tautological rank-$n$ vector bundle on $\Gr(n,m)_K$.
Using   the well-known description of $\CH^*(\Gr(n,m)_K)$ and our earlier observations,
we arrive at the following criterion:
For a symmetric polynomial $h$ in $x_1,\dots,x_n$ and a partition $\lambda$, let
$[s_\lambda]h$ denote the coefficient $\alpha_\lambda$
in the Schur-basis expansion $h=\sum_{\lambda:\ell(\lambda)\leq n}\alpha_\lambda s_\lambda(x_1,\dots,x_n)$.
Then $s_r(S^g P_{n,m})\neq 0$ if and only if there is a partition $\lambda\subseteq (t^n)$
with $[s_\lambda] h_r\{g\}\neq 0$ (Corollary~\ref{CR:char_class_of_univ_bun}),
and when this holds, we have $\gen S^g(P_{n,m})\geq N+r$ (Corollary~\ref{CR:pleth-supp-lower-bound}).

Now, all that remains
is determining the largest $r$ for which   $[s_\lambda] h_r\{g\} \neq 0$ 
for some $\lambda\subseteq (t^n)$.
(Since $h_r\{g\}$ is homogeneous of degree $r$, the largest such $r$ cannot exceed  $nt=|(t^n)|$.)
Unfortunately, like with   ordinary plethysm, finding the Schur-basis
expansion of $h_r\{g\}$ and other logarithmic plethysms is difficult in general; we   discuss
this in \S\ref{subsec:Schur-exp-into} below. What we do instead is showing in
Theorem~\ref{TH:lower-bound-for-n-essential}
that
if $S^g(\CC^n)$ contains a vector not in $\im(S^g(V)\to S^g(\CC^n))$
for all proper subspaces $V\subsetneq \CC^n$,\footnote{
	Here we use that $S^g$ is defined on projective modules of all ranks and morphisms between them.
}
then
the coefficient $[s_{(t^n)}] h_{tn}\{g\}$ is the degree of a certain irreducible complex projective variety $Z(S^g,n,m)$, hence positive. 
We call Schur functors satisfying the assumption on $S^g$ \emph{$n$-essential}.
Thus,   $\gen S^g(P_{n,m})\geq N+tn$ if $S^g$ is $n$-essential.
We 
classify the Schur functors that are \emph{not} $n$-essential in Theorem~\ref{TH:n-essential-classification}. They 
turn out to be the functors considered in the first three cases
of \eqref{EQ:main-upper-bound}, and this is how the equality part of Theorem~\ref{TH:main} is established in the fourth `otherwise' case.
In the remaining cases, the coefficient $[s_{(t^n)}] h_{tn}\{g\}$ is $0$,
but we can use algebraic manipulations to relate $[s_{(t^r)}] h_{tr}\{g\}$, for a suitable
$r$, to another coefficient     $[s_{(t^{r})}] h_{tr}\{\tilde{g}\}$,
which we know to be positive. See \S\ref{subsec:proof-of-main}.

When $S:\VB_n\to \VB_N$ is  a general polynomial functor that is not necessarily a Schur functor, one can still associate to $S$
a symmetric polynomial $g$ in $x_1,\dots,x_n$ such that $f(SP)=f\{g\}(P)$ for every
rank-$n$ projective module $P$ and symmetric polynomial $f$. 
Thus, we can replace $S$ with $S^g$ and carry our strategy to lower-bound 
$\gen S(P_{n,m})$ exactly as we did for $\gen S^g(P_{n,m})$.

\subsection{Schur Expansion of Logarithmic Plethysms and Determinantal Varieties}
\label{subsec:Schur-exp-into}

Our proof of Theorem~\ref{TH:main} motivates
the study of Schur-basis expansions of logarithmic plethysms, particularly
those of the form $h_m\{g\}$.
Very little seems to be known about this in general.
Apart from straightforward examples, 
Lascoux \cite{Lascoux1978_Chern_classes_ten_prod}   determined
the   expansions of $e_m\{e_2(x_1,\dots,x_n)\}$ and $e_m\{h_2(x_1,\dots,x_n)\}$,
Manivel \cite{Manivel2012}\footnote{
	See also the {\tt arXiv} version of this paper.
} treated the cases $e_m\{e_1^2(x_1,\dots,x_n)\}$ and
$h_m\{e_1^2(x_1,\dots,x_n)\}$,
and Libman--Orelowitz \cite[Thm.~3.6]{Libman2024_comb_reps_Chern_plethysm}
solved $h_{m}\{e_{n-1}(x_1,\dots,x_n)\}$.
These computations are all implicit, e.g., Lascoux's expansion
is stated as a description of the Chern classes of $\extp^2 V$ and $S^2V$, 
for a vector bundle $V$, in terms of its Schur classes.
In Section~\ref{sec:Schur-expansions}, we further find the expansions of $h_m\{g\}$ when $g$ is  
$ke_1(x_1,\dots,x_n)$ ($k\geq 1$),
$e_2(x_1,\dots, x_n)$,
or $e_n(x_1,\dots,x_n)$; of these new cases, the second one is the most involved.
Interestingly, the Schur-basis expansion of $h_m\{e_2(x_1,\dots, x_n)\}$ for odd $n$, and 
$h_m\{e_{n-1}(x_1,\dots,x_n)\}$ for general $n$, involves only partitions of length \emph{smaller} than $n$.

The known Schur-basis expansions of $h_m\{g\}$ can be used to give an alternative
proof of the equality statement of 
Theorem~\ref{TH:main} when $S$ is one of the functors $\id^{\oplus k}$, $\extp^2$, $\extp^{n-1}$, $\extp^n$ and $\id^{\otimes k}$. However, they can also be  combined with our result
that $[s_{(t^n)}]h_{tn}\{g\}=\deg Z(S^g,n,m)$ (Theorem~\ref{TH:lower-bound-for-n-essential}), 
to give a formula
for the degree of the complex projective variety
$Z(S^g,n,m)$ for some $g$, $n$, $m$.
These varieties turn out to  include famous examples studied in enumerative algebraic geometry, e.g., determinantal
varieties of rectangular, symmetric, or skew-symmetric matrices, and the image of the Pl\"ucker
embedding; see Example~\ref{EX:ZSn}.
Our results therefore give a new, more algebraic  way  to recover the famous computations 
of the degrees of these varieties in \cite[Prop.~5.12]{Michalek2021_inv_nonlinear_alg} (for instance)
and 
\cite[Prop.~12]{Harris1984_sym_skeysym_det_var}. Specifically, we   determine the degrees of:
\begin{itemize}
	\item the complex projective variety of $k\times m$ matrices of rank $\leq n$ (which is
	$Z(S^g,n,m)$ for  $g=ke_1(x_1,\dots,x_n)$);
	\item the complex projective variety of skew-symmetric $m\times m$ matrices of rank $\leq n$
	($n$ is even; this variety is $Z(S^g,n,m)$ for  $g=e_2(x_1,\dots,x_n)$);
	\item the image of the Pl\"ucker embedding  $\Gr(n,\CC^m)\to \BP^{{m\choose n}-1}_{\CC}$ (it
	is $Z(S^g,n,m)$ for 
	$g=e_n(x_1,\dots,x_n)$).
\end{itemize}
See Remarks~\ref{RM:deg-of-mk-det-var}, \ref{RM:deg-Z-Extn},
\ref{RM:LB-Extp2}    for details.
As an additional novel computation (based in part on \cite{Manivel2012}), we give a formula for the degree of 
the complex projective variety
of $2$-tensors on an $m$-dimensional space that are defined on an $n$-dimensional space;
see Corollary~\ref{CR:Z-tensor-power-2}.

\subsection{Remarks and Questions}
\label{subsec:remarks-intro}

(i) Much of the proof   of Theorem~\ref{TH:main} carries over  to polynomial functors
$S$ taking $r $ projective modules of ranks $n_1,\dots,n_r$ to 
a rank-$N$ projective module.
The main difference is that the symmetric polynomial $g$ attached to $S$  (see \S\ref{subsec:VBn-dfn})
becomes a multisymmetic polynomial in $r$ groups of variables,
and $S^g$ is a \emph{Schur multifunctor}.
We prove many of our results in this generality.
Specifically, we show  (Corollary~\ref{CR:lower-bound-for-n-essential}) that \eqref{EQ:basic-bound-family-intro} is optimal for any  multifunctor $S$
such that $S^g$
is \emph{$(n_1,\dots,n_r)$-essential},
a condition which holds for  `nearly all'   multifunctors (Proposition~\ref{PR:n-essen-crit-multi}).
This is enough to prove Theorem~\ref{TH:main-tensor}, and it is conceivable that with further work,
it could lead to a generalization of Theorem~\ref{TH:main} to polynomial multifunctors.
What this would entail is classifying the exceptional multisymmetric polynomials $g$ and 
$r$-tuples $(n_1,\dots,n_r)$
for which $S^g$ is not $(n_1,\dots,n_r)$-essential. Then, for every such example, 
one would have to 
find all functors $S$ whose associated multisymmetric polynomial is $g$,
and  apply ad hoc methods to upper- and lower-bound $\gen S(P_1,\dots,P_r)$ when $P_1,\dots,P_r$
are the \emph{generic family of projective modules} with $\rank P_i=n_i$ and $\gen P_i=n_i+t_i$
for all $i$ (see \S\ref{subsec:families}).

(ii) Part of our approach can be applied to non-polynomial functors $S:\VB_n\to \VB_N$.
Specifically, one can   attach to $S$ a symmetic \emph{Laurent} polynomial $g$ in $n$ variables.
The logarithmic plethysm $f\{g\}$ still makes sense and  is a symmetric polynomial in $n$ variables, and 
it is still the case that  $\gen S(P_{n,m})\geq N+r$
if $[s_\lambda]h_r\{g\}\neq 0$ for some $\lambda\subseteq (t^n)$.
However, unlike   the case where $g$ is a polynomial, 
we do not have a geometric interpretation of $[s_{(t^n)}]h_{nt}\{g\}$.
We analyze $\gen SP$ for some specific non-polynomial functors in Examples~\ref{EX:non-poly}
and~\ref{EX:non-poly-II}, but 
are far from understanding the general case.
Concrete situations where we do not know the optimal upper bound on $\gen SP$ are  
$S(P)= P\oplus P^\vee$ when $\rank P=1$ and
$S(P)=P\otimes P^\vee$ when $\rank P>2$.
Extending Theorem~\ref{TH:main}  to non-polynomial functors is an interesting problem, which will likely require new ideas.

(iii) 
In general, the vanishing of the Segre classes $s_{r+1},s_{r+2},\dots$
for a rank-$n$ projective module $P$ does not guarantee that
$\gen P\leq n+r$; see Remark~\ref{RM:Segre-classes}.
However, our results imply that this is true for modules
of the form $SP_{n,m,K}$ when $S:\VB_n\to \VB_N$ is polynomial,
i.e., $\gen (SP_{n,m,K})\leq N+r$ if and only if $s_k(SP_{n,m,K})=0$ for all $k>r$.
Is it also true for non-polynomial functors $S$?
Also, in the polynomial case, it would be 
nice to have a direct proof of this fact.

\subsection{Outline}

Section~\ref{sec:prelim} brings preliminary material
about symmetric polynomials, Schur functors, polynomial functors,
and characteristic classes of vector bundles.
In Section~\ref{sec:num-of-gens}, we present some basic tools 
for upper- and lower-bounding the number of generators of a vector bundle.
Section~\ref{sec:plethysm} is about the logarithmic plethysm operation
and its relation to characteristic classes of vector bundles
obtained by applying a functor to another vector bundle.
In Section~\ref{sec:generic}, we recall the construction of
the generic $m$-generated rank-$n$ projective modules and related constructions,
and describe the Chow ring of its base ring.
In Section~\ref{sec:upper-bound}, we put the results of the previous
sections together to prove \eqref{EQ:basic-bound-family-intro}
and similar upper bounds on $\gen S(V)$ for a functor $S:\VB_n\to \VB_N$.
Section~\ref{sec:more-upper} gives additional, better upper bounds for specific functors
$S$; this gives the upper-bound statement of Theorem~\ref{TH:main}.
In Section~\ref{sec:lower-bound}, we establish a lower bound on $\gen S(V)$ 
when $S$ is polynomial and \emph{$n$-essential} and $V$
is  the  generic $m$-generated rank-$n$ projective module.
The $n$-essential polynomial functors $S$ are then classified
in Section~\ref{sec:classification-of-n-ess}, and this is used
to complete the proof of Theorem~\ref{TH:main}.
In Section~\ref{sec:Schur-expansions}, we determine the Schur expansions
of some logarithmic plethysms, and combine it with previous results to recover
the (known) degree of some determinantal varieties.
Finally, in Section~\ref{sec:multi}, we consider the number of generators
of direct sums and tensor products of different vector bundles, proving Theorem~\ref{TH:main-tensor}.

\subsection*{AI Disclosure} 

An earlier version of this manuscript, written by the authors without the help of AI,
featured Theorem~\ref{TH:main} for some specific functors --- $\id^{\oplus k}$, $\id^{\otimes k}$,
$\extp^k$ for $k\in\{2,n-1,n\}$, $S^2$ --- and for general Schur functors
when $\rank P\leq 2$,
as well as Theorem~\ref{TH:main-tensor} for $r=2$.
The proofs of the upper bounds were the same as in the present version, whereas the lower bounds
were established via computation and manipulation of Schur-basis expansions of logarithmic plethysms
as in Section~\ref{sec:Schur-expansions}.
At that point, we asked an AI model ({\tt Aristotle})  if it could improve  our results. It
responded with  
a proof of the equality part of 
Theorem~\ref{TH:main} for the functors $S^k$  and $\extp^k$ (any $k$);
its key insight was defining and utilizing the map $\vphi$ from the proof of
Theorem~\ref{TH:lower-bound-for-n-essential}.
We extended this approach to a more general family of Schur functors,
which we called \emph{$n$-essential} functors, and classified
them, thus proving Theorem~\ref{TH:main} in  full generality 
and Theorem~\ref{TH:main-tensor} in near-full generality. 
This improvement unfortunately subsumed some of our original   arguments ---
the treatment of all Schur functors in rank $n \leq 2$ and of  $\id^{\otimes k}$ ---
which were removed from the paper. Another AI model ({\tt Fable 5.1}) suggested
a final small improvement which proved Theorem~\ref{TH:main-tensor} in full generality.

We used {\tt Fable 5.2} to search for minor gaps and typos,
and shortening the proof of Lemma~\ref{lem:PfaffianPascalTriangle}. 
The entire text of this paper was written by the authors.

\subsection*{Acknowledgments}

We are grateful to
Anton Khoroshkin,
Laurent Manivel,
Ale\-xan\-der Postnikov,
Linus Setiabrata,
and
Antoine Touz\'e
for useful conversations and correspondences.
The first named author   would like to thank the MIT Math
Department  for hosting him during his academic sabbatical;
it made the present collaboration possible.

The first named author is supported by an ISF grant no.\ 721/24.

\section{Preliminaries}\label{sec:prelim}

\subsection{General Conventions}\label{subsec:general}

Throughout this article, we assume all rings are commutative with identity. 
Vector spaces are assumed to be finite dimensional if not indicated otherwise.
Modules are left-modules by default.

A \emph{variety} over a field $K$ is a reduced separated $K$-scheme of finite type. We do not assume that varieties are irreducible. When working with varieties over an algebraically closed field $K$,
we shall freely identify the variety with its set of $K$-points, and construct morphisms between varieties
by specifying them on $K$-points.

A \emph{vector bundle} $V$ over a scheme $X$
is a locally free $\cal O_X$-module
of finite rank. Its dual is denoted $V^\vee$.
We sometimes write $V_1,\dots,V_r/X$ to denote that $V_1,\dots,V_r$ are vector bundles over $X$. Similarly, we may write $P_1,\dots,P_r/R$ to denote that $P_1,\dots,P_r$ are modules over the ring $R$.

We let $\GL_n$ denote the $\ZZ$-group scheme of invertible $n\times n$ matrices,
and $\Mat_{n\times m}$ denote the affine space of $n\times m$ matrices over $\ZZ$, which is just $\BA^{nm}_{\ZZ}$. The base-change of $\GL_n$ to a ring $K$ is denoted $\GL_{n,K}$.

\subsection{Symmetric Polynomials}\label{subsec:sym_polys}

We now review some preliminaries of the theory of symmetric functions, which will later allow us to perform computations with characteristic classes. See \cite[Chp.~7]{Stanley2024_enumerative_comb_vol2} for a more complete introduction.

For $n \geq 0$,   let $\Lambda(n)$ 
denote the ring of symmetric polynomials in the $n$ variables $x_1,\dots,x_n$ with integer coefficients. We also let $\Lambda$ denote the ring of integral \emph{symmetric polynomials}
in countably many variables $x_1, x_2, \ldots$, that is, power series in those variables  which are symmetric and have bounded degree. 
For $f\in \Lambda$ and values $a_1,\dots,a_n$, the notation $f(a_1,\dots,a_n)$ or $f((a_i)_{i=1,\dots,n})$ means $f(a_1,\dots,a_n,0,0,\dots)$.

For $i \geq 0$, let $e_i \in \Lambda$ denote the $i$th elementary symmetric function and let $h_i \in \Lambda$ denote the $i$th complete homogeneous symmetric function. Both $\{e_i\}_{i\geq 1}$
and the $\{h_i\}_{i\geq 1}$ freely generate $\Lambda$
as a commutative $\ZZ$-algebra. In addition, $\{e_i(x_1,\dots,x_n)\}_{i=1}^n$
freely generate the commutative $\ZZ$-algebra $\Lambda(n)$.

Recall that a partition is a sequence of integers $\lambda=(\lambda_1,\dots,\lambda_{\ell})$ with $\lambda_1\geq \dots\geq \lambda_\ell>0$. The numbers $\lambda_1, \ldots, \lambda_\ell$ are called the \emph{parts} of $\lambda$.
The \emph{length} and \emph{degree} of $\lambda$ are
$\ell(\lambda)=\ell$
and $|\lambda|=\lambda_1+\dots+\lambda_\ell$, respectively.
One can associate with $\lambda$ a \emph{Young diagram} \[\{(i, j) \in \NN \times \NN \, \mid \, \text{$1 \leq i \leq \ell$ and $1 \leq j \leq \lambda_i$}\}.\] We will typically use the same letter $\lambda$ to refer to both the partition and its Young diagram.
We sometimes write $(a_1^{r_1}, \ldots, a_k^{r_k})$
to denote the partition with parts $a_1,\dots ,a_1$ ($r_1$ times), $a_2,\dots, a_2$ ($r_2$ times), and so on. 
Given a symmetric polynomial $f\in \Lambda$, the notation  $f(\lambda)$ means $f(\lambda_1,\lambda_2,\dots)$,
e.g., $f(1^n)=f(1,\dots,1)$ with $n$ ones.

We write $\Par$  for the set of all partitions, and $\Par_{\leq n}$
for the set of partitions of length at most $n$. Throughout this work, the symbols $\lambda,\mu,\nu$ denote partitions. 

For $\lambda\in \Par$, there is an associated
Schur polynomial $s_{\lambda}\in \Lambda$. 
Of the many equivalent definitions of Schur polynomials, the one which will be the most
useful to us is
\begin{equation}\label{EQ:Schur-poly-dfn}
s_\lambda=\sum_{T} (x_1^{m_1(T)}x_2^{m_2(T)}\cdots),
\end{equation}
where the sum is taken over all semistandard Young tableaux $T$ of shape $\lambda$
and labels from $\NN$, and $m_i(T)$ is the number of times the label $i\in \NN$ occurs in $T$.

The collection $\{s_{\lambda}\}_{\lambda\in \Par}$
is a $\Z$-basis for $\Lambda$, and  $\{s_{\lambda}(x_1,\dots,x_n)\}_{\ell(\lambda)\leq n}$
is a $\Z$-basis for $\Lambda(n)$. Given $f\in \Lambda$,
we write $[s_\lambda]f$ for the coefficient $\alpha_\lambda$
appearing in the expansion $f=\sum_{\mu}\alpha_\mu s_\mu $
($\alpha_\mu\in \Z$). We further define the \emph{support} of $f$ (w.r.t.\ the Schur basis) to be
\[
\supp f=\{\lambda\in \Par  \colon [s_\lambda]f\neq 0\}.
\]

We say that a symmetric polynomial $f\in \Lambda$
is \emph{monomial positive} if it is nonzero and all monomials
in $f$ have a nonnegative coefficient. 
It is called \emph{Schur positive} if $f\neq 0$ and 
$[s_\lambda]f\geq 0$
for all $\lambda$. 

\subsection{Schur Functors}\label{subsec:Schur_functors}

For a scheme $X$, let $\VB/X$ denote the category of vector bundles over $X$ with morphisms
being $\cal O_X$-module morphisms. When $X=\Spec R$ for a ring  $R$, the category $\VB/X$
is equivalent to the category  of finitely generated projective $R$-modules,
denoted $\proj{R}$.

For every partition $\lambda$, there is an associated Schur functor $S^\lambda:\VB/X\to \VB/X$.
At this level of generality, they were first defined in \cite{AkinBuchsbaumWeyman1982}\footnote{
	More precisely,   $S^{\lambda}$ is the functor  denoted $L_{\tilde \lambda}$ in  
	\cite[Dfn.~II.1.3]{AkinBuchsbaumWeyman1982},
	where $\tilde \lambda$ is the transpose of $\lambda$. 
	This source defines $L_{\tilde \lambda}$ only for free modules over rings, but the definition 
	can be extended to arbitrary vector bundles using a standard descent argument.
	We caution that   [{\it op.\ cit.}] 
	calls $L_{\tilde\lambda}$ 
	the Schur functor associated to $\tilde \lambda$, rather than $\lambda$.
}. A concise and more modern definition may be found in \cite[Dfn.~4.9]{Efimov2017_derived_cats_grassmannians}. 
For example, $S^{(k)}$ is the $k$-th symmetric power $S^k$,
while $S^{(1,\dots,1)}$ (with $k$ ones) is the $k$-th exterior power $\bigwedge^k$. 
The Schur functor associated to the empty partition $\varnothing$ maps all vector bundles $V/X$ to $\cal O_X$ and all morphisms to the identity; it is isomorphic to the $0$-th symmetric power $S^0$.

More generally, given a Schur positive polynomial
$f=\sum_\lambda \alpha_\lambda s_\lambda \in \Lambda$,
we   write $S^f$ for the functor $V\mapsto\bigoplus_{\lambda}(S^\lambda V)^{\alpha_\lambda}$. The functors $S^f$ are also called \emph{Schur functors}.

All Schur functors $S$ are compatible with base-change.
That is, if $V/X$ is a vector bundle and $f:Y\to X$ is a morphism, then 
$S(f^*V)\cong f^*SV$ with isomorphism natural in $V$.
When $X$ is over a field of characteristic $0$, we moreover have $S(V^\vee)\cong (SV)^\vee$.
The Schur functor $S^f$ maps vector bundles of rank $n$ to vector bundles of rank
$f(1^n)=f(1,\dots,1)$ ($n$ ones). Consequently, when $\ell(\lambda)>n$, 
the functor $S^\lambda$ maps vector bundles of rank $\leq n$ to $0$.

\subsection{Multisymmetric Laurent Polynomials}
\label{subsec:multisim}

Fix $n_1,\dots,n_r\in\NN$.
We denote by $\Lambda^{\pm  }(n_1,\dots,n_r)$   the ring of multisymmetric Laurent polynomials in $r$
groups of variables $\{x_{1,i}\}_{i=1,\dots,n_1},
\dots, \{x_{r,i}\}_{i=1,\dots,n_r}$,
i.e., the ring of integer Laurent polynomials in those variables
which are invariant under permutation of each group of variables.
When $r=1$, we write $x_{i}$ instead of $x_{1,i}$.

The subring of $\Lambda^{\pm  }(n_1,\dots,n_r)$  consisting of multisymmetric polynomials is 
denoted  $\Lambda (n_1,\dots,n_r)$.
There is an evident isomorphism
$\bigotimes_{i=1}^r \Lambda(n_i)\cong \Lambda(n_1,\dots,n_r)$ (the tensor is over $\Z$),
and consequently, the polynomials of the form
\[
s^{n_1,\dots,n_r}_{\mu_1,\dots,\mu_r}:=\prod_{i=1}^r s_{\mu_i}(x_{i,1},\dots,x_{i,n_i})
\]
with $\ell(\mu_i)\leq n_i$ for all $i=1,\dots,r$ form a $\ZZ$-basis
for $\Lambda (n_1,\dots,n_r)$. The coefficient of $s^{n_1,\dots,n_r}_{\mu_1,\dots,\mu_r}$
in the expansion of
$f\in \Lambda (n_1,\dots,n_r)$ w.r.t.\ this basis is denoted
$[s_{\mu_1,\dots,\mu_r}]f$, and the support of $f$ is 
\[
\supp f=\{(\mu_1,\dots,\mu_r)\in \Par_{\leq n_1}\times\dots\times \Par_{\leq n_r}\,:\,
[s_{\mu_1,\dots,\mu_r}]f\neq 0\}.
\]

Given $f\in  \Lambda (n_1,\dots,n_r)$ and 
$r$ groups of values $\{a_{1,i}\}_{i=1,\dots,n_1},
\dots,  \{a_{r,i}\}_{i=1,\dots,n_r}$, 
we write $f(\{a_{1,i}\}_{i},\dots,\{a_{r,i}\}_{i})$ for the value of $f$ when substituting $x_{i,j}=a_{i,j}$
for all $i,j$. We similarly define $f(\mu_1,\dots,\mu_r)$ for partitions $\mu_1,\dots,\mu_r$
with $\ell(\mu_i)\leq n_i$ (with the convention that $\mu_{i,j}=0$ when $j> \ell(\mu_i)$).

A multisymmetric Laurent polynomial  $f\in \Lambda^{\pm}(n_1,\dots,n_r)$
is called \emph{monomial positive} if it is nonzero and its coefficients are non-negative.
A 
multisymmetric   polynomial  $f\in \Lambda (n_1,\dots,n_r)$
is called \emph{Schur positive} if $f\neq 0$ and $[s_{\mu_1,\dots,\mu_r}]f\geq 0$
for all $\mu_1,\dots,\mu_r$.

\begin{lemma}\label{LM:zero-substitution}
	Let $f\in \Lambda(n_1,\dots,n_r)$ and let $f_0=f|_{x_{r,n_r}=0}\in \Lambda(n_1,\dots,n_{r-1},n_r-1)$. Then $\supp f\supseteq \supp f_0$. Moreover, if $f$ is Schur positive or $0$, then so is $f_0$.
\end{lemma}

\begin{proof}
	This follows from the fact that $s^{n_1,\dots,n_r}_{\mu_1,\dots,\mu_r}|_{x_{r,n_r}=0}$
	is $s^{n_1,\dots,n_{r-1},n_r-1}_{\mu_1,\dots,\mu_r}$ if $\ell(\mu_r)<n_r$,
	and $0$ otherwise.
\end{proof}

\begin{lemma}\label{LM:one-substitution}
	Let $f\in \Lambda(n_1,\dots,n_r)$ be Schur positive, let $f_0$ be as in Lemma~\ref{LM:zero-substitution}, and 
	define 	$f_1=f|_{x_{r,n_r}=1}$ similarly.
	Then $f_1-f_0$ is Schur positive or $0$.
\end{lemma}

\begin{proof}
	It is enough to prove this for $f=s^{n_1,\dots,n_r}_{\mu_1,\dots,\mu_r}$.
	We only treat the case $r=1$;  the general case follows
	by multiplying everything by $s^{n_1,\dots,n_{r-1}}_{\mu_1,\dots,\mu_{r-1}}$.
	Abbreviate $n=n_1$ and $\mu=\mu_1$.	
	Let $T(\mu)$ be the set of Young diagrams that can be obtained from $\mu$ by removing squares
	no two of which are in the same column.
	When $f=s_{\mu}(x_1,\dots,x_n)$, it follows from \eqref{EQ:Schur-poly-dfn} that
	$f(x_1,\dots,x_{n-1},1)=\sum_{\lambda\in T(\mu)}s_\lambda(x_1,\dots,x_{n-1})
	=f_0+\sum_{\lambda\in T(\mu)-\{\mu\}}s_\lambda(x_1,\dots,x_{n-1})$. This implies the lemma.
\end{proof}

With every Schur positive $f\in \Lambda(n_1,\dots,n_r)$,
we associate  a \emph{Schur multifunctor} $S^f:(\VB/X)^r\to \VB/X$
as follows. When $f=s^{n_1,\dots,n_r}_{\mu_1,\dots,\mu_r}$,
we define $S^f$ by $S^f(V_1,\dots,V_r)=S^{\mu_1} V_1\otimes \dots\otimes S^{\mu_r} V_r$.
In general, $f$ is a sum of polynomials of the form $s^{n_1,\dots,n_r}_{\mu_1,\dots,\mu_r}$,
and we define $S^f$ to be the direct sum of their corresponding functors.
As with the usual Schur functors, $S^f$ is compatible with base-change, and provided
$X$ is over a characteristic $0$ field,
also with
dualization.
If $\rank V_1=n_1,\dots,\rank V_r=n_r$, then $\rank S^f(V_1,\dots,V_r)=f(1^{n_1},\dots,1^{n_r})$. 

\begin{remark}\label{RM:Schur-func-sym-poly-in-fin-many-vars}
	Let $f\in \Lambda$ and let $g=f(x_1,\dots,x_n)\in \Lambda(n)$.
	The Schur functor $S^g$ that we just defined is not the same as $S^f$ in general. Rather,
	it is the Schur functor associated to the image $\tilde{f}$ 
	of $g$ under the $\ZZ$-linear map $\Lambda(n)\to \Lambda$ sending
	$s_\lambda(x_1,\dots,x_n)$ ($\ell(\lambda)\leq n$) to $s_\lambda$.
	To see the relation between $S^f$ and $S^g$, write $f=\sum_\lambda \alpha_\lambda s_\lambda$.
	Then $g=\sum_{\ell(\lambda)\leq n}\alpha_\lambda s_\lambda(x_1,\dots,x_n)$,
	and thus $\tilde{f}= \sum_{\ell(\lambda)\leq n}\alpha_\lambda s_\lambda$.
	This means that $h:=f-\tilde{f}=\sum_{\ell(\lambda)>n}\alpha_\lambda s_\lambda$ 
	is Schur positive or $0$,
	and $S^f\cong S^{\tilde{f}}\oplus S^h$ (with the convention $S^h=0$ if $h=0$).
	Since $S^h$ vanishes on vector bundles of rank $\leq n$, the functors 
	$S^f$ and $S^g=S^{\tilde{f}}$ agree on such vector bundles and morphisms between them.
\end{remark}

\subsection{Operations on Vector Bundles}
\label{subsec:VBn-dfn}

For $n_1,\dots,n_r\in \NN$,
let $\VB_{n_1,\dots,n_r}$ denote the category whose objects are tuples $(U_1,\dots,U_r, X)$, where $X$ is a scheme and $U_1,\dots,U_r$ are vector bundles over $X$
with $\rank U_i=n_i$ for $i=1,\dots,r$. The morphisms of $\VB_{n_1,\dots,n_r}$ are specializations.
That is, a morphism in $\VB_{n_1,\dots,n_r}$ from $(U_1,\dots,U_r, X)$ to $(V_1,\dots,V_r, Y)$
is a tuple $(\vphi_1,\dots,\vphi_r,f)$ consisting of a morphism $f:X\to Y$ and   isomorphisms
$\vphi_i:U_i\to f^*V_i $ for each $i$.
We will usually omit $X$ from the object $(U_1,\dots,U_r, X)$, writing just $(U_1,\dots,U_r)$.
The forgetful functor from $\VB_{n_1,\dots,n_r}$
to $\mathsf{Sch}$, the category of schemes, makes the former into a category fibered over ($\Z$-)schemes.
This means that $\VB_{n_1,\dots,n_r}$ is equipped with a base change operation---the
base change of vector bundles---which satisfies some natural axioms, e.g., see \cite[Chp.~3]{Vistoli2005_fibered_cats}.
(The category $\VB_{n_1,\dots,n_r}$ is also equivalent to the classifying stack of the $\ZZ$-group
scheme $\GL_{n_1}\times \dots\times \GL_{n_r}$, but that will not be needed.)

By a \emph{functor} $S:\VB_{n_1,\dots,n_r}\to \VB_N$,
we mean a morphism between categories fibered over $\mathsf{Sch}$
\cite[Dfn.~3.6]{Vistoli2005_fibered_cats}. 
This means that (1) the composition of $S$ and the forgetful functor 
$\VB_{n_1,\dots,n_r}\to \mathsf{Sch}$  
is the forgetful functor $\VB_{N}\to \mathsf{Sch}$,
and (2) $S$ is compatible with base-change,
i.e., for every collection of vector bundles $V_1,\dots,V_r/X$
of respective ranks $n_1,\dots,n_r$
and $f:Y\to X$, there is an isomorphism
$f^*S(V_1,\dots,V_r)\cong S(f^*V_1,\dots,f^*V_r)$. 
In particular,
$S$ sends  $V_1,\dots,V_r/X$
to a 
rank-$N$ vector bundle \emph{over the same scheme $X$}, 
and if   
$(\vphi_1,\dots,\vphi_r,\id_X)$
is a morphism from $(V_1,\dots,V_r,X)$
to $(U_1,\dots,U_r,X)$ in $\VB_{n_1,\dots,n_r}$
(meaning that each $\vphi_i$ is an isomorphism
from $V_i$ to $U_i$), then  $S(\vphi_1,\dots,\vphi_r,\id_X)$
has  the form $(\psi,\id_X)$;
we will write $S(\vphi_1,\dots,\vphi_r)$ for   $\psi:S(V_1,\dots,V_r)\to S(U_1,\dots,U_r)$.

When giving examples
of functors  $S:\VB_{n_1,\dots,n_r}\to \VB_N$, we will usually not explain
how $S$ operates on morphisms when this is obvious from the context.

\begin{example}\label{EX:functors}
(i) Here are some examples of functors $S:\VB_{n}\to \VB_N$:
\begin{enumerate}[(a)]
\item  $V\mapsto V^{\oplus k}:\VB_n\to \VB_{nk}$, the $k$-fold direct sum;
\item  $V\mapsto V^{\otimes k}:\VB_n\to \VB_{n^k}$, the $k$-th tensor power;
\item  $V\mapsto \bigwedge^k V:\VB_n\to \VB_{n \choose k}$, the  $k$-th exterior power;
\item $V\mapsto S^k V:\VB_n\to \VB_{n +k-1 \choose k}$, the $k$-th symmetric power;
\item $V\mapsto V^\vee$, the dualization, where a morphism $(\vphi,f):U/X\to V/Y$
is mapped to $( (\vphi^\vee)^{-1}: U^\vee\to (f^*V)^\vee = f^*(V^\vee), f )$.
\end{enumerate}

(ii) The direct-sum   multifunctor  
$ (V_1,\dots,V_r)\mapsto V_1\oplus\dots\oplus V_r$
gives rise to  a functor $\VB_{n_1,\dots,n_r}\to \VB_{n_1+\dots+n_r}$,
and the tensor product multifunctor 
$(V_1,\dots,V_r)\mapsto V_1\otimes \dots\otimes V_r$ gives
rise to a functor $\VB_{n_1,\dots,n_r}\to \VB_{n_1\cdots n_r}$.

(iii) Any Schur functor $S^f$ ($f\in \Lambda)$ induces a functor from $\VB_n$ to $\VB_N$ for $N=f(1^n)$, which we also
denote as $S^f$. 
Similarly, for every   $g\in \Lambda(n_1,\dots,n_r)$, the Schur multifunctor
$S^g$ (see \S\ref{subsec:multisim}) induces a functor   $S^g:\VB_{n_1,\dots,n_r}\to \VB_N$ for $N=g(1^{n_1},\dots,1^{n_r})$.
By Remark~\ref{RM:Schur-func-sym-poly-in-fin-many-vars}, $S^f$ and $S^{f(x_1,\dots,x_n)}$
induce the same functor $\VB_n\to \VB_{f(1^n)}$.
\end{example}

Let $S:\VB_{n_1,\dots,n_r}\to \VB_N$ be a functor.
Then $S(\ZZ^{n_1},\dots,\ZZ^{n_r})$ is a   projective $\ZZ$-module
of rank $N$, hence free. Fix a $\ZZ$-module isomorphism
$\psi:S(\ZZ^{n_1},\dots,\ZZ^{n_r})\to\ZZ^N$. Since $S$ is compatible
with base-change, $\psi$ gives rise to an isomorphism 
$S(\calO_X^{n_1},\dots,\calO_X^{n_r})\to \calO_X^N$ for every scheme $X$. 
Thus, we may and shall assume that every
functor $S:\VB_{n_1,\dots,n_r}\to \VB_N$ satisfies,
for every scheme $X$,
\begin{equation}\label{EQ:functors-on-free-OX-modules}
S(\calO_X^{n_1},\dots,\calO_X^{n_r})= \calO_X^N.
\end{equation}

By \eqref{EQ:functors-on-free-OX-modules}, for every ring $R$,
the functor $S$ now induces a group homomorphism 
$\rho_{S,R}:\GL_{n_1}(R)\times \dots\times \GL_{n_r}(R) \xrightarrow{S}  \GL_N(R)$.
By Yoneda's Lemma, this determines a $\ZZ$-group scheme homomorphism 
\[\rho_S:\GL_{n_1}\times \dots\times \GL_{n_r}\to \GL_N.\]
The assignment $S\mapsto \rho_S$
determines
a one-to-one correspondence between functors
$S:\VB_{n_1,\dots,n_r}\to \VB_N$ (up to equivalence) and $N$-dimensional representations
of the $\ZZ$-group scheme $\GL_{n_1}\times \dots\times \GL_{n_r}$ (up to isomorphism).
Indeed, a representation $\rho:G=\GL_{n_1}\times \dots\times \GL_{n_r}\to \GL_N$ determines
a functor $E\mapsto E\times^{G} \GL_N$ from the category of $(\GL_{n_1}\times \dots\times \GL_{n_r})$-torsors to the category
of $\GL_N$-torsors (morphisms are specializations; both categories are fibered over $\ZZ$-schemes),
and these categories are well-known to be equivalent to $\VB_{n_1,\dots,n_r}$ and $\VB_N$, respectively
(e.g., see \cite[\S2]{First2024_highly_versal_tors}).

We call a functor $S:\VB_{n_1,\dots,n_r}\to \VB_N$ \emph{polynomial} if its associated representation $\rho_S:\GL_{n_1}\times \dots\times \GL_{n_r}\to\GL_N$
is defined by polynomial equations, i.e., if it extends to a morphism $\hat{\rho}_S:
\Mat_{n_1\times n_1}\times \dots\times \Mat_{n_r\times n_r}\to \Mat_{N\times N}$.
For example, all functors in Example~\ref{EX:functors} except for (i)(e)  
are polynomial; (i)(e) is not polynomial, because its corresponding representation
$\rho:\GL_n\to \GL_n$ is given by $\rho(g)=(g^{T})^{-1}$.

\medskip

To every functor $S:\VB_{n_1,\dots,n_r}\to \VB_N$, we   associate a 
monomial-positive 
multisymmetric Laurent polynomial 
$g_S\in \Lambda^{\pm} (n_1,\dots,n_r)$
defined as 
\[
g_S=
\operatorname{Tr}\rho_S\left(
\begin{bmatrix}
x_{1,1} \\
& \ddots & \\
& & x_{1,n_1}
\end{bmatrix},
\dots,
\begin{bmatrix}
x_{r,1} \\
& \ddots & \\
& & x_{r,n_r}
\end{bmatrix}
\right).
\]
That $g_S$ lives in $\Lambda^{\pm} (n_1,\dots,n_r)$ and is monomial positive is shown in Lemma~\ref{LM:monomial-positive} below.
It is symmetric because conjugating the $r$ input matrices by permutation matrices
does not affect the outcome. When $S$ is polynomial, $g_S$ lives in $\Lambda(n_1,\dots,n_r)$,
and is Schur positive because it is the character of a polynomial representation of
$\GL_{n_1,\QQ}\times\dots\times \GL_{n_r,\QQ}$.

For example, given a Schur positive $g\in \Lambda(n_1,\dots,n_r)$,
the multisymmetric polynomial of
$S^g:\VB_{n_1,\dots,n_r}\to \VB_N$ ($N=g(1^{n_1},\dots,1^{n_r})$) 
is $g$
\cite[Chp.~I, Apx.~A, 7.2]{Macdonald2015_symmetric_funcs_hall_polys}.
The symmetric Laurent polynomial corresponding to $V\mapsto V^\vee:\VB_n\to \VB_n$
is $x_1^{-1}+\dots+x_n^{-1}$.
Also, if $T:\VB_{n_1,\dots,n_r}\to \VB_M$ is another functor,
then $g_{S\oplus T}=g_S+g_T$ and $g_{S\otimes T}=g_S\cdot g_T$.

\begin{lemma}\label{LM:monomial-positive}
	Let $S:\VB_{n_1,\dots,n_r}\to \VB_N$ be a functor. Then $g_S$
	lives in $\Lambda^{\pm} (n_1,\dots,n_r)$  and is the sum of $N$ monomials (having coefficient $1$).
\end{lemma}

\begin{proof}
	Let $T_n$ denote the diagonal torus in $\GL_n$.
	Then $T:=T_{n_1}\times \dots\times T_{n_r}$ is   a subgroup
	scheme of $G:=\GL_{n_1}\times \dots\times \GL_{n_r}$.
	Since every f.g.\ projective $\Z$-module is free, 
	the restriction of $\rho_S$ to $T$ is isomorphic
	to a direct sum of characters \cite[Exp.~I, Prop.~4.7.3]{SGAiii}. Thus, we may assume that 
	there are characters $\chi_1,\dots,\chi_N:T\to\mathbb{G}_m$ 
	such that,
	on the level of sections,
	$\rho_S:T\to \GL_{N}$ is given by
	$
	\rho_S(a)=\mathrm{diag}(\chi_1(a),\dots,\chi_N(a))
	$.
	Consequently, writing $\hat{x}=(\operatorname{diag}(x_{1,1},\dots,x_{1,n_1}),\dots,
	\operatorname{diag}(x_{r,1},\dots,x_{r,n_r}))$,
	we have $g_S=\sum_{t=1}^N \chi_t(\hat{x})$.
	Since   $\chi_t(\hat{x})$ is a monomial in the $x_{i,j}^{\pm 1}$,
	we are done.
\end{proof}

\begin{lemma}\label{LM:functor-sum-of-line-buns}
	Let $S:\VB_{n_1,\dots,n_r}\to \VB_N$ be a functor, and write $g_S$
	as a sum of monomials $g_S=\sum_{t=1}^N x^{u_t}$ (cf.\ Lemma~\ref{LM:monomial-positive}),
	where $u_1,\dots,u_N\in \ZZ^{n_1}\times \dots\times \ZZ^{n_r}$ and $x^u$ means $\prod_{i=1}^r \prod_{j=1}^{n_i} x_{i,j}^{u_{i,j}}$.
	Let $\{L_{i,j}\}_{i\in \{1,\dots,r\},j\in \{1,\dots,n_i\}} $ be 
	line bundles over a scheme $X$, and for $u\in \ZZ^{n_1}\times \dots\times \ZZ^{n_r}$, put
	$L^{\otimes u}=\bigotimes_{i=1}^r \bigotimes_{j=1}^{n_i} L_{i,j}^{\otimes u_{i,j}}$
	(with the convention that $L_{i,j}^{\otimes \ell}=(L_{i,j}^\vee)^{\otimes (-\ell)}$ if $\ell<0$).
	Then  
	\[
	S\left(\bigoplus_{j=1}^{n_1}L_{1,j},\dots,\bigoplus_{j=1}^{n_r} L_{r,j}\right)\cong \bigoplus_{t=1}^N  L^{\otimes u_t} .
	\]
\end{lemma}

\begin{proof}
	We prove the lemma for $r=1$, writing $L_j=L_{1,j}$, $x_{j}=x_{1,j}$ and $n=n_1$. 
	Extending the argument to general $r$ is a matter of extra bookkeeping.
	We continue from the end of the proof of Lemma~\ref{LM:monomial-positive}. For $i=1,\dots,N$ let $u_i\in\ZZ^n$ be the vector 
	satisfying $\chi_i(\operatorname{diag}(x_1,\dots,x_n))= x^{u_i}:=x_1^{u_{i,1}}\cdots x_n^{u_{i,n}}$.

	Let $\{U_i\}_{i\in I}$ be an open covering of $X$ such that $L_1,\dots,L_n$
	trivialize over all of the $U_i$. For every $i\in I$ and $s\in \{1,\dots,n\}$, choose
	an isomorphism  $\psi^{(s)}_i:L_s|_{U_i}\to \calO_{U_i}$,
	and for all $i,j\in I$ and $s$, let $U_{ij}=U_i\cap U_j$
	and
	$\vphi_{ij}^{(s)}:\calO_{U_{ij}}\to \calO_{U_{ij}}$ be $\psi_i^{(s)}|_{U_{ij}}\circ (\psi_{j}^{(s)})^{-1}|_{U_{ij}}$. In addition, let $\vphi_{ij}=\operatorname{diag}(\vphi_{ij}^{(1)},\dots,\vphi_{ij}^{(n)})$. Then $V:=L_1\oplus\cdots\oplus L_n$ is isomorphic
	to the vector bundle obtained by patching $\{\calO_{U_i}^n/U_i\}_{i\in I}$
	along the maps $\{\vphi_{ij}\}_{i,j}$, which satisfy $\vphi_{ik}=\vphi_{ij}\circ \vphi_{jk}$
	on $U_i\cap U_j\cap U_k$.
	
	Since $S$    
	is compatible with pullbacks, this means  that $W:=S(\bigoplus_{j=1}^n L_{ j})$
	is obtained by patching $\{S(\calO_{U_i}^n)/U_i\}_{i\in I}$
	along $\{S\vphi_{ij}\}_{i,j\in I}=\{\rho_S(\vphi_{ij})\}_{i,j\in I}$. 
	Setting $\vphi_{ij}^u:=\prod_{s=1}^n (\vphi_{ij}^{(s)})^{u_s}$,
	we have 
	$\rho_S(\vphi_{ij}) =\operatorname{diag}(\vphi_{ij}^{u_1},\dots,\vphi_{ij}^{u_N})$
	(see the proof of Lemma~\ref{LM:monomial-positive}).
	Thus, $W$ decomposes as $\bigoplus_{t=1}^N M_t$, where $M_t$
	is the line bundle glued from  $\{\calO_{U_i} /U_i\}_{i\in I}$ along
	$\{\vphi^{u_t}_{ij}\}_{i,j}$. This line bundle is precisely $L^{\otimes u_t}$,
	so we are done. 
\end{proof}

We henceforth restrict to the case $r=1$.
In general, the symmetric Laurent polynomial of a functor $S:\VB_n\to \VB_N$
does not determine $S$ up to natural isomorphism (equiv.\ $\rho_S$ up to isomorphism). 
Indeed, the restrictions
of the $k$-th symmetric power   and the $k$-th divided power to $\VB_n$ 
have the same symmetric polynomials, but are not isomorphic
in general. The following proposition gives two special cases in which $g_S$   determines
$S:\VB_n\to \VB_N$ up to isomorphism. 

\begin{prop}\label{PR:poly-char-dir-sum-and-ext-power}
	Let $S:\VB_n\to \VB_N$ be a functor,  and $k,r\in \ZZ_{\geq 0}$. 
	\begin{enumerate}[(i)]
		\item If $g_S=e_k(x_1,\dots,x_n)+r$ (so that $N={n\choose k}+r$), 
		then $S\cong \extp^k\oplus (S^0)^{\oplus r}$.
		\item If $g_S=k\cdot e_1(x_1,\dots,x_n)+r$ (so that $N=nk+r$), then $S\cong \id^{\oplus k}\oplus (S^0)^{\oplus r}$.
	\end{enumerate}
\end{prop}

We shall need a lemma.

\begin{lemma}\label{LM:equivariance}
	Suppose that $\GL_n$ acts on the flat affine  $\ZZ$-schemes
	$X$ and $Y$. Let $f:X\to Y$ be a morphism such that its base-change
	along $\Spec \QQ\to \Spec \ZZ$ is $\GL_{n,\QQ}$-equivariant.
	Then $f$ is $\GL_n$-equivariant.
\end{lemma}

\begin{proof}
	Denote the action morphisms $\GL_n\times X\to X$ and $\GL_n\times Y\to Y$
	by $\alpha$ and $\beta$, respectively. The equivariance of $f$ is equivalent
	to saying that the diagram on the left commutes. 
	\[
	\xymatrix{
		\GL_n\times X  \ar[r]^-\alpha \ar[d]^{\id \times f} &
		X \ar[d]^f \\
		\GL_n\times Y  \ar[r]^-\beta &
		Y
	}
	\qquad
	\xymatrix{
		\calO(\GL_n\times X)   &
		\calO(X)  \ar[l]_-{\alpha^*} \\
		\calO(\GL_n\times Y) \ar[u]_{(\id \times f)^*} &
		\calO(Y) \ar[l]_-{\beta^*} \ar[u]_{f^*}
	}
	\]
	This, in turn, is equivalent to checking that the diagram on the right commutes.
	Since $\GL_n\times X$, $X$, $\GL_n\times Y$, $Y$ are all flat over $\ZZ$,
	their function rings are torsion-\-free as $\ZZ$-modules.
	It is therefore enough to verify that the square on the right commutes after tensoring with $\QQ$
	(over $\ZZ$), and this follows from our assumption 
	that $f_{\QQ}:X_{\QQ}\to Y_{\QQ}$ is $\GL_{n,\QQ}$-equivariant. 
\end{proof}

\begin{proof}[Proof of Proposition~\ref{PR:poly-char-dir-sum-and-ext-power}]
	Let $\rho:\GL_n\to \GL_N$ be the representation corresponding to $S$,
	and let $\rho_{\QQ}:\GL_{n,\QQ}\to \GL_{N,\QQ}$ be its base-change to $\QQ$.
	By the well-known classification of representations of $\GL_{n,\QQ}$ (\cite[Chp.~22]{Milne_2017_algebraic_groups},
	for instance),
	the polynomial $g_S$ does determine $\rho_{\QQ}$ up to isomorphism.
	We may therefore assume in (i) (resp.\ (ii)), that $\rho_{\QQ}$ is induced
	by the functor $\extp^k\oplus (S^0)^{\oplus r}$
	(resp.\ $\id^{\oplus k}\oplus (S^0)^{\oplus r}$).
	 
	In what follows, by a representation of $\GL_n$ on a finitely generated free
	$\ZZ$-module $L$, we mean a linear action of $\GL_n$ on the $\ZZ$-affine space
	$\BA(L)$ underlying $L$. (By fixing a $\ZZ$-basis for $L$, we may identify
	$\BA(L)$ with $\BA^N_{\ZZ}$ for $N=\rank L$.)
	
	(i) Let $L=S(\ZZ^n)$. Then $L\otimes_{\ZZ}\QQ\cong S(\QQ^n)\cong \extp^k\QQ^n\oplus \QQ^r$ as 
	representations of $\GL_{n,\QQ}$, where the action on $\QQ^r$ is trivial. 
	We may therefore think of $L$ as a lattice inside $\extp^k\QQ^n\oplus \QQ^r$.
	By restricting $\rho$ to the diagonal torus $T\subseteq \GL_n $, we see that $L$ decomposes
	as $L=\bigoplus_{\chi\in X^*(T)} L_\chi$, where $X^*(T)$ is the character group of $T$,
	and $T$ acts via $\chi$ on $L_\chi$. 
	Writing $\extp^k\QQ^n\oplus \QQ^r=\bigoplus_{\chi\in X^*(T_{\QQ})}V_\chi$ for the corresponding decomposition
	of $S(\QQ^n)$, each $L_\chi$ must be a lattice in $V_\chi$.
	Let $e_1,\dots,e_n$ denote the standard basis of $\QQ^n$, and put $e_{i_1,\dots,i_k}=(e_{i_1}\wedge\dots\wedge e_{i_k},\vec{0})\in \extp^k\QQ^n\oplus \QQ^r$. By inspecting the action of $T$
	on $\extp^k\QQ^n\oplus \QQ^r$, we see that $V_1=0\oplus \QQ^r$,
	and for $\chi\neq 1$,
	the nonzero $V_\chi$
	are the $1$-dimensional spaces spanned by
	all the $e_{i_1,\dots, {i_k}}$ with $1\leq i_1<\dots<i_k\leq n$.
	Thus, there are nonzero rational numbers $\{\alpha_{i_1,\dots,i_k}\}_{1\leq i_1<\dots<i_k\leq n}$
	and a lattice $M\subseteq \QQ^r$
	such that $L=(\bigoplus_{i_1<\dots<i_k}\ZZ \alpha_{i_1,\dots,i_k} e_{i_1,\dots, {i_k}})\oplus M$.
	
	For every $i_1<\dots<i_k$ and $j_1<\dots<j_k$ in $\{1,\dots,n\}$,
	there is $g\in \GL_n(\ZZ)$ such that $g e_{i_\ell}=e_{j_\ell}$ for all $\ell$,
	and as a result $\rho( g) e_{i_1,\dots,i_k}=e_{j_1,\dots,j_k}$. Since $L$ is stable
	under $\rho( g)$, this means that $ \alpha_{j_1,\dots,j_k}\ZZ= \alpha_{i_1,\dots,i_k}\ZZ$.
	As this holds for all $i_1<\dots<i_k$ and $j_1<\dots<j_k$, we conclude that 
	all the $\alpha_{i_1,\dots,i_k}$
	are the same up to sign, hence  $L=\alpha\cdot \extp^k \ZZ^n\oplus M$ for some 
	nonzero $\alpha\in \Q$.
	
	Choose an isomorphism $\beta:\ZZ^r\to M$.
	Then $\alpha\,\id_{\extp^k \ZZ^n}\oplus \beta$ determines  an isomorphism
	$f:\BA(\extp^k \ZZ^n\oplus \ZZ^r)\to \BA(L)$ that becomes $\GL_{n,\QQ}$-equivariant
	after base-changing to $\QQ$. By Lemma~\ref{LM:equivariance}, $f$ is $\GL_n$-equivariant, so we are
	done.

	(ii) Again let $L=S(\ZZ^n)$ and view it as a lattice in $S(\QQ^n)\cong (\QQ^k)^{\oplus n}\oplus \QQ^r$,
	where the action of $\GL_{n,\Q}$ on $(\QQ^k)^{\oplus n}\oplus \QQ^r$
	is given by 
	\[(\alpha_{i j})_{i,j}\cdot ((u_1,\dots,u_n),v)=((\sum_j\alpha_{1j}u_j,\dots,\sum_j\alpha_{nj} u_j),v)\] 
	for an $n\times n$ matrix $(\alpha_{ij})_{i,j}$ and $u_1,\dots,u_n\in \QQ^k$, $v\in\QQ^r$.
	Repeating the argument with characters from (i),
	we see that $L=(\bigoplus_{i=1}^n L_i)\oplus M$, where $L_1,\dots,L_n$ are lattices in $\QQ^k$
	and $M$ is a lattice in $\QQ^r$.
	By looking at the action of a matrix $g\in \GL_n(\Z)$ swapping $e_i$ and $e_j$ and fixing all other $e_\ell$,
	we see that $L_i\subseteq L_j$, so all the $L_i$ are equal to the same lattice $L_0\subseteq \QQ^k$.
	Fix isomorphisms $\alpha:\ZZ^k\to L_0$ and $\beta:\ZZ^r\to M$.
	Then $\alpha^{\oplus n}\oplus \beta$ determines an isomorphism
	$ \BA((\ZZ^{k})^{\oplus n}\oplus \ZZ^r)\to \BA(L)$
	that is  $\GL_{n,\QQ}$-equivariant
	after base-change to $\QQ$.
	We finish by applying Lemma~\ref{LM:equivariance}.
\end{proof}

\subsection{Characteristic Classes}\label{subsec:Chern}

We refer to \cite{Fulton1998_intersection_theory_2nd_ed} for an extensive discussion.

Suppose that $X$ is a smooth variety over a field $K$.
Let $\CH^*X=\bigoplus_{i\geq 0}\CH^iX$ denote the Chow ring of
$X$.
Given a vector bundle $V$ of rank $n$ over $X$, its  Chern classes
are denoted $c_0(V),c_1(V),c_2(V),\dots$, where $c_i(V)\in \CH^i(X)$,
and its total
Chern class is $c_\bullet(V)=\sum_{i\geq 0}(-1)^i c_i(V)$.
Likewise, the Segre classes of $V$ are denoted
$s_0(V),s_1(V),s_2(V),\dots$, where $s_i(V)\in \CH^i(X)$,
and the total Segre class is $s_\bullet(V)=\sum_{i\geq 0}s_i(V)$.
Recall that in $\CH^*X$, we have
\[
s_\bullet(V)=c_\bullet(V)^{-1}.
\]

\begin{remark}\label{RM:Segre-sign-convention}
	In some sources, e.g.\ \cite{Fulton1998_intersection_theory_2nd_ed}, 
	the Segre classes are  defined so that $s_\bullet(V)$ is the inverse
	of $\sum_{i\geq 0} c_i(V)$, rather than $\sum_{i\geq 0} (-1)^i c_i(V)$.
	In the notation of such sources, the $i$-th Segre class is $(-1)^i s_i(V)$ in our notation
	(whereas Chern classes are the same).
	Our sign convention makes $s_n(V)$ agree  with the Schur class $s_{(n)}(V)$
	defined below.
\end{remark}

Given a symmetric polynomial $f\in  \Lambda$, we denote by $f(V)$ the \emph{characteristic class} of
$V$ corresponding to $f$   defined as follows. Write $f=\sum_{\mu \in \Par}\alpha_{\mu}e_{\mu_1}e_{\mu_2}\dots e_{\mu_{\ell(\mu)}}$ with $\{\alpha_\mu\}_{\mu}\subseteq \Z$, and let
\[f(V)=\sum_{\mu} \alpha_{\mu}c_{\mu_1}(V)c_{\mu_2}(V)\dots c_{\mu_{\ell(\mu)}}(V)\in \CH^{*}X.\] 
If $V$ is a sum of line bundles $L_1,\dots,L_n$ and $\{\xi_i=c_1(L_i)\}_{i=1,\dots,n}$
are the corresponding Chern roots, then $f(V)$ also equals $f(\xi_1,\dots,\xi_n)$.
When $f$ is a Schur function $s_\lambda$, the class $s_\lambda(V)$ is known as
the \emph{Schur class} of $V$ corresponding to $\lambda$; it lives in $\CH^{|\lambda|}X$.
For example, $s_{(1^k)}(V)=c_k(V)$.
Conveniently, the Schur class $s_{(n)}(V)$ coincides
with the Segre class $s_n(V)$, so there is no risk of confusion.

If $\psi:Y\to X$ is a $K$-morphism
from a smooth $K$-scheme $Y$ to $X$, 
then the image of $f(V)$ under $\psi^*:\CH^*X\to \CH^*Y$ is $f(\psi^*V)$.

Given a multisymmetric polynomial $g\in \Lambda(n_1,\dots,n_r)$ (see \S\ref{subsec:multisim})
and vector bundles $V_1,\dots,V_r$ over $X$ with $\rank V_i=n_i$ for all $i$,
we similarly define a class
\[g(V_1,\dots,V_r)\in \CH^*X.\] 
More precisely, we use the fact that
$\Lambda(n_1,\dots,n_r)\cong \bigotimes_{i=1}^r \Lambda(n_i)$
is freely generated over $\ZZ$ by 
the elements of the form $e_{k}(x_{i,1},\dots,x_{i,n_i})$ ($i\in\{1,\dots,r\}$, $k\in \{1,\dots,n_i\}$),
and set $e_{k}(x_{i,1},\dots,x_{i,n_i})(V_1,\dots,V_r)=c_k(V_i)$.
If $\{\xi_{i,j}\}_{j=1,\dots,n_i}$ are Chern roots of $V_i$,
then we also have $g(V_1,\dots,V_r)=g(\{\xi_{1,j}\}_j,\dots,\{\xi_{r,j}\}_j)$.

Let $R$ be a ring smooth over $K$.
When talking about characteristic  classes 
of a projective $R$-module, we mean the respective characteristic classes of its corresponding vector bundle over $\Spec R$.


\subsection{Affine-Space Fibrations}
\label{subsec:aff-fib}

Recall that a morphism of schemes $f:Y\to X$ is said to be an \emph{affine-space fibration}
if $X$ has an open covering $\{U_i\}_{i\in I}$
such that for every $i\in I$, there is $n_i\in\NN$ such that
$f^{-1}(U_i)\cong \mathbb{A}^{n_i}_{U_i}$ as $U_i$-schemes.
Some nontrivial examples of affine-space fibrations will appear later in this work.
The only fact that we shall need about affine-space fibrations is the following:
If $f:Y\to X$ is an affine-space fibration and $X$ is smooth over a field $K$,
then $Y$ is also smooth over $K$ and the induced map $f^*:\CH^* X\to \CH^* Y$
is an isomorphism   \cite[\href{https://stacks.math.columbia.edu/tag/0GUB}{Tag 0GUB}]{stacks_project}.

\section{Number of Generators}
\label{sec:num-of-gens}

Let $M$ be a module over a ring $R$.
As usual, a subset $S\subseteq M$ is said to generate $M$ if
$M=\sum_{s\in S} Rs$. We let $\gen(M)$ or $\gen_R(M)$ stand for the smallest
possible cardinality of such an $S$, and say that $M$ is \emph{$n$-generated} if $\gen(M)\leq n$.

Given a scheme $X$, an   $\calO_X$-module $\calM$, and a set of global sections $S\subseteq \Gamma(X,\calM)$, we say that $S$ generates $\calM$ if the $\calO_X$-module map $(\alpha_s)_{s\in S}\mapsto \sum_s\alpha_s s: \bigoplus_{s\in S} \calO_X\to \calM$ is surjective. We define $\gen(\calM)$ 
similarly, except that when $\calM$ is not generated by global sections, we set
$\gen(\calM)=\infty$. When $X=\Spec R$ and $\calM$ is the quasi-coherent
sheaf induced by an $R$-module $M$, a set $S\subseteq M=\Gamma(X,\calM)$ generates
$M$ as an $R$-module if and only if it generates $\calM$ as an $\calO_X$-module 
\cite[\href{https://stacks.math.columbia.edu/tag/01BH}{Tag 01BH}, claim (2)]{stacks_project}.

Whether a set of global sections $S\subseteq \Gamma(X,\calM)$ generates $\calM$ can be checked
at the stalks. When $\calM$ is of finite type, it can moreover be checked at the residue fields
of $X$. Formally:

\begin{prop}[{cf.\ \cite[Lm.~2.1]{First2017_number_of_generators}}]
\label{PR:local_generation}
Let $X$ be a scheme, let $\calM$ be a finite type $\calO_X$-module,
and let $m_1,\dots,m_t\in \Gamma(X,\calM)$. For $x\in X$,
let $\calM(x)=\calM_x\otimes_{\calO_{X,x}}\kappa(x)$,
where $\kappa(x)$ is the residue field of $X$ at $x$, and let $m_i(x)$ be the image
of $m_i$ in $\calM(x)$. Then $m_1,\dots,m_t$ generate $\calM$
if and only if $m_1(x),\dots,m_t(x)$ generate the $\kappa(x)$-vector space $\calM(x)$
for every $x\in X$.
\end{prop}

\begin{proof}
	The sections $m_1,\dots,m_t$ generate $\calM$
	if and only if they generate the stalk $\calM_x$ for every $x$.
	By Nakayama's Lemma, the latter is equivalent to 
	$m_1(x),\dots,m_t(x)$ generating $\calM(x)$ over $\kappa(x)$.
\end{proof}

To illustrate how Proposition~\ref{PR:local_generation} may be applied, let us prove
Swan's result from the introduction in the generality of line bundles
over schemes. This is essentially Swan's original proof.

\begin{proof}[Proof of Proposition~{\ref{PR:Swans_trick}}]
	Recall that we are given a line bundle $L$ over a scheme $X$
	and $r$ global sections $v_1,\dots,v_r\in\Gamma(X,L)$
	which generate $L$. 
	We need to show that $\gen(L^{\otimes a})\leq r$ for all $a\in \NN$.	
	We claim that $v_1^{\otimes a},\dots,v_r^{\otimes a}$ generate $L^{\otimes a}$. Indeed, by Proposition~\ref{PR:local_generation}, it is enough
	to check this at the residue field of every $x\in X$. 
	That is, it is enough to prove our claim when $L$
	is a $1$-dimensional vector space over a field $K$. In this case, the claim holds because at least one of the $v_i$ is nonzero.
\end{proof}

The following upper bound on the number of generators is due to O.~Forster \cite{Forster1964}
in the module case and is  
considered as folklore in
the vector-bundle case.

\begin{prop}\label{PR:FS_bound_on_num_gens}
(i) Let $R$ be a noetherian ring of Krull dimension $d$, and let
$P$ be a rank-$n$ projective $R$-module. Then $\gen(P)\leq d+n$.

(ii) Let $X$ be a scheme of finite type over an infinite field $K$,
and let $V$ be a globally generated   vector bundle over $X$.
Then $\gen(V)\leq  \rank V+\dim X $.
\end{prop}

\begin{proof}
See \cite{Forster1964} or \cite{Swan1967} for
(i). See \cite[Thm.~7.7]{First2024_highly_versal_tors} for (ii).
\end{proof}

While Forster's upper bound is optimal in general \cite[Thm.~4]{Swan1962_vec_buns_proj_mods},
it has many improvements 
holding under extra assumptions; see  \cite{First2017_number_of_generators} for a survey.
In particular, a recent improvement of Proposition~\ref{PR:FS_bound_on_num_gens}(i) replaces
the dimension of $X$ with its \emph{$\BA^1$-cohomological dimension} when
$X$ is affine and smooth over a perfect field.

\begin{thm}[{\cite[Thm.~A, Remark~1]{Asok2026_efficient_generation_projective_modules_preprint}}]
	\label{TH:ASSO_bound}
	Let $K$ be a perfect field and let $X$ be a smooth affine $K$-scheme
	of $\BA^1$-cohomological dimension $\leq d$.
	Let $V$ be a   vector bundle over $X$.
	Then $\gen(V)\leq  \rank V+d $.
\end{thm}

We refer to  \cite[\S1.2]{Asok2026_efficient_generation_projective_modules_preprint} 
or
\cite[Dfn.~3.5.3]{Asok2023vector_bundles}  
for the 
definition of the $\BA^1$-cohomological
dimension. Here, we shall only need the following fact about it: 
If $f:X\to Y$ is an affine-space fibration of smooth $K$-schemes, then the $\BA^1$-cohomological
dimension of $X$ is at most $\dim Y$
\cite[Exam.~3.5.4]{Asok2023vector_bundles}. In particular, the $\BA^1$-cohomological dimension of $X$
is at most $\dim X$.

\medskip

The next proposition will be our main tool in establishing lower bounds
on the number of generators. It is known to experts, but we are not aware of it being 
explicitly stated in the literature; see \cite[Cor.~3.16]{Murthy1994_zero_cycles_and_proj_modules},
\cite[Lm.~5.4]{First2024_torsors_versal_aff_var_preprint}
for some special cases.

\begin{prop}\label{PR:Segre_obstruction}
Let $X$ be a smooth variety over a field,
let $V$ be a   vector bundle, and let $m\in\Z_{\geq 0}$. 
If $s_m(V)\neq 0$ in $\CH^mX$,
then $\gen(V)\geq \rank(V)+m$.
\end{prop}

\begin{proof}
This is equivalent to showing that if $\gen(V)<\rank(V)+m$,
then $s_m(V)=0$. When the former holds, there is a short exact
sequence of vector bundles on $X$,
\[
0\to K\to \cO_X^{\rank(V)+m-1}\to V\to 0.
\]
Thus, in $\CH^*X$, we have
$c_\bullet(K)c_\bullet(V)=c_\bullet(\cO_X^{\rank(V)+m-1})=1$,
which means $s_\bullet(V)=c_\bullet(K)$, and in particular $s_m(V)=(-1)^m c_m(K)$.
But $c_m(K)=0$, because $\rank K<m$.
\end{proof}

\begin{remark}\label{RM:Segre-classes}
(i) The converse of Proposition~\ref{PR:Segre_obstruction} is false. That is, $s_m(V) = 0$ does not imply that $V$ is globally generated by $ \rank V +m - 1$ elements, even if we assume that $V$
is globally generated or  that $X$ is affine. 
Indeed, taking $m = 1$, a non-free stably-free module $V$ has trivial Segre classes but is not generated by $\rank(V)$ elements; see \cite{Raynaud1968_univ_stably_free_module} for such examples. We expect that stably-free modules should yield counterexamples
for every $m\geq 1$.

(ii) There are other characteristic classes of vector bundles $V$
that can be used to obstruct generation by less than $\rank(V)+m$
elements. A silly example is $s_{m}(V)c_1(V)$.
However, we show later in Remark~\ref{RM:Segre_explains_all} that all of these classes vanish
when $s_m(V),s_{m+1}(V),\dots$ vanish, as is clearly the case for $s_{m}(V)c_1(V)$.
\end{remark}

\section{A Logarithmic Plethysm}\label{sec:plethysm}

Motivated by Proposition~\ref{PR:Segre_obstruction}, we would like to describe
the Segre classes of $S (V_1,\dots,V_r)$,  for a functor
$S:\VB_{n_1,\dots,n_r}\to \VB_N$ (see \S\ref{subsec:VBn-dfn})
and vector bundles $V_1,\dots,V_r/X$,  in terms of the characteristic classes
of $V_1,\dots,V_r$.
To that end, we introduce a variation on the plethysm operation, which we call \emph{logarithmic plethysm}.

Let $f\in\Lambda$ and $g\in \Lambda  (n)$,
and suppose that $g$ is monomial positive. 
Then we can write $g$ as a sum of monic   monomials $g=\sum_{i=1}^t M_i$ (i.e., each
monomial $M_i$ has coefficient $1$). Recall that the \emph{plethysm} $f[g]\in \Lambda(n)$ is the symmetric
function obtained 
by substituting the monomials $M_1,\dots,M_t$ into $f$, namely,
\[
f[g]:=f(M_1,\dots,M_t).
\]
We consider a variation of this operation
where, informally, we substitute     logarithms of the monomials $M_1,\dots,M_t$
into $f$. 
Formally, if $M_i=x_1^{a_1}x_2^{a_2}\cdots x_n^{a_n}$,
set $m_i=a_1x_1+\dots+a_n x_n$ (which may be thought of as a logarithm of $M_i$), and define
\[
f\{g\}=f(m_1,\dots,m_t)\in \Lambda(n).
\]
This definition also makes sense when $g$ 
is a monomial positive multisymmetric Laurent polynomial in $\Lambda^{\pm}(n_1,\dots,n_r)$ (see \S\ref{subsec:multisim}),
and then $f\{g\}$ lives in $\Lambda(n_1,\dots,n_r)$ (even when $g$ is not a polynomial).
We call the operation $(f,g)\mapsto f\{g\}$ \emph{logarithmic plethysm}.  

We caution that while the `ordinary' 
plethysm operation $f[g]$ also makes sense when $g$
is a monomial positive symmetric polynomial in countably many
variables, i.e.\ $g\in\Lambda$, and can even
be extended to all $g\in \Lambda$,
the logarithmic plethysm is
defined only when $g$ has finitely many variables and is monomial positive.

\begin{thm}\label{TH:Segre_classes_of_Schur_func}
Let $X$ be a smooth variety over a field $K$, let $V_1,\dots,V_r/X$ be   vector bundles of respective
ranks $n_1,\dots,n_r$, let $S:\VB_{n_1,\dots,n_r}\to \VB_N$ be a functor,
and let $g=g_S\in \Lambda^{\pm}(n_1,\dots,n_r)$ be its   multisymmetric Laurent polynomial
(see \S\ref{subsec:VBn-dfn}).
Then, for every symmetric polynomial $f\in \Lambda$, we have
\[
f(S (V_1,\dots,V_r))=(f\{g \})(V_1,\dots,V_r)
\]
in $\CH^*X$. In particular,    $f(S^g (V_1,\dots,V_r))=(f\{g \})(V_1,\dots,V_r)$, where $S^g$ is the Schur multifunctor associated to $g$ (\S\ref{subsec:multisim}).
\end{thm}

\begin{proof}	
	We first reduce to the case where $V_1$ is a direct sum of $n$ line bundles.
	By the Splitting Principle \cite[pp.~51, 54]{Fulton1998_intersection_theory_2nd_ed}, we may assume that $V_1$ 
	has a filtration  whose graded
	pieces are   line bundles. 
	Moreover, since $X$ is smooth over a field, it  
	has an ample family of line bundles, so by a result of Thomason
	\cite[Prop.~4.4, Rmk.~4.3.1]{Weibel989_homot_alg_K_thy}, 
	there is an affine-space fibration $f:X'\to X$ (see \S\ref{subsec:aff-fib}) such that $X'$ is affine.
	In particular, $f^*:\CH^* X\to \CH^* X'$ is an isomorphism. Replacing  $X$ with $X'$,
	we may assume that $X$ is affine. Therefore, the filtration of $V_1$  splits, and we conclude that
	$V_1$ is a direct sum of line bundles.

	Repeating the argument of the last paragraph for $V_2,\dots,V_r$,
	we may assume that each $V_i$ decomposes as a sum of line bundles
	$V_i=\bigoplus_{j=1}^{n_i} L_{i,j}$.

	Let $\xi_{i,1},\dots,\xi_{i,n_i}$ be the Chern roots of $V_i$ corresponding to 
	the splitting $V_i=\bigoplus_{j=1}^{n_i} L_{i,j}$, and
	write $g$ as a sum of monomials $g=\sum_{t=1}^N x^{u_t}$ as in  Lemma~\ref{LM:functor-sum-of-line-buns}.
	By that lemma,  
	$S(V_1,\dots,V_r)\cong\bigoplus_{t=1}^N L^{\otimes u_t}$, where $L^{\otimes u}=\bigotimes_{i=1}^r
	\bigotimes_{j=1}^{n_i} L_{i,j}^{\otimes u_{i,j}}$.
	Therefore, the Chern roots of $S(V_1,\dots,V_r)$ w.r.t.\ this decomposition 
	are the classes $\{\sum_{i=1}^r\sum_{j=1}^{n_i} (u_t)_{i,j}\xi_{i,j} \}_{t=1,\dots,N}$.
	Consequently, 
	\[\textstyle{f(S(V))=f(\{\sum_{i=1}^r\sum_{j=1}^{n_i} (u_t)_{i,j}\xi_{i,j} \}_{t=1,\dots,N})},\]
	which is precisely $f\{g\}(\{\xi_{1,j}\}_j,\dots,\{\xi_{r,j}\}_j)=f\{g\}(V_1,\dots,V_r)$.  
\end{proof}

The following Schur positivity result is essentially
due to Pragacz \cite[Cor.~7.2]{Pragacz1996}
and  
Fulton--Lazarsfeld
\cite{Fulton1983_positive_polys_for_ample_bundles}.

\begin{thm}\label{TH:Schur_pos}
	Let $\lambda,\mu_1,\dots,\mu_r$ be partitions, and let $n_1,\dots,n_r $ be integers
	such that $\ell(\mu_i)\leq n_i$ for all $i$.
	Then 
	the logarithmic plethysm $s_\lambda\{s_{\mu_1,\dots,\mu_r}^{n_1,\dots,n_r}\}$
	(notation as in \S\ref{subsec:multisim})
	is Schur positive or $0$ in $\Lambda(n_1,\dots,n_r)$. 
\end{thm}

\begin{proof}
	We treat the case $r=1$; the general case is similar, but with extra index tracking.
	Put $n=n_1$.
	Let $V$ be a rank-$n$ vector bundle.
	By \cite[Cor.~7.2]{Pragacz1996},
	we have $s_\lambda(S^\mu(V))=\sum_{\nu} c_{n,\lambda,\mu,\nu} s_\nu(V)$
	for some non-negative integers $c_{n,\lambda,\mu,\nu} $  not depending on $V$.
	By Theorem~\ref{TH:Segre_classes_of_Schur_func}, this means
	that the characteristic classes
	corresponding to $s_\lambda\{s_\mu(x_1,\dots,x_n)\}$
	and $\sum_{\nu} c_{n,\lambda,\mu,\nu} s_\nu(x_1,\dots,x_n)$
	agree on every rank-$n$ vector bundle $V$. 
	The theorem the follows by taking $V$ to be a vector bundle with Chern roots
	that are algebraically independent up to a sufficiently large degree $N$ depending on $\lambda$ and  $\mu$.
	(Concretely, consider $X=\mathbb{P}^N\times\dots\times \mathbb{P}^N$ [$n$ copies] over $\CC$, and let 
	$V=\bigoplus_{i=1}^n p_i^*\calO_{\mathbb{P}^N}(1)$, where $p_i:X\to \mathbb{P}^N$ is the $i$-th
	projection.)	
\end{proof}

We proceed  with establishing some facts about   logarithmic plethysms.

\begin{lemma}\label{lemma:plethysm_sum}
	Let $f,g\in \Lambda^{\pm}(n_1,\dots,n_r)$ be monomial positive.
	Then  
    \[
        h_m\{f+g\}=\sum_{k=0}^m h_k\{f\}h_{m-k}\{g\}.
    \]
\end{lemma}

\begin{proof}
    Fix $m \ge 1$. From the monic monomials of $f$ and $g$, we obtain two sets of linear forms to be substituted into $h_m$. Let these be $\{F_1, \dots, F_\ell\}$ and $\{G_1, \dots, G_t\}$, respectively. 
    Then 
    \begin{align*}
    h_m\{f+g\}&=h_m(F_1,\dots,F_\ell,G_1,\dots,G_t)
    \\
    &=\sum_{k=0}^m h_k(F_1,\dots,F_\ell) h_{m-k}(G_1,\dots,G_t)=\sum_{k=0}^m h_k\{f\}h_{m-k}\{g\}
    \qedhere
    \end{align*}
\end{proof}

\begin{cor}\label{CR:Schur_pos}
	Let   $g\in \Lambda(n_1,\dots,n_r)$ be Schur positive.
	Then $h_m\{g\}$ is Schur positive or $0$ for every $m\geq 0$.
\end{cor}

	We remark that $h_m\{g\}=0$ if and only if $g$ is    a constant polynomial and $m\geq 1$.

\begin{proof}
	Again, we treat only the case $r=1$ to avoid cumbersome notation. Put $n=n_1$.
	Write $g=\sum_{j=1}^t s_{\mu_j}(x_1,\dots,x_n)$ for partitions
	$\mu_1,\dots,\mu_t$ of length $\leq n$.
	We prove the corollary by induction on $t$.
	The base case $t=1$ is Theorem~\ref{TH:Schur_pos}.
	Suppose now that $t>1$, and put $g_1=\sum_{j=2}^t s_{\mu_j}(x_1,\dots,x_n)$.
	By Lemma~\ref{lemma:plethysm_sum}, 
	$h_m\{g\}=\sum_{k=0}^m h_k\{s_{\mu_1}(x_1,\dots,x_n)\}h_{m-k}\{g_1\}$.
	The induction hypothesis and Theorem~\ref{TH:Schur_pos} imply
	that $h_k\{s_{\mu_1}(x_1,\dots,x_n)\}$ and $h_{m-k}\{g_1\}$ are Schur positive
	or $0$ for all $k$, and thanks to the Littlewood--Richardson rule, so is $h_m\{g\}$.
\end{proof}

\begin{cor}\label{cor:support_additivity}
	Let $f,g\in\Lambda(n_1,\dots,n_r)$ be monomial positive multisymmetric polynomials
	such that $h_k\{f\}$ and $h_k\{g\}$ are Schur positive or $0$
	for all $k\leq m$. (For example, this holds if $f$ and $g$
	are Schur positive, cf.\ Corollary~\ref{CR:Schur_pos}.)
    Then $h_m\{f+g\}$ is Schur positive or $0$ and
    \[
        \supp h_m\{f+g\} \supseteq \supp h_m\{f\}  \cup \supp h_m\{g\}.
    \]
\end{cor}

\begin{proof}
    By Lemma~\ref{lemma:plethysm_sum},
    $
        h_m\{f+g\}=\sum_{k=0}^m h_k\{f\}h_{m-k}\{g\}
    $.
    The Littlewood--Ri\-chard\-son rule and the Schur-positivity assumption imply that all the summands $h_k\{f\}h_{m-k}\{g\}$ are Schur positive or $0$, so $h_m\{f+g\}$ is Schur positive or $0$. 
    The statement
	about the support follows by    
    considering the summands corresponding to $k=0$ and $k=m$.
\end{proof}

	\begin{prop}\label{PR:plethysm-zero-sub}
		Let $f\in \Lambda(n_1,\dots,n_r)$ be Schur positive,
		and let $f_0=f|_{x_{r,n_r}=0}\in \Lambda(n_1,\dots,n_{r-1},n_r-1)$.
		Then  for every $m\geq 0$, we have
		\[
		\supp h_m \{f\}\supseteq \supp h_m\{f_0\}.
		\]
	\end{prop}

	\begin{proof}
		Let $f_1=f|_{x_{r,n_r}=1}$. It follows from the definition
		of the logarithmic plethysm that $h_m\{f_1\}=h_m\{f\}|_{x_{r,n_r}=0}$.
		By Lemma~\ref{LM:one-substitution},
		$g:=f_1-f_0$,  
		is Schur positive or $0$, and $f_0$
		is Schur positive or $0$ by Lemma~\ref{LM:zero-substitution}. 
		Since $f_1=g+f_0$, Corollary~\ref{cor:support_additivity} tells us that
		\[
		\supp (h_m\{f\}|_{x_{r,n_r}=0}) =
		\supp h_m\{f_1\}\supseteq \supp h_m\{f_0\}.
		\]
		By Lemma~\ref{LM:zero-substitution}, $\supp (h_m\{f\}|_{x_{r,n_r}=0})\subseteq
		\supp h_m\{f\}$, hence we are done.
	\end{proof}

\section{Universal Vector Bundles}\label{sec:generic}

In \S\ref{subsec:univ_bun}, we recall the construction of the universal  $m$-generated  rank-$n$ 
vector bundle, and describe its characteristic classes.
In \S\ref{subsec:generic_bun},
we   do the same for the  affine-base counterpart of this construction --- the generic $m$-generated rank-$n$  projective module. 
Finally, in \S\ref{subsec:families}, we extend everything to 
families of $r$ vector bundles, each having a prescribed rank and number of generators.
These constructions will be used to derive both upper and lower bounds
on number of generators in the next sections.

Throughout, let $m\geq n\geq 1$ be natural numbers and put $t=m-n$.
We let $K$ be a field.

\subsection{The Universal $m$-Generated Rank-$n$ Vector Bundle}
\label{subsec:univ_bun}

Let $\Gr(n,m)$ denote the Grassmannian of $n$-spaces
inside an $m$-space  over the base scheme $\Spec \Z$,
e.g., see \cite[\href{https://stacks.math.columbia.edu/tag/089R}{Tag 089R}]{stacks_project}.
For a ring $R$, the $R$-points of $\Gr(n,m)$ are the rank-$n$ summands of the $R$-module $R^m$. 
Abbreviating $X=\Gr(n,m)$, the locally-free sheaf $\cO_X^m$ has a tautological rank-$n$ subbundle $W(n,m)$ whose sections on an open affine $U=\Spec R$ are the elements of the rank-$n$ summand of $R^m=\Gamma(U,\cO_X^m)$ corresponding to the $U$-point $U\to X$.
By dualizing the inclusion $W(n,m)\to \cO_X^m$, we get
a surjective $\cO_X$-module homomorphism $\cO_X^m\to W(n,m)^\vee$. Thus, $W(n,m)^\vee $
is $m$-generated, and the image of the standard basis   of $\cO_X^m$
in $W(n,m)^\vee$ forms a distinguished generating set which we denote
by $v_1^{(n,m)},\dots,v_m^{(n,m)}$. 
Write
$
V(n,m)=W(n,m)^\vee
$.
The vector bundle $V(n,m)$ over $\Gr(n,m)$ 
is called the \emph{universal $m$-generated rank-$n$ vector bundle}
because of the following universality property.

\begin{prop}[{\cite[Thm.~6.4]{First2024_highly_versal_tors}}]
\label{PR:univ_vec_bun}
Let $X$ be a  scheme, let $V$ be a rank-$n$ vector bundle,
and let $v_1,\dots,v_m\in\Gamma(X,V)$ be global sections generating $V$.
Then there is a unique  morphism $f:X\to \Gr(n,m)$
and a unique isomorphism $\vphi:f^*V(n,m) \to V$ such
that $v_i=\vphi(f^*v_i^{(n,m)})$ for all $i=1,\dots,m$.
\end{prop}

A similar statement holds for $\Gr(n,m)_K:=\Gr(n,m)\times_\Z K$
(the Grass\-mann\-ian  of $n$-spaces in an $m$-space over $K$) 
and $V(n,m)_K:=V(n,m)\times_{\Z} K$ if one replaces ``morphism'' with ``$K$-morphism''.

The universality property of $V(n,m)$ implies that
for any functor $S:\VB_n\to \VB_N$ and any $m$-generated
rank-$n$ vector bundle $V/X$,   the vector bundle  $SV$ is
a specialization of $S(V(n,m))$, and thus $\gen SV\leq \gen S(V(n,m))$.
We will use this observation in the next section to get upper
bounds on $\gen SV$.

We will also establish lower bounds on $\gen S(V(n,m)_K)$  using Proposition~\ref{PR:Segre_obstruction}.
To that end, we now recall the well-known structure of $\CH^*(\Gr(n,m)_K)$ and the characteristic
classes of $V(n,m)_K$. The following proposition summarizes what we shall need.

\begin{prop}\label{PR:Chow-ring-of-Grassmannian}
	With notation as above, put $V=V(n,m)_K$. Then:
	\begin{enumerate}[(i)]
		\item The classes $\{s_\lambda(V )\}_{\lambda\subseteq (t^n)}$
		form a $\ZZ$-basis for $\CH^*(\Gr(n,m)_K)$.
		\item For every partition $\lambda$, we have $s_\lambda(V )=0$
		if $\lambda\nsubseteq (t^n)$.
		\item The map $f\mapsto f(V ):\Lambda\to \CH^*(\Gr(n,m)_K)$
		is a surjective ring homomorphism whose kernel
		is the ideal generated by  $e_{n+1},e_{n+2},\dots$ and $h_{t+1},h_{t+2},\dots$.
	\end{enumerate}
\end{prop} 

\begin{proof}
	(i) This is a special case of \cite[Thm.~14.6.5]{Fulton1998_intersection_theory_2nd_ed}.
	
	(ii) We have  $s_\lambda(V)=0$ whenever $\ell(\lambda)>n$ (e.g., 
	by substituting
	the $n$ Chern roots of $V$ and $\ell(\lambda)-n$ zeroes into $s_\lambda$). Suppose now
	that $\ell:=\ell(\lambda)\leq n$ and $\lambda_1>t$.
	By the Jacobi--Trudi formula, $s_\lambda(V)=\det (h_{\lambda_i-i+j}(V))_{i,j=1,\dots,\ell}
	=\det (s_{\lambda_i-i+j}(V))_{i,j=1,\dots,\ell}$.
	By Proposition~\ref{PR:Segre_obstruction}, the fact that $\gen V\leq n+t$, and our
	assumption $\lambda_1>t$,
	we have  $s_{\lambda_1-1+j}(V)=0$ for all $j\geq 1$, so $s_\lambda(V)=0$.
	
	(iii) Since the $\{e_i\}_{i\geq 1}$ freely generate $\Lambda$,
	and the $h_i$ are determined by 
	the identity $(\sum_{i\geq 0}(-1)^i e_i)(\sum_{i\geq 0} h_i)=1$, 
	the quotient of $\Lambda$ by the ideal 
	generated by $\{e_{i}\}_{i>n}$ and $\{h_i\}_{i>t}$
	is isomorphic to the free commutative $\ZZ$-algebra generated
	by variables $e_1,\dots,e_n,h_1,\dots,h_t$ subject to the relations forced by
	$(\sum_{0\leq i\leq n}(-1)^i e_i)(\sum_{0\leq i\leq t} h_i)=1$ (with $e_0=h_0=1$).
	The claim now 
	follows
	from \cite[Exam.~14.6.6]{Fulton1998_intersection_theory_2nd_ed}.
\end{proof}

\begin{cor}\label{CR:char_class_of_univ_bun}
	With notation as above, let $V=V(n,m)_K$, and
	let $f$ be a symmetric polynomial in $\Lambda$ or $\Lambda(n)$.
	Then $f(V)\neq 0$ in $\CH^*(\Gr(n,m)_K)$
	if and only if $\supp f$ contains a partition $\lambda\subseteq (t^n)$.
\end{cor}

\begin{cor}\label{CR:general_lower_bound}
	Let  $k\in \ZZ_{\geq 0}$, let $S:\VB_n\to \VB_N$ be a functor, and let $g=g_S\in \Lambda^{\pm}(n)$
	be its symmetric Laurent polynomial (see \S\ref{subsec:VBn-dfn}).
	(For example, if $S$ is a Schur functor $S^h$ for $h\in \Lambda$, then $g=h(x_1,\dots,x_n)$.)
	Put $V = V(n,m)_K$ and suppose that 
	\[
	 \supp h_k\{g\} \cap \{\lambda\in \Par\colon \lambda\subseteq (t^n)\}\neq\emptyset.
	\] 
	Then 
	\[
	\gen S V\geq \rank S V+ k=N+k.
	\]
\end{cor}

\begin{proof}
	By Theorem~\ref{TH:Segre_classes_of_Schur_func},
	$s_k(SV)=h_k(SV)=h_k\{g\}(V)$,
	and
	by Corollary~\ref{CR:char_class_of_univ_bun},
	$h_k\{g\}(V)\neq 0$. The corollary
	now follows from Proposition~\ref{PR:Segre_obstruction}.
\end{proof}

We can now show that $V(n,m)$ and $V(n,m)_K$ cannot be generated by fewer than $m$ global sections, as expected.

\begin{cor}\label{CR:num_of_gens_of_univ_bun}
	$\gen V(n,m)=\gen V(n,m)_K=m$. 
\end{cor}

\begin{proof}
	It is clear that $\gen V(n,m)_K\leq \gen V(n,m)\leq m$.
	To see that $m\leq \gen V(n,m)_K $, apply
	Corollary~\ref{CR:general_lower_bound} with $S=\id$ 
	($g_S=x_1+\dots+x_n$) and $k=t$, and note that $\supp h_t\{g\}=\supp h_t(x_1,\dots,x_n)=\{(t)\}$.
\end{proof}

\begin{remark}
	In Corollary~\ref{CR:general_lower_bound}, the symmetric polynomial 
	$h_k\{g\}$ is homogeneous of degree $k$, and therefore $\supp h_k\{g\}$ consists only
	of $\lambda$ with $|\lambda|=k$. Since $\lambda \subseteq (t^n)$ implies $|\lambda|\leq tn$,  
	the condition 
	$\supp h_k\{g\} \cap \{\lambda\in \Par\colon \lambda\subseteq (t^n)\}\neq \emptyset$ can hold only if $k\leq nt$. As a result, the largest lower bound on
	$\gen S (V(n,m)_K)$	
	that  Corollary~\ref{CR:general_lower_bound} can give
	is   $N+nt$.
	There is a reason why we cannot do better:
	we will show in the next section (Theorem~\ref{TH:basic_bound}) 
	that $N+nt$ is also an upper bound on $\gen S(V(n,m)_K) $ when $K$ is infinite and $S(V(n,m)_K)$
	is globally generated.
\end{remark}

\begin{remark}\label{RM:Segre_explains_all}
	Let 
	$f\in \Lambda(n)$. We say that the characteristic class
	(corresponding to) $f$ obstructs $(n+t)$-generation  of rank-$n$ vector bundles if
	for every  rank-$n$ vector bundle $V$ with $f(V)\neq 0$,
	we have $\gen(V)>n+t$.
	For example, by Proposition~\ref{PR:Segre_obstruction},
	all the Segre classes $s_{t+1},s_{t+2},\dots$
	obstruct $(n+t)$-generation. For an $f$ that obstructs
	$(n+t)$-generation, we must have $f(V(n,n+t)_K)= 0$.
	By Proposition~\ref{PR:Chow-ring-of-Grassmannian}(iii),
	this means that     $f$ is in the ideal of $\Lambda(n)$ generated
	by $\{h_i(x_1,\dots,x_n)\}_{i>t}$. 
	As a result, if $f(V)\neq 0$, then at least
	one of $s_{t+1}(V), s_{t+2}(V),\dots$ is nonzero.
	This means that if we wish to obstruct $(n+t)$-generation 
	of $V$ using characteristic classes, then it is enough
	to consider just the Segre classes $\{s_{i}(V)\}_{i>t}$.
\end{remark}

\subsection{Making the Base-Scheme Affine}
\label{subsec:generic_bun}

The base-scheme of the universal $m$-generated rank-$n$ vector bundle, namely
$\Gr(n,m)$, is not affine if $m>n$. It is natural to ask for a vector bundle with similar specialization properties over an affine scheme. The  
generic $m$-generated rank-$n$ projective module (and its associated vector bundle) is such an example.

The construction goes back at least as far
as Raynaud \cite{Raynaud1965_universal_proj_module}.
Let $R_{n,m}$ be the commutative $\Z$-algebra generated
by $m^2$ indeterminates $\{x_{ij}\}_{i,j\in \{1,\dots,m\}}$ subject
to the relations forced by making the $m\times m$ matrix $e_{n,m}:=(x_{ij})_{i,j}$
an idempotent matrix with characteristic polynomial $(x-1)^nx^{m-n}$.
The module
\[
P_{n,m}:=\im(e_{n,m} :R_{n,m}^m\to R_{n,m}^m)
\]
is projective of rank $n$ and is generated by $m$ elements, namely,
the image  of the standard basis of $R_{n,m}^m$ in $P_{n,m}$.
The  $R_{n,m}$-module $P_{n,m}$ is called   the \emph{generic $m$-generated rank-$n$
projective module}, because it specializes to any other module with these properties. Formally:

\begin{prop}[{\cite[Prp.~3]{Raynaud1965_universal_proj_module} or
\cite[Prp.~6.1]{First2024_highly_versal_tors}}]
\label{PR:generic_proj_mod}
Let $R$ be a ring, and let $P$ be a rank-$n$ projective  module.
If $\gen(P)\leq m$, then there is a homomorphism $\vphi:R_{n,m}\to R$
such that $P\cong P_{n,m}\otimes_\vphi R$.
\end{prop}

For a field $K$, we write $R_{n,m,K}=R_{n,m}\otimes_{\Z}K$
and $P_{n,m,K}=P_{n,m}\otimes_{\Z} K$, and view the latter as an  $R_{n,m,K}$-module.
We call $P_{n,m,K}/R_{n,m,K}$ the generic $m$-generated rank-$n$
projective module \emph{over $K$}.
It satisfies an evident analogue of Proposition~\ref{PR:generic_proj_mod}
for projective modules over $K$-rings.

As we did for $V(n,m)_K$ and $\Gr(n,m)_K$ in \S\ref{subsec:univ_bun},
we now describe   $\CH^*(R_{n,m,K})$ and the characteristic
classes of $P_{n,m,K}$, with the goal of using Proposition~\ref{PR:Segre_obstruction}.
We do that by relating $P_{n,m}/R_{n,m}$ to $V(n,m)/\Gr(n,m)$.

\begin{prop}\label{PR:rel_between_Pnm_Vnm}
Let $X_{n,m}=\Spec R_{n,m}$ and let $V_{n,m}$ denote the vector bundle over $X_{n,m}$
corresponding to $P_{n,m}$.
Then there is an affine-space fibration
	(see \S\ref{subsec:aff-fib}) $f:X_{n,m}\to \Gr(n,m)$ for which the following hold:
\begin{enumerate}[(i)]
	\item $f^*V(n,m)  \cong V_{n,m}$,
	\item The ring $R_{n,m,K}$
	is smooth over $K$, and
	$f_K^*:\CH^*(\Gr(n,m)_K)\to \CH^*(R_{n,m,K})$ is an isomorphism.
\end{enumerate}
\end{prop}

\begin{proof}
Recall that $\GL_n$ denotes the $\Z$-group scheme of invertible $n\times n$
matrices, and   $\Mat_{n\times m}$ denotes $\Z$-scheme
of all $n\times m$ matrices.
By \cite[Props.~6.2, 6.6]{First2024_highly_versal_tors}, there are isomorphisms
\[
X_{n,m}\cong \GL_m/\begin{bmatrix}
\GL_n & 0 \\ 0 & \GL_{m-n}
\end{bmatrix},
\qquad
\Gr(n,m)\cong \GL_m/\begin{bmatrix}
\GL_n & \Mat_{n\times (m-n)} \\  0 & \GL_{m-n}
\end{bmatrix}
\]
such that if one lets $f:X_{n,m}\to \Gr(n,m)$  be the map corresponding to the quotient map
$q: \GL_m/[\begin{smallmatrix}
\GL_n & 0 \\ 0 & \GL_{m-n}
\end{smallmatrix}]\to   \GL_m/[\begin{smallmatrix}
\GL_n & \Mat_{n\times (m-n)} \\  0 & \GL_{m-n}
\end{smallmatrix}]$
under these isomorphisms, then $f^*V(n,m) \cong V_{n,m}$.\footnote{
	The vector bundles $W(n,m)$ and $V(n,m)$
	are respectively denoted $V(n,m)$ and $V(n,m)^\vee$ in  \cite{First2024_highly_versal_tors}.
	} 
	This proves (i). Moreover, $f$ is an affine-space fibration because this is true for $q$   (e.g., this can be checked directly on the standard affine charts of $\Gr(n,m)\cong \GL_m/[\begin{smallmatrix}
\GL_n & \Mat_{n\times (m-n)} \\  0 & \GL_{m-n}
\end{smallmatrix}]$). 

(ii) This is a consequence of $f_K$ being an affine-space fibration; see \S\ref{subsec:aff-fib}.
\end{proof}

\begin{cor}\label{CR:affine-versions}
	Proposition~\ref{PR:Chow-ring-of-Grassmannian} and
	Corollaries~\ref{CR:char_class_of_univ_bun}, \ref{CR:general_lower_bound},
\ref{CR:num_of_gens_of_univ_bun} hold with $\Spec R_{n,m,K}$ in place of $\Gr(n,m)_K$
and $P_{n,m,K}$ in place of $V(n,m)_K$.
\end{cor}

\begin{cor}\label{CR:Kdim_Rnm}
We have $\Kdim R_{n,m}=2nt+1$ and $\Kdim R_{n,m,K}=2nt$ (with $t=m-n$, and $\Kdim R$ meaning the Krull dimension of $R$).
\end{cor}

\begin{proof}
By the proof of Proposition~\ref{PR:rel_between_Pnm_Vnm}, 
$X_{n,m,K}\cong \GL_{n+t,K}/(\GL_{n,K}\times \GL_{t,K})$,
so 
$\dim X_{n,m,K}=\dim \GL_{n+t,K}-\dim \GL_{n,K}-\dim \GL_{t,K}=(n+t)^2-n^2-t^2=2nt$
by the Fiber Dimension Theorem.
Next, let $g:X_{n,m}\to \Spec\Z$ denote the structure morphism.
By what we have shown, the fibers of $g$ all have dimension $2nt$. Thus,
applying the Fiber Dimension Theorem again (e.g., the version in \cite[10.6.1(iii)]{EGAiv1965_schemas_et_morphismes}) gives $\dim X_{n,m }=2nt+ \dim \Spec \Z=2nt+1$.
\end{proof}

\begin{example}\label{EX:Swans-trick-optimal}
	Let us use the previous discussion to prove that the upper bound
	in Swan's result (Proposition~\ref{PR:Swans_trick}) cannot be improved
	in general. Let $K$ be a field and let $P/R$ be the generic $r$-generated
	rank-$1$ projective module over $K$. Let $S=\id^{\otimes k}:\VB_1\to \VB_1$ ($k\geq 1$);
	the symmetric polynomial of $S$ is $x_1^k$.
	Put $t=r-1$.
	Then $\supp h_{t}\{x_1^k\}=\supp h_t(kx_1)=\{(t)\}$.
	Since $(t)\subseteq(t^1)$,
	Corollaries~\ref{CR:general_lower_bound} and~\ref{CR:affine-versions} 
	tell us that $\gen(P^{\otimes k})\geq 1+t=r$.
\end{example}

\subsection{Universal Families of Vector Bundles}
\label{subsec:families}

We now generalize the discussion of the previous subsections to families of vector bundles.
Throughout, we fix $r\in\NN$ and   $n_1,\dots,n_r,m_1,\dots,m_r\in\NN$
such that $m_i\geq n_i$ for all $i$.
We let
$\vec{n}=(n_1,\dots,n_r)$, $\vec{m}=(m_1,\dots,m_r)$,  and put $t_i=m_i-n_i$.

Let $ X(\vec{n},\vec{m})=\Gr(n_1,m_1)\times \dots\times \Gr(n_r,m_r)$
(the products are over $\Spec \Z$), and for every
$i=1,\dots,r$, let $V_i=V_i(\vec{n},\vec{m})$ be the pullback
of $V(n_i,m_i)$ along the $i$-th projection $X(\vec{n},\vec{m})\to \Gr(n_i,m_i)$. Then $(V_1,\dots,V_r)$ is a family of vector bundles over $X(\vec{n},\vec{m})$ with the property that $V_i$ has rank $n_i$ and is generated by $m_i$
global sections. It follows from Proposition~\ref{PR:univ_vec_bun} and the universal property of fibered products of schemes that $(V_1,\dots,V_r)/X(\vec{n},\vec{m})$
is universal in the following sense: 

\begin{prop}\label{PR:univ_family_property}
For every scheme $Y$ and  
vector bundles $W_1,\dots,W_r/Y$ satisfying $\rank W_i=n_i$
and $\gen(W_i)\leq m_i$ for all $i$, there is a morphism $f:Y\to X(\vec{n},\vec{m})$
such that $f^*V_i\cong W_i$ for all $i$.
\end{prop}

We call $(V_1,\dots,V_r)$ the \emph{universal family of
vector bundles with ranks $(n_1,\dots,n_r)$ and numbers of generators
$(m_1,\dots,m_r)$}. The base change of $(V_1,\dots,V_r)$ along $\Spec K\to \Spec \Z$, which is a family of vector bundles
over $X(\vec{n},\vec{m})_K$, is called the universal family with respective ranks and numbers of generators \emph{over $K$}.

One can similarly define the \emph{generic family of projective modules with
ranks $(n_1,\dots,n_r)$ and numbers of generators $(m_1,\dots,m_r)$}.
With notation
as in \S\ref{subsec:generic_bun},
let $R(\vec{n},\vec{m})=R_{n_1,m_1}\otimes_{\Z}\dots\otimes_{\Z} R_{n_r,m_r}$,
and
for $i=1,\dots,r$, let $ P_i=P_i(\vec{n},\vec{m})$ be the base change of $P_{n_i,m_i}$ along $R_{n_i,m_i}\to R(\vec{n},\vec{m})$.
The family $(P_1,\dots,P_r)$ over the ring $R(\vec{n},\vec{m})$ 
is the generic family of projective modules   with said ranks and numbers of generators. Tensoring everything with $K$ over $\Z$ gives the respective generic family
\emph{over $K$}.
It follows from Proposition~\ref{PR:generic_proj_mod} and the universal property of tensor products of rings that:

\begin{prop}\label{PR:generic_family_property}
For every ring $R$ and projective modules $Q_1,\dots,Q_r$ satisfying $\rank Q_i=n_i$ and $\gen Q_i\leq m_i$ for all $i$,
there is a ring homomorphism $\vphi:R(\vec{n},\vec{m})\to R$ such that $Q_i\cong P_i\otimes_\vphi R$ for all $i$.
\end{prop}

We have the following analogue of Proposition~\ref{PR:rel_between_Pnm_Vnm}
and Corollary~\ref{CR:Kdim_Rnm}.

\begin{prop}\label{PR:rel_P_V_family}
	With notation as above, let $\hat{P}_i $ be the
	vector bundle corresponding to $P_i/R(\vec{n},\vec{m})$, and let $K$
	be a field.
	Then:
	\begin{enumerate}[(i)]
		\item There is an affine-space fibration $f:\Spec R(\vec{n},\vec{m})\to X(\vec{n},\vec{m})$
		such that $f^*V_i\cong \hat{P}_i$ for $i=1,\dots,r$. 
		\item The ring $R(\vec{n},\vec{m})_K$ is smooth over $K$,
		and the map $f$ from (i) induces
		an isomorphism  $f_K^*:\CH^*(X(\vec{n},\vec{m})_K)\to \CH^*( R(\vec{n},\vec{m})_K)$.
		\item $\Kdim R(\vec{n},\vec{m})=2\sum_{i=1}^r  n_it_i+1$
		and $\Kdim R(\vec{n},\vec{m})_K=2\sum_{i=1}^r  n_it_i$.
	\end{enumerate}
\end{prop}

\begin{proof}
	For (i), let $f_i:\Spec R_{n_i,m_i}\to\Gr(n_i,m_i)$ be the morphism
	from Proposition~\ref{PR:rel_between_Pnm_Vnm} (applied with $n=n_i$ and $m=m_i)$,
	and take $f=f_1\times \dots\times f_r$.
	The proofs of (ii) and (iii)
	are analogous to the proofs of Proposition~\ref{PR:rel_between_Pnm_Vnm}(ii)
	and Corollary~\ref{CR:Kdim_Rnm}, respectively. 
\end{proof}

Fix a field $K$.
It follows from Proposition~\ref{PR:rel_P_V_family} that in order
to describe the ring $\CH^*(R(\vec{n},\vec{m})_K)$ and the characteristic
classes of $P_{1,K},\dots,P_{r,K}$, it is enough to do the same
for the vector bundles $V_{1,K},\dots,V_{r,K}/X(\vec{n},\vec{m})_K$.

The projections
$p_i: X(\vec{n},\vec{m})_K\to \Gr(n_i,m_i)_K$ ($i=1,\dots,r$)
give rise to maps $p_i^*:\CH^*(\Gr(n_i,m_i)_K)\to \CH^*(X(\vec{n},\vec{m})_K)$
which are  known   to give rise to a decomposition
\begin{equation}\label{EQ:tensor_dec_of_CH}
\CH^*(X(\vec{n},\vec{m})_K) \cong \bigotimes_{i=1}^r \CH^*(\Gr(n_i,m_i)_K),
\end{equation}
(the tensor product is over $\Z$), e.g., see \cite[Exam.~14.6.6]{Fulton1998_intersection_theory_2nd_ed}.
Together with  Proposition~\ref{PR:Chow-ring-of-Grassmannian}, this implies the following.

\begin{prop}\label{PR:Chow_ring_of_generic_family}
Let $P_1,\dots,P_r/R$ be the generic family of projective modules
with $\rank P_i=n_i$ and $\gen P_i=n_i+t_i$ ($i=1,\dots,r$) over the field $K$.
Then the collection
\[
\left\{s_{\lambda_1,\dots,\lambda_r}^{n_1,\dots,n_r}(P_1,\dots,P_r)=s_{\lambda_1}(P_1)\cdots s_{\lambda_r}(P_r)\right\}_{
\lambda_1\subseteq (t_1^{n_1}),\dots,\lambda_r\subseteq (t_r^{n_r})}
\]
is a $\ZZ$-basis for $\CH^*(R)$. Furthermore, $s_{\lambda_1}(P_1)\cdots s_{\lambda_r}(P_r)=0$ if there is some $i$ with $\lambda_i\nsubseteq (t_i^{n_i})$. 
\end{prop}

\begin{cor}\label{CR:pleth-supp-lower-bound}
	Let $S:\VB_{n_1,\dots,n_r}\to \VB_N$ be a functor
	and let $g=g_S\in \Lambda^{\pm}(n_1,\dots,n_r)$ be its   Laurent polynomial.
	Let $k\in \ZZ_{\geq 0}$ and  $t_1,\dots,t_r\in\ZZ_{\geq 0}$, and suppose that there are partitions
	$\lambda_1\subseteq (t_1^{n_1}),\dots,\lambda_r\subseteq (t_r^{n_r})$ such that
	$(\lambda_1,\dots,\lambda_r)\in \supp h_k\{g\}$. Then,
	for every   field $K$,
	\[
	\gen S(P_1,\dots,P_r)\geq   N+k,
	\]
	where $P_1,\dots,P_r/R$ is the generic family of projective modules with ranks 
	$(n_1,\dots,n_r)$ and numbers of generators $(n_1+t_1,\dots,n_r+t_r)$  over $K$.
\end{cor}

\begin{proof}
	By Theorem~\ref{TH:Segre_classes_of_Schur_func},
	$h_k(S(P_1,\dots,P_r))=h_k\{g\}(P_1,\dots,P_r)$.
	Writing $h_k\{g\}=\sum_{\lambda_1,\dots,\lambda_r}\alpha_{\lambda_1,\dots,\lambda_r} s^{n_1,\dots,n_r}_{\lambda_1,\dots,\lambda_r}$,
	the corollary follows from Propositions~\ref{PR:Chow_ring_of_generic_family}
	and~\ref{PR:Segre_obstruction}.
\end{proof}

\section{General Upper Bounds on Number of Generators}
\label{sec:upper-bound}

Throughout, let $n_1,\dots,n_r,N\in\NN$ and $t_1,\dots,t_r\in\ZZ_{\geq 0}$.

Let $S:\VB_{n_1,\dots,n_r}\to \VB_N$ be a functor (see \S\ref{subsec:VBn-dfn}),
and let $V_1,\dots,V_r/X$ be vector bundles of ranks $n_1,\dots,n_r$.
In this section, we use
the  constructions of Section~\ref{sec:generic} to
upper-bound $\gen S(V_1,\dots,V_r)$ in terms of $n_1,\dots,n_r$ and
$\gen(V_1),\dots,\gen(V_r)$ under mild assumptions.

\begin{thm}\label{TH:basic_bound}
	Let $S:\VB_{n_1,\dots,n_r}\to \VB_N$ be a functor,
	and let $V_1,\dots,V_r/X$ be   vector bundles 
	such that $\rank V_i=n_i$ and $\gen V_i\leq n_i+t_i$ for all $i=1,\dots,r$.
	In addition, let $W_1,\dots,W_r/Y$ be the universal family of vector bundles
	with $\rank W_i=n_i$ and $\gen W_i\leq n_i+t_i$ (see \S\ref{subsec:families}).
	Then:
	\begin{enumerate}[(i)]
		\item If $X$ is over an infinite field, and $S(W_1,\dots,W_r)$ is globally generated, then
		\begin{equation}\label{EQ:basic_bound_family}
		\gen S(V_1,\dots,V_r)\leq N + n_1t_1+\dots+n_r t_r.
		\end{equation}
		\item 
		If $X$ is affine over a  field, then	
		\eqref{EQ:basic_bound_family}   holds.
		\item If $X$ is affine, then  
		$\gen S(V_1,\dots,V_r)\leq N+2\sum_i n_i t_i+1$.
	\end{enumerate}
\end{thm}

We shall refer to \eqref{EQ:basic_bound_family} as the \emph{Basic Bound} in the sequel.

The assumption about $S$ in (i) is necessary in general, because without it, it could happen
that $S(V_1,\dots,V_r)$ is not globally generated (e.g., consider the dualization functor from Example~\ref{EX:functors}(i)(e)).
We shall see in Proposition~\ref{PR:global-gen-for-poly-functor} below 
that the condition that $S(W_1,\dots,W_r)$ is globally generated
is satisfied when  $S$ is   \emph{polynomial}  in the sense of \S\ref{subsec:VBn-dfn}.

\begin{proof}
	(i) There is an infinite field $K$ such that $X$ is a $K$-scheme.
	By Proposition~\ref{PR:univ_family_property}, there is a  morphism
	$f:X\to Y_K$ such that $f^*W_{i,K}\cong V_i$ for all $i$.
	As a result, $f^*S(W_{1,K},\dots,W_{r,K})\cong S(V_1,\dots,V_r)$,
	and it follows that $\gen S(V_1,\dots,V_r)\leq \gen S(W_1,\dots,W_r)_K $.
	Denote $U=S(W_1,\dots,W_r)_K$. By assumption, $U$ is globally generated.
	Since its base-scheme $Y_K$ is of finite type over the infinite field $K$,
	Proposition~\ref{PR:FS_bound_on_num_gens}(ii) tells us that 
	$\gen U\leq \rank U+\dim Y_K=N+\sum_{i=1}^r n_i t_i$ (recall that
	$Y_K=\prod_{i=1}^r \Gr(n_i,n_i+t_i)_K$), which is what we want.
	
	(ii) There is a field  $K$ such that $X$ is a $K$-scheme.
	By replacing $K$ with its prime subfield, we may assume that $K$ is perfect.
	Let $P_1,\dots,P_r/R$ be the generic family of projective modules  
	with $\rank P_i=n_i$ and $\gen P_i\leq n_i+t_i$ over $K$ (see \S\ref{subsec:families}).
	Denote by $\hat{P}_i$ the vector bundle over $\Spec R$ corresponding to $P_i$.
	By Proposition~\ref{PR:generic_family_property}, there is a $K$-morphism
	$f:X\to \Spec R$ such that $f^*\hat{P}_i\cong V_i$ for all $i$.
	Then,
	as in (i), 
	$\gen S(V_1,\dots,V_r)\leq   \gen S(P_1,\dots,P_r)$.
	Let $d$ denote the $\BA^1$-cohomological dimension of $\Spec R$.
	By   Theorem~\ref{TH:ASSO_bound}, we have $\gen S(P_1,\dots,P_r)\leq N+d$.
	However, by Proposition~\ref{PR:rel_P_V_family}, there is an affine-space
	fibration $\Spec R\to Y_K$, so $d\leq \dim Y_K=\sum_{i=1}^r n_it_i$.
	Putting everything together gives \eqref{EQ:basic_bound_family}.
	
	(iii) This is similar to the proof of (ii), except we 
	use the generic family $P_1,\dots,P_r/R$ with the same ranks and numbers of generators
	over $\ZZ$ (rather than $K$), and
	Proposition~\ref{PR:FS_bound_on_num_gens}(i) instead of Theorem~\ref{TH:ASSO_bound}.
	This gives $\gen S(V_1,\dots,V_r)\leq N+\Kdim R=N+2\sum_{i=1}^r n_it_i+1$,
	where the latter equality follows from Proposition~\ref{PR:rel_P_V_family}(iii). 
\end{proof}

\begin{example}\label{EX:basic_bound_for_some_funcs}
	Let $X$ be a scheme over a field, which is assumed to be infinite if $X$
	is not affine. Let $V$ be a rank-$n$ vector bundle
	over   $X$ with $\gen(V)\leq n+t$ ($t\in \ZZ_{\geq 0}$).
	By  parts (i) and (ii) of Theorem~\ref{TH:basic_bound}, we have
	\begin{enumerate}[(i)]
		\item $\gen(V^{\oplus k})\leq nk+nt$,
		\item $\gen(V^{\otimes k})\leq n^k+nt$,
		\item $\gen(\bigwedge^k V)\leq {n\choose k}+nt$,
		\item $\gen(S^k V)\leq {n+k-1\choose k}+nt$.
	\end{enumerate}
	For $k$ large enough, 
	this improves significantly on   naive upper bounds.
\end{example}

\begin{example}\label{EX:basic_bound_ten_prod_family}
	For $X$ as in Example~\ref{EX:basic_bound_for_some_funcs} and vector bundles
	$V_1,\dots,V_r/X$ with $\rank V_i=n_i$ and $\gen V_i\leq n_i+t_i$,
	Theorem~\ref{TH:basic_bound}(i)--(ii) says that
	\begin{equation}
	\gen(V_1\otimes\dots\otimes V_r)\leq n_1\cdots n_r + n_1t_1+\dots+n_r t_r.
	\end{equation}
	This improves the naive upper bound $\prod_{i=1}^r (n_i+t_i)$. 
\end{example}

\begin{example}\label{EX:non-poly}
	Let $R$ be a ring containing a  field,
	and let $P$ be an $(n+t)$-generated rank-$n$ projective $R$-module. 
	Then $P^\vee=\Hom(P,R)$ is also an $(n+t)$-generated rank-$n$ projective $R$-module.\footnote{
		Indeed, $P$ is a summand of $R^{n+t}$,
		and hence $P^\vee$ is a summand of $(R^{n+t})^\vee\cong R^{n+t}$.	
	}
	Thus, $\gen(P\oplus P^\vee)\leq 2n+2t$.
	On the other hand, by Theorem~\ref{TH:basic_bound}(ii), $\gen (P\oplus P^\vee)\leq 2n+nt$.
	(Here we make $P\mapsto P^\vee$ 	into
	a functor $\VB_n\to \VB_n$ as in Example~\ref{EX:functors}(i)(e).)
	Together, both upper bounds give $\gen(P\oplus P^\vee)\leq 2n+\min\{n,2\}t$.

	Suppose now that $P$ is the generic $(n+t)$-generated rank-$n$ projective module over a field $K$. Let us apply Corollary~\ref{CR:pleth-supp-lower-bound} to see
	what lower bound  on $\gen (P\oplus P^\vee)$  we can get.
	The symmetric Laurent polynomial of $V\mapsto V\oplus V^\vee:\VB_n\to \VB_{2n}$
	is $g:=\sum_{i=1}^n (x_i+x_i^{-1})$, so $h_m\{g\}=h_m(x_1,-x_1,\dots,x_n,-x_n)$.
	Working in the completion of $\Lambda(n)$ (w.r.t.\ its grading), we have
	\[
	\sum_{m\geq 0} h_m(x_1,-x_1,\dots,x_n,-x_n)=\prod_{i=1}^n \frac{1}{1-x_i}\frac{1}{1+x_i}
	=\prod_{i=1}^n \frac{1}{1-x^2_i}=
	\sum_{m\geq  0} h_m(x_1^2,\dots,x_n^2).
	\]
	As a result, $h_{2m}\{g\}$ is the (ordinary) plethysm $h_m[x_1^2+\dots+x_n^2]$,
	while $h_{2m-1}\{g\}=0$.
	It is well-known \cite[I.\S8, Exam.~7]{Macdonald2015_symmetric_funcs_hall_polys},
	that the support of $h_m[x_1^2+\dots+x_n^2]$ is the set of partitions $\mu$
	with $|\mu|=2m$, $\ell(\mu)\leq 2$ 
	and trivial $2$-core (equiv.\ the Young diagram of $\mu$ can be tiled
	by dominoes). As a result,  $(t^2)\in\supp h_{2t}\{g\}$ when  $n\geq 2$,
	$(t)\in \supp h_t\{g\}$ when $n=1$ and $t$ is even,
	and $(t-1)\in \supp h_{t-1}\{g\}$ when $n=1$
	and $t$ is odd (but 
	$(t)\notin \supp h_{t}\{g\}$ in this case).
	Thus, except in the case $n=1$ and $t$ odd,
	Corollary~\ref{CR:pleth-supp-lower-bound} implies $\gen (P\oplus P^\vee)\geq 2n+\min\{2,n\}t$,
	matching our upper bound. When $n=1$ and $t$ is odd,
	we get the weaker lower bound
	$\gen (P\oplus P^\vee)\geq 2+t-1=t+1$, which is $1$ less than our upper bound.
	If the answer to the question posed in \S\ref{subsec:remarks-intro}(iii) is `yes',
	then   we would have $\gen(P\oplus P^\vee)=t+1$ when $n=1$ and $t$ is odd. 
\end{example}

\begin{example}\label{EX:non-poly-II}
	Let $P,R,n,t$ be as in Example~\ref{EX:non-poly}.
	Then  by Theorem~\ref{TH:basic_bound}(ii),  $\gen(P\otimes P^\vee)\leq n^2+nt$.
	
	Taking $n=2$, let us apply Corollary~\ref{CR:pleth-supp-lower-bound} to see that this upper bound is an equality
	when $P/R$ is the generic $(2+t)$-generated rank-$2$ projective $R$-module over a field $K$.
	The symmetric Laurent polynomial
	of $V\mapsto V\otimes V^\vee:\VB_2\to\VB_4$   
	is $g=(x_1+x_2)(x_1^{-1}+x_2^{-1})=x_1x_2^{-1}+x_2x_1^{-1}+2$.
	Thus,
	\begin{align*}
	h_{2t}\{g\}&=h_{2t}(x_1-x_2,x_2-x_1)=(x_1-x_2)^{2t}=
	\sum_{i=0}^{2t}{2t \choose i} (-1)^i x_1^i x_2^{2t-i}
	\\
	&=
	\sum_{i=0}^{t} \left[(-1)^i {2t\choose i}-(-1)^{i-1} {2t \choose i-1}\right](x_1^i x_2^{2t-i}+\dots+x_1^{2t-i} x_2^i)
	\\
	&= \sum_{i=0}^{t}(-1)^i  {2t+1 \choose i}  s_{(2t-i,i)}(x_1,x_2).
	\end{align*}
	Therefore, $[s_{(t,t)}] h_{2t}\{g\}=(-1)^t     {2t+1 \choose t} \neq 0$,
	and by Corollary~\ref{CR:pleth-supp-lower-bound}, $\gen(P\otimes P^\vee)\geq 4+2t$,
	matching the upper bound $\gen (P\otimes P^\vee)\leq 4+2t$.
\end{example}

We conjecture the Basic Bound, i.e.\ \eqref{EQ:basic_bound_family}, holds
without assuming that $X$ is over a field. Formally:

\begin{conj}\label{CJ:basic_bound_general}
	Part (i) (resp.\ (ii)) of Theorem~\ref{TH:basic_bound} holds for any scheme $X$
	(resp.\ any affine scheme $X$).
\end{conj}

Some evidence for this conjecture is offered in Section~\ref{sec:more-upper}.

\begin{remark} 
	If the  upper  bound $\gen(V)\leq  \rank V+\dim X$ of Proposition~\ref{PR:FS_bound_on_num_gens}(ii) (which
	holds provided $X$ is of finite type over an infinite
	field and $V$ is globally generated)
	were   true for schemes of
	finite type over a finite field, then it would follow that
	the Basic Bound \eqref{EQ:basic_bound_family} 
	is true when $X$ is a scheme over a finite field. 
	Unfortunately, 
	Proposition~\ref{PR:FS_bound_on_num_gens}(ii)  does not
	generalize to schemes of finite type over a finite field;  a counterexample will appear elsewhere. 
	That said, it may still be true that Proposition~\ref{PR:FS_bound_on_num_gens}(ii)
	holds for all globally generated vector bundles over $(\Gr(n_1,m_1)\times\dots\times \Gr(n_r,m_r))_{K}$ with $K$ a finite field.
	This, if true,
	would imply that Theorem~\ref{TH:basic_bound}(i) holds for any $K$-scheme $X$.
	Analogously, if one could show that any globally generated rank-$N$ vector bundle
	over the $\ZZ$-multi-Grassmannian $\Gr(n_1,m_1)\times\dots\times \Gr(n_r,m_r)$ is generated by $N+\sum_i n_i t_i$ global
	sections ($t_i=m_i-n_i$), then this would establish   Theorem~\ref{TH:basic_bound}(i)
	over any base scheme. (Note, however, that $\dim \Gr(n_1,m_1)\times\dots\times \Gr(n_r,m_r)=\sum_i n_it_i+1$.)
\end{remark}

We finish this section with a much-weaker upper bound which, unlike Theorem~\ref{TH:basic_bound}, holds
without any assumption on the base-scheme. It also implies that
any polynomial functor $S:\VB_{n_1,\dots,n_r}\to \VB_N$ takes globally generated vector bundles
to a globally generated vector bundle, thus allowing us to
apply Theorem~\ref{TH:basic_bound}(i) with any polynomial functor $S$.

\begin{prop}\label{PR:global-gen-for-poly-functor}
	Let $S:\VB_{n_1,\dots,n_r}\to \VB_N$ be a polynomial functor
	and let $V_1,\dots,V_r/X$ be   globally generated   vector bundles
	of ranks $n_1,\dots,n_r$.
	Then $SV$ is globally generated, and $\gen S(V_1,\dots,V_r)\leq N{{\gen(V_1) \choose n_1}}\cdots {{\gen(V_r ) \choose n_r}}$.
\end{prop}

\begin{proof}	
	We give the proof for $r=1$; the general case is similar. Write $n=n_1$  and $V=V_1$.

	Recall from \S\ref{subsec:VBn-dfn} that   $S(\calO_X^n)=\calO_X^N$.
	Our assumption that $S$ is polynomial implies that $\rho=\rho_S:\GL_n\to \GL_N$
	extends to a morphism $\Mat_{n\times n}\to \Mat_{N\times N}$,   denoted $\hat\rho$. 
	By a standard density argument, e.g., using
	\cite[\href{https://stacks.math.columbia.edu/tag/0A1Y}{Tag 0A1Y}]{stacks_project},
	$\hat\rho$ respects matrix multiplication.

	Let $\vphi:V\to W$ be a possibly-non-invertible $\calO_X$-morphism between vector bundles over $X$.
	By a standard descent argument, we can use $\hat\rho:\Mat_{n\times n}\to \Mat_{N\times N}$
	to construct an $\calO_X$-morphism $S\vphi: SV\to SW$  in a way which
	is compatible with base-change, respects composition, 
	and agrees with $S$ when $\vphi$ is invertible. 
	In more detail,	let $\{U_i\}_{i\in I}$ be an open covering of $X$
	trivializing both $V$ and $W$. Choose isomorphisms $\alpha_i:V|_{U_i}\to \calO_{U_i}^n$ and
	$\beta_i:W|_{U_i}\to\calO_{U_i}^n$ for every $i$, and put $\vphi_i=\vphi|_{U_i}$.
	Then $\beta_i \vphi_i \alpha_i^{-1}:\calO_{U_i}^n\to \calO_{U_i}^n$
	is a $U_i$-point of $\Mat_{n\times n}$.
	Let $\psi_i:=(S\beta_i^{-1})\circ \hat\rho(\beta_i\vphi_i \alpha_i^{-1})\circ (S\alpha_i ):SV|_{U_i}\to SW|_{U_i}$.
	The $\psi_i$ do not depend on $\alpha_i,\beta_i$,
	and therefore  glue to the required morphism $S\vphi: SV\to SW$.

	Next, observe that an $n$-tuple of global sections $(v_1,\dots,v_n)\in \Gamma(X,V)^n$
	determines an $\calO_X$-morphism $\calO^n_X\to V$ defined by $(\alpha_1,\dots,\alpha_n)\mapsto \sum_{i=1}^n \alpha_i v_i$ on sections; denote  it by $[v_1,\dots,v_n]$.
	Every   $\calO_X$-morphism $\calO^n_X\to V$ has this form.
	
	Let $T$ be a set of global sections generating $V$ with $|T|=\gen(V)$. We fix a linear
	ordering on $T$. Since $S(\calO_X^n)=\calO_X^N$, for every $v_1<\dots<v_n$ in $T$, 
	there are $N$ global sections
	$w_1,\dots,w_N\in \Gamma(X,SV)$ such that $S[v_1,\dots,v_n]=
	[w_1,\dots,w_N]$.
	Let $T'$ denote the set of all $w_1,\dots,w_N$ obtained in this manner.
	Clearly $|T'|\leq {{\gen(V)}\choose n}N$. 
	We finish by  using Proposition~\ref{PR:local_generation} to check that $T'$
	generates $SV$.
	
	Let $x\in X$, and
	define   $\kappa(x),V(x),v(x)$ ($v\in \Gamma(X,V)$) as in Proposition~\ref{PR:local_generation}.
	Since $T$ generates $V$, the $n$-dimensional $\kappa(x)$-vector space  $V(x)$ 
	is spanned by $\{v(x)\,|\,v\in T\}$. Thus, there are $v_1<\dots<v_n$
	in $T$
	such that $v_1(x),\dots,v_n(x)$ span $V(x)$.
	Let $w_1,\dots,w_N\in T'$ be the global sections
	such that $S[v_1,\dots,v_n]=
	[w_1,\dots,w_N]$.
	By construction,
	$[v_1,\dots,v_n]:\calO_X^n\to V$ is invertible at $x$
	(i.e., after base-change to $\Spec \kappa(x)$),
	and therefore, so is
	$[w_1,\dots,w_N]=S[v_1,\dots,v_n]$.
	This, in turn, means that $w_1(x),\dots,w_N(x)$ generate $SV(x)$ as a $\kappa(x)$-vector space,
	so $\{w(x)\,|\, w\in T'\}$ generates $SV(x)$. This is what we want.
\end{proof}

\section{Particular Upper Bounds via Explicit Constructions}
\label{sec:more-upper}

In this section, we present additional upper bounds on the
number of generators of $S(V) $  for specific functors $S:\VB_n\to \VB_N$
when $V/X$ is a rank-$n$ vector bundle generated by $n+t$ global sections.
They are summarized in Table~\ref{TB:specific-upper-bounds}.
(Condition $C_{s,t}$ mentioned in the table is presented in \S\ref{subsec:C} and is
satisfied, for instance, if $s=1$, or $(t-2)!$ is invertible on $X$, or $X$ is over a field with more than $t-2$
elements.)
Each of 
these upper bounds is not subsumed by the Basic Bound \eqref{EQ:basic_bound_family} --- which reads as
$\gen S(V)\leq N+nt$ in our case --- because
it is either stronger, or holds under milder assumptions.
In addition, unlike the Basic Bound, the  proofs of the upper bounds in this section 
are constructive
in the sense that each presents  
an algorithm to construct a set of $N+nt$ or fewer generators for $S(V)$
from  a set of $n+t$ generators for $V$.

The Basic Bound together with the upper bounds established in this section complete
the proof of the upper-bound part of Theorem~\ref{TH:main}.

\begin{table}[h]
\newcolumntype{L}[1]{>{\raggedright\let\newline\\\arraybackslash\hspace{0pt}}m{#1}}
\begin{tabular}{|l|l|l|L{0.25\textwidth}|l|}
\hline
Result &
$n$ &
$S$ &
Assumption on $X$ &
$\gen S(V)\leq $ 
\\
\hline
Thm.~\ref{TH:Schur-rank-1} &
$n=1$ &
Polynomial & 
None &
$N+nt$ 
\\ 
\hline
Thm.~\ref{thm:UB_DirectSum} &
Any &
$\id^{\oplus k}$ &
$C_{n,\min\{n+t,k\}}$ &
$N+\min\{n,k\}t$ 
\\
\hline
Thm.~\ref{thm:UB_EXT_n}(i) &
Any &
$\extp^n$ & 
None &
$N+nt$ 
\\
\hline
Thm.~\ref{thm:UB_EXT_n}(ii) &
$n\geq 2$ &
$\extp^{n-1}$ & 
None &
$N+(n-1)t$ 
\\
\hline
Thm.~\ref{thm:UB_EXT_2}(i) &
$n\geq 2$ &
$\extp^{2}$ & 
$C_{\lfloor \frac{n}{2}\rfloor, \lfloor\frac{n+t}{2}\rfloor }$ &
$N+2\lfloor\frac{n}{2}\rfloor t$
\\ 
\hline
Thm.~\ref{thm:UB_EXT_2}(ii) &
Any &
$S^{2}$ & 
$C_{\lfloor \frac{n+1}{2}\rfloor, \lfloor\frac{n+t+1}{2}\rfloor }$ and
$C_{\lfloor \frac{n}{2}\rfloor, \lfloor\frac{n+t}{2}\rfloor }$ &
$N+nt$
\\ 
\hline
\end{tabular}
\caption{Upper bounds on $\gen S(V)$ for a functor $S:\VB_n\to\VB_N$
and a rank-$n$ vector bundle $V/X$ satisfying $\gen(V)\leq n+t$.}
\label{TB:specific-upper-bounds}
\end{table}

All upper bounds in this section are shown using the same
general method. This method can be applied to any Schur functor of the form $S^\lambda$, but it usually
gives upper bounds that are poorer than the Basic Bound  and   difficult to compute in general;
see Remark~\ref{RM:UB_general_Schur}.

\subsection{Condition $C_{n,m}$}
\label{subsec:C}

Most upper bounds in this section will make a mild assumption on the
base scheme --- condition $C_{n,m}$ --- which we now present.

\begin{defn}\label{defn:UB_RingCondition}
    Given positive integers $m\ge n$, we say that a ring $R$ \emph{satisfies   condition $C_{n,m}$} if there is an $n\times m$ matrix 
    $A $ 
    with entries in $R$  all of whose $n\times n$ submatrices are invertible. 
    We also say that the matrix $A$ \emph{exhibits $C_{n,m}$ for $R$}.
        
	A scheme $X$  is said to satisfy $C_{n,m}$ if the ring $\Gamma(X,\cal O_X)$
	has $C_{n,m}$.
\end{defn}

Here are some quick observations about condition $C_{n,m}$. 

\begin{prop}
	Let $R$ be a ring, let $n\leq m'\leq m$ be positive integers, and let $\vphi:R\to R'$ be a ring homomorphism.
	Then:
	\begin{enumerate}[(i)]
		\item $R$ has  $C_{1,m}$ and $C_{n,n+1}$.
		\item $R$ has $C_{n,m}$ implies  $R$ has $C_{n,m'}$.
		\item $R$ has $C_{n,m}$  implies  $R'$ has $C_{n,m}$.
		\item If $R$ contains a field with at least $m-1$ elements, then
		$R$ has $C_{n,m}$.
		\item If $m\geq 2$ and $(m-2)!$ is invertible in $R$, then $R$ has $C_{n,m}$.
		\item $\Z$ and $\F_2$ do not have $C_{n,m}$ for all $m\geq n+2$ and $n\geq 2$.
	\end{enumerate}
	Analogous statements hold for schemes.
\end{prop}

\begin{proof}
	(i) follows by considering the matrices
	\[\begin{bmatrix}
	1 & 1 & \cdots & 1
	\end{bmatrix}
	\qquad
	\text{and}
	\qquad
	\begin{bmatrix}
	1 & & & 1 \\
	& \ddots & & \vdots \\
	& & 1 & 1
	\end{bmatrix},
	\]
	(ii) is straightforward, and (iii) is shown by applying $\vphi$ to the entries
	of a matrix exhibiting $C_{n,m}$ for $R$.

	(iv) Let $F$ be a subfield of $R$ and let $\alpha_1,\dots,\alpha_{m-1}\in F$ be distinct elements. Consider the $n\times m$ matrix
	\[
	A=\begin{bmatrix}
	0 &   1 & \dots & 1 \\
	\vdots &   \alpha_1 & \dots & \alpha_{m-1} \\
	0 & \vdots &  & \vdots \\
	1 &   \alpha_1^{n-1} & \dots & (\alpha_{m-1})^{n-1}
	\end{bmatrix}.
	\]
	By the well-known formula for the determinant of a Vandermonde matrix,
	all   $n\times n$ submatrices of $A$
	are invertible. 
	
	(v) Let $A$ be the matrix from (iv) in which $\alpha_i=i$
	for all $i$.
	Then the determinant of any $n\times n$ submatrix of $A$
	divides 	$\prod_{1\leq i<j<m}(\alpha_i-\alpha_j)$. This integer
	divides a power of $(m-2)!$, which is invertible in $R$.
	
	(vi) By (ii) and (iii), it is enough to show that $\F_2$
	does not satisfy $C_{n,n+2}$ for all $n\geq 2$. This follows from the next remark.
\end{proof}

\begin{remark}
	The question of whether the finite field $\F_q$ has $C_{n,m}$
	is equivalent to whether there is a set $S\subseteq \F_q^n$
	of size $m$ such that every $n$ vectors in $S$ are linearly independent.
	This problem has a long history.
	Briefly,  it 
	was shown by Bush \cite{Bush1952_orth_arrays} that  if $n\geq q$, then we must have $m\leq n+1$,
	(equiv.\ $\F_q$ does not have $C_{n,n+2}$ for all $n\geq q$). When $n\leq q$, a conjecture 
	of Segre \cite{Segre1955_rational_normal_curves} (posed
	as a question) states that apart from a few exceptions, we must have $m\leq q+1$
	(equiv.\ $\F_q$ is does not have $C_{n,q+2}$ if $n\leq q$).
	This conjecture is known in many cases, e.g., writing 
	$p=\operatorname{char}\F_q$, it is true for	
	$n\leq p$ \cite{Ball2012_sets_of_vecs_i}.
	See  \cite{Ball2012_sets_of_vecs_ii} and references therein for
	a survey of the many cases in which the conjecture is known to hold.
	
	Whether $\F_q$ has $C_{d-1,n}$ is also equivalent to whether
	there exists a linear error correcting code $C\subseteq \F_q^n$
	with distance $d$ and message length $n-d+1$. Such codes
	are known as  \emph{maximum distance separability (MDS) codes}.
	Accordingly, Segre's conjecture is also known as the \emph{MDS conjecture}.
	See \cite[Chp.~11]{Roth_2006_coding_thy} for an extensive discussion.
\end{remark}

\begin{const}\label{CN:generic-lin-comb}
	Let $R$ be a ring, let $A=(\alpha_{ij})_{i,j}\in\Mat_{n\times m}(R)$,
	and let $M$ be a (left) $R$-module.
	Let $S=\{v_j\}_{i=1}^{\ell}$ be a sequence of at most $m$ elements from $M$. We define another
	sequence  $A\star S$ of element of $M$ as follows.
	If $|S|=\ell\leq n$, then set $A\star S=S$. Otherwise,  
	define
	\[
	A\star S = \left\{{\textstyle \sum_{j=1}^\ell} \alpha_{ij}v_j\right\}_{i=1,\dots,n}.
	\] 
	Observe that $|A\star S|= \min\{|S|,n\}$.
\end{const}

\begin{lemma}\label{LM:generic-lin-comb}
	Let $V$ be a vector space over a field $K$,
	and let	$S_1,S_2,S_3,\dots,S_r$
	be finite sequences in $V$.  
	Let
	$m_1,\dots,m_r,n_1,\dots,n_r\in \NN$, and for every $i=1,\dots,r$,
	let $A_i\in \Mat_{n_i\times m_i}(K)$ be a matrix such that
	every $n_i\times n_i$ submatrix of $A_i$ is invertible.
	Suppose that for every $i=1,\dots,r$,
	we have $|S_i|\leq m_i$, and
	all but possibly $n_i$ elements in $S_i$ are in $\Span (S_1\cup\dots \cup S_{i-1})$.
	Then, with notation as in Construction~\ref{CN:generic-lin-comb}, we have
	\[
	\Span (S_1\cup\dots\cup S_r)=\Span ((A_1\star S_1)\cup \dots \cup (A_r\star S_r)).
	\]
\end{lemma}

\begin{proof}
	It is enough to prove that $S_1,\dots,S_r\subseteq \Span ((A_1\star S_1)\cup \dots \cup (A_r\star S_r))$.
	We show it
	by induction on $r$. The case $r=0$ is vacuous, so assume that $r>0$ and the lemma
	holds with $r-1$ in place of $r$.
	By the induction hypothesis, we have $S_1,\dots,S_{r-1}\subseteq
	\Span ((A_1\star S_1)\cup \dots \cup (A_r\star S_r))=:U$. It remains
	to show that $S_r\subseteq U$.
	Let $v_1,\dots,v_\ell$ be the elements of $S_r$.
	If $\ell\leq n_r$, then $A_r\star S_r=S_r$ and it is clear that $S_r\subseteq U$.
	Suppose henceforth that $\ell>n_r$. By our assumptions,
	there is $J\subseteq \{1,\dots,\ell\}$ with $|J|\leq n_r$ such
	that $v_j\in  \Span (S_1\cup\dots \cup S_{r-1})\subseteq U$
	if $j\notin J$. Thus, writing $A_r = (\alpha_{ij})_{i,j}$, for every $i=1,\dots,n_r$, we have
	\begin{equation}\label{EQ:partial-sum}
	\sum_{j\in J}\alpha_{ij}v_j=\sum_{j=1}^{\ell} \alpha_{ij}v_j-\sum_{j\notin J}\alpha_{ij}v_j
	\in U.
	\end{equation}
	By our assumption on $A_r$ and the fact that $|J|\leq n_r$,
	the matrix $(\alpha_{i,j})_{i\in\{1,\dots,n_r\},j\in J}$ has rank $|J|$.
	Together with \eqref{EQ:partial-sum}, this means that $v_j\in U$
	for every $j\in J$. We conclude that $S_r=\{v_1,\dots,v_\ell\}\subseteq U$.
\end{proof}

\begin{cor}\label{CR:gen-lin-comb-sum-case}
	Let $V,K,S_1,\dots,S_r$ be as in Lemma~\ref{LM:generic-lin-comb}.
	Suppose that for every $i=1,\dots,r$, all but possibly
	one of the vectors in $S_i$ are in $\Span (S_1\cup\dots \cup S_{i-1})$.
	Then $\Span (S_1\cup\dots\cup S_r)=\Span \{\sum_{v\in S_1} v, \dots,  \sum_{v\in  S_r} v\}$.
\end{cor}

\begin{proof}
	Apply Lemma~\ref{LM:generic-lin-comb} with $m_i=|S_i|$, $n_i=1$ and $A_i=\begin{bmatrix}
	1 & 1 & \cdots & 1
	\end{bmatrix}$.
\end{proof}

\subsection{Upper Bounds}

The next theorem establishes   an upper bound on $\gen SV$ for all polynomial functors $S:\VB_1\to \VB_N$ and globally generated line bundles $V/X$ (with no assumption on $X$). 
By Lemma~\ref{LM:functor-sum-of-line-buns}, for every such $S$,
there are $k_1,\dots,k_N \in\Z_{\geq 0}$
such that   $SV\cong V^{\otimes k_1}\oplus\dots\oplus V^{\otimes k_N}$ for every $V$.  

\begin{thm}\label{TH:Schur-rank-1}
	Let   $k_1,\dots,k_N,t \in\Z_{\geq 0}$.  
	For every line bundle $V/X$ with $\gen(V)\leq 1+t$, we have
	$\gen (V^{\otimes k_1}\oplus\dots\oplus V^{\otimes k_N})\leq N+t$. 
\end{thm}

\begin{proof}
	We may assume without loss
	of generality that there is $\ell\in\{0,1,\dots,N\}$
	such that $k_1,\dots,k_\ell>0$ and $k_{\ell+1}=\dots=k_N=0$.
	Then   $\gen (V^{\otimes k_1}\oplus\dots\oplus V^{\otimes k_N})
	=\gen (V^{\otimes k_1}\oplus\dots\oplus V^{\otimes k_\ell}\oplus \calO_X^{N-\ell})\leq
	\gen (V^{\otimes k_1}\oplus\dots\oplus V^{\otimes k_\ell})+(N-\ell)$. 
	It is therefore enough to prove the theorem when $k_i>0$ for all $i$.

	Put $W=V^{\otimes k_1}\oplus\dots\oplus V^{\otimes k_N}$.
	Let $v_0,\dots,v_t\in \Gamma(X,V)$ be global sections
	generating $V$. For $0\leq i\leq t$ and $1\leq j \leq N$, let
	$v_{ij}$ denote the image of $v_i^{\otimes k_j}\in \Gamma(X,V^{\otimes k_j})$ in $\Gamma(X,W)$. 
	By the proof of Swan's result (Proposition~\ref{PR:Swans_trick}, proven in Section~\ref{sec:num-of-gens}), $v_0^{\otimes k_j},\dots,v_t^{\otimes k_j}$
	generate $V^{\otimes k_j}$, so the set of all the $v_{ij}$ generates $W$.
	
	For every $1\leq r\leq N+t$, let $S_r$ be the sequence of $v_{ij}$ with $i+j=r$
	(any order of the $v_{ij}$ would work).
	Then let $u_r=\sum_{v\in S_r} v$. 
	We claim  that $u_1,\dots,u_{N+t}$ generate $W$.
	By \cref{PR:local_generation}, it is enough to check this at the residue fields of $X$, so we may assume that $X=\Spec K$ for a field $K$, and $V$ is just a $1$-dimensional $K$-vector space.
	
	By Corollary~\ref{CR:gen-lin-comb-sum-case}, in order to show that 
	$u_1,\dots,u_{N+t}$ generate $W$, it is enough to show, for all $r=1,\dots,N+t$,
	that all but possibly one member of $S_r$ lives in $\Span(S_1\cup \dots\cup S_{r-1})=:U_{r-1}$.
	Indeed, let $m$ be the smallest $i\in\{0,\dots,t\}$ such that $v_m\neq 0$.
	Then $v_0=\dots=v_{m-1}=0$ and $Kv_m=V$. Consider one of the $v_{ij}$ in  $S_r$. If $i<m$, then $v_{ij}=0\in U_{r-1}$, and if $i>m$, then $v_{ij}\in K v_{mj}\subseteq U_{r-1}$. Thus,
	all but possibly one element in $S_r$ is in $U_{r-1}$, as required.
\end{proof}

\begin{thm}\label{thm:UB_DirectSum}
    Let $k,n\in \NN$ and $t\in \ZZ_{\geq 0}$,
    and let $V $ be an $(n+t)$-generated rank-$n$ vector bundle over a scheme $X$.
    If  $k\le n$, or   $k>n$ and $X$ has $C_{n,\min\{n+t,k\}}$, then
    \[
    \gen\left(V^{\oplus k}\right)\le nk+\min\{n,k\}t.
    \]
\end{thm}

When $k\leq n$, the upper bound provided by the theorem is the naive upper bound
$k(n+t)$.
Since any scheme $X$ has $C_{1,m}$ and $C_{n,n+1}$,   the theorem applies without assumptions
on $X$ if $n=1$, or $k\leq n+1$, or $t=1$. The case $n=1$  
also follows from Theorem~\ref{TH:Schur-rank-1}.

\begin{proof}
    Suppose $v_1,\dots,v_{n+t}\in \Gamma(X,V)$ are generators of $V$. For $0\le j\le k-1$,   denote by $v_{i,j}$    
	the copy of $v_i$ in the $(j+1)$-component of $\Gamma(X,V^{\oplus k})=\Gamma(X,V)^{\oplus k}$.
    If $k\le n$, then the set $\{v_{i,j}\mid1\le i\le n+t,0\le j\le k-1\}$ generates $V^{\oplus k}$, 
    so we henceforth assume $k>n$.
    
    As in the proof of Theorem~\ref{TH:Schur-rank-1}, for $r=1,\dots,n+t+k-1$,
    let $S_r$ denote the sequence of $v_{i,j}$ with $i+j=r$.
    Let $A$ be  a matrix exhibiting $C_{n,\min\{n+t,k\}}$ for $X$.
    We first claim that $S:=\bigcup_{r=1}^{n+t+k-1} (A\star S_r)$ (notation as in Construction~\ref{CN:generic-lin-comb}) generates $V^{\oplus k}$.
    Again, by Proposition \ref{PR:local_generation},
it is enough to check it after specializing
to the residue fields of $X$. 
	We may therefore restrict to the case where $V$ is an $n$-dimensional vector
	space over a field $K$.
	Since $|S_r|\leq \min\{n+t,k\}$, 
	by Lemma~\ref{LM:generic-lin-comb}, 
	in order to check that $\Span S=V^{\oplus k}$
	it is enough to show that for every $r$,   at most $n$ elements from $S_r$
	are not in $\Span (S_1\cup \dots\cup S_{r-1})$.
	Indeed, for every  $i=1,\dots,n$, let $m_i = \min\{m\in \ZZ_{\geq 0} \mid \dim_{K} \Span(v_1,\dots,v_m) =i\}$.
	Consider a vector $v_{i,j}$ in $S_r$. If $i$ is not one of $m_1,\dots,m_n$,
	then $v_i\in \Span\{v_1,\dots,v_{i-1}\}$, and consequently,
	$v_{i,j}\in \Span\{v_{1,j},\cdots,v_{i-1,j}\}\subseteq \Span(S_1\cup\dots\cup S_{r-1})$.
	This is exactly what we want.
	
	It remains to check that $|S|\leq n(k+t)$. 
	Note that $|S_r|\leq n$ if and only if $r\leq n$ (in which case
	$|S_r|=r$) or $r\geq k+t$ (and then $|S_r|=n+t+k-r$). As a result,
	\begin{align*}
|S|&=\sum_{r=1}^n|A\star S_r|+\sum_{r=n+1}^{k+t-1}|A\star S_r|+\sum_{r=k+t}^{k+t+n-1}|A\star S_r|\\
&=\sum_{r=1}^nr+\sum_{r=n+1}^{k+t-1}n+\sum_{r=k+t}^{k+t+n-1}(n+t+k-r)\\
& =  \frac{n(n+1)}{2}+n(k+t-1-(n+1)+1)+\frac{n(n+1)}{2}=n(k+t).
\qedhere
\end{align*}
\end{proof}

\begin{thm}\label{thm:UB_EXT_n}
	Let $ n\in \NN$, $t\in \ZZ_{\geq 0}$,
    and let $V $ be an $(n+t)$-generated rank-$n$ vector bundle over a scheme $X$.
	Then
	\begin{enumerate}[(i)]
		\item $\gen\left(\extp^n V\right)\le 1+nt$.
		\item $\gen(\extp^{n-1}V)\leq n+(n-1)t= (n-1)(t+1)+1$.
	\end{enumerate}	     
\end{thm}

Part (i) agrees with the Basic Bound, but holds under no assumption on $X$.
Part (ii) improves the Basic Bound, which gives $\gen (\extp^{n-1}V)\leq {n\choose n-1}+nt=n+nt$.

\begin{proof}
	Let $v_1,\dots,v_{n+t}\in\Gamma(X,V)$ be   generators of $V$.

    (i) 
	For every integer $r$ in the interval  $[1+2+\dots+n,(1+t)+\dots+(n+t) ]$,
	let $S_r$ denote the sequence of sections   $v_{i_1}\wedge \dots\wedge v_{i_n}$
	with $1\le i_1<\dots<i_n\le n+t$ and $i_1+\dots+i_n=r$.
	Put $u_r=\sum_{v\in S_r} v$. 	
	It is enough to show that all the $u_r$
	generate $\extp^n V$. As in the proof of Theorem~\ref{TH:Schur-rank-1},
	we use Proposition~\ref{PR:local_generation} and Corollary~\ref{CR:gen-lin-comb-sum-case}
	to reduce to the case where $V$ is an $n$-dimensional vector space
	and to showing that all except possibly one member of $S_r$
	are in $\Span (S_1\cup \dots\cup S_{r-1})$, where here, we set $S_r=\emptyset$
	if $r<1+\dots+n$. 
	As in the proof of Theorem~\ref{thm:UB_DirectSum},	
	define $m_i=\min\{m\in\ZZ_{\geq 0}\mid \dim \Span\{v_1,\dots,v_m\}=i\}$.
	Let $ v_{i_1}\wedge\dots\wedge v_{i_n}$ ($i_1<\dots<i_n$)
	be a member of $S_r$.
	If it is not the case that $i_j=m_j$ for all $j=1,\dots,n$,
	then there is some $j$ such that $v_{i_j}\in \Span\{v_1,\dots,v_{i_j-1}\}$,
	and consequently, $v_{i_1}\wedge\dots\wedge v_{i_n}\in \Span(S_1\cup \dots \cup S_{r-1})$.
	It follows that all but maybe one member of $S_r$ is in $\Span(S_1\cup \dots \cup S_{r-1})$.

    (ii) 
	This is similar to (i), except we let 
	$S_r$ denote the sequence of sections   $v_{i_1}\wedge \dots\wedge v_{i_{n-1}}$
	with $1\le i_1<\dots<i_{n-1}\le n+t$ and $i_1+\dots+i_{n-1}=r$; here,
	$r$ takes values between $1+2+\dots+(n-1)$ and $(t+2)+\dots+(n+t)$.
	To show that the $u_r=\sum_{v\in S_r} v$ generate $\extp^{n-1}V$, proceed as in (i).
	At the end, observe that the numbers $\{(m_1+\dots+m_n)-m_i\}_{i=1,\dots,n}$
	are all distinct, and therefore for each $r$,
	there is at most one choice of $i_1<\cdots<i_{n-1}$
	in $\{m_1,\dots,m_n\}$ with $i_1+\dots+i_{n-1}=r$.
\end{proof}

\begin{thm}\label{thm:UB_EXT_2}
	Let $ n\geq 2$ and $t\geq 0$ be integers,
    and let $V $ be an $(n+t)$-generated rank-$n$ vector bundle over a scheme $X$. Then:
    \begin{enumerate}[(i)]
    	\item  $\gen ({\textstyle \extp^2} V)\leq
   	\begin{cases}
    {n\choose 2}+nt & \text{$n$ even} \\
    {n\choose 2}+(n-1)t & \text{$n$ odd}
    \end{cases}$
    	provided  $X$ has $C_{ \lfloor\frac{n}{2} \rfloor, \lfloor\frac{n+t}{2} \rfloor}$.
    	\item $\gen(S^2V)\le\binom{n+1}{2}+nt$ provided $X$ has $C_{ \lfloor\frac{n+1}{2} \rfloor, \lfloor\frac{n+t+1}{2} \rfloor}$
    	and $C_{\lfloor\frac{n}{2}\rfloor, \lfloor\frac{n+t}{2}\rfloor}$.
    \end{enumerate}
\end{thm}

	Part (i) improves the Basic Bound. Part (ii) proves the same bound under different assumptions.
	With a little work, it can be shown that when $n$ or $t$ are even,
	the condition $C_{ \lfloor\frac{n+1}{2} \rfloor, \lfloor\frac{n+t+1}{2} \rfloor}$ implies
	$C_{\lfloor\frac{n}{2}\rfloor, \lfloor\frac{n+t}{2}\rfloor}$.

\begin{proof}
	Let 
	$v_1,\dots,v_{n+t}$ be global sections generating $V$.

	(i) Let $A $ be the matrix exhibiting $C_{\left\lfloor\frac{n}{2}\right\rfloor,\left\lfloor\frac{n+t }{2}\right\rfloor}$
	for $X$. For every $3\leq r\leq 2(n+t)-1$, let $S_r$ denote the sequence of
	$v_i\wedge v_j\in \Gamma(X,\extp^2 V)$ with $i<j$ and $i+j=r$.
	Observe that $|S_r|\leq \left\lfloor\frac{n+t}{2}\right\rfloor$.
	We claim that  $S:=\bigcup_{r=3}^{2(n+t)-1} (A\star S_r)$ (notation as in Construction~\ref{CN:generic-lin-comb}) generates $\extp^2 V$. Arguing
	as  in the proof of Theorem~\ref{thm:UB_DirectSum},
	we reduce to the case where $V$ is an $n$-dimensional vector space,
	and into showing that at most $\left\lfloor\frac{n}{2}\right\rfloor$ members
	of $S_r$ do not live in $\Span(S_1\cup \dots\cup S_{r-1}$) (with the convention $S_1=S_2=\emptyset$).
	
	Consider a member $v_i\wedge v_j$ ($i<j$) of  $S_r$, and let $m_1,\dots,m_n$ be as in the proof of Theorem~\ref{thm:UB_EXT_n}.
	As in that proof,
	if either $i$ or $j$ is not in $\{m_1,\dots,m_n\}$, then $v_i\wedge v_j\in \Span(S_1\cup \dots\cup S_{r-1})$. The number of $i<j$ in $\{m_1,\dots,m_n\}$ which add up to $r$ is at most
	$\left\lfloor\frac{n}{2}\right\rfloor$, so all but possibly
	$\left\lfloor\frac{n}{2}\right\rfloor$ members of $S_r$
	are in $\Span(S_1\cup \dots\cup S_{r-1})$.

	It remains to count the number of elements in $S$.
	We have
	$|S_r|< \lfloor\frac{n}{2}\rfloor$ 
	if and only if $r\leq  2\lfloor\frac{n}{2}\rfloor $
	or $r\geq 2(t+n)-2\lfloor\frac{n}{2}\rfloor+2$,
	in which case $|S_r|=\lfloor\frac{r-1}{2}\rfloor$
	or $|S_r|=\lfloor \frac{2(n+t)-r+1}{2}\rfloor$, respectively.
	Thus,
	\begin{align*}
	|S|&\leq 2\cdot 2\cdot {\lfloor n/2\rfloor  \choose 2}+\left[
	\left(2(t+n)-2\left\lfloor\frac{n}{2}\right\rfloor +1\right) -
	\left( 2\left\lfloor\frac{n}{2}\right\rfloor+1\right) + 1
	\right]\cdot \left\lfloor\frac{n}{2}\right\rfloor 
	\end{align*}
	(the first term is the contribution of   $A\star S_r$
	for $r$-s with $|S_r|< \lfloor \frac{n}{2}\rfloor $, and the second
	term is the contribution of  $A\star S_r$ for all other $r$).
	It is routine to check that this evaluates to the upper bound of (i).

	(ii) 
	Let $A_0$ and $A_1$ be matrices exhibiting 	$C_{ \lfloor\frac{n+1}{2} \rfloor, \lfloor\frac{n+t+1}{2} \rfloor}$ and $C_{\lfloor\frac{n}{2}\rfloor, \lfloor\frac{n+t}{2}\rfloor}$ for $X$,
	respectively.
	For $v,w\in \Gamma(X,V)$, we write the image of $v\otimes w$
	in $\Gamma(X,S^2V)$ as $v\cdot w=w\cdot v$.
	Define 	$S_r$ ($2\leq r\leq 2n+2t$) to be the sequence of $v_iv_j\in \Gamma(X,S^2V)$
	with $i\leq j$ and $i+j=r$. We claim that 
	$\bigcup_{r=2}^{2n+2t} (A_{r\bmod 2}\star S_r)$ generates $S^2V$.
	
	As in (i), 
	we reduce to the case where $V$ is an $n$-dimensional
	vector space over a field $K$, and use Lemma~\ref{LM:generic-lin-comb} to prove
	that $\bigcup_{r=2}^{2n+2t} (A_{r\bmod 2}\star S_r)$ spans $S^2 V$.
	To that end, we need to check that when
	$r$ even (resp.\ odd), (a) $|S_r|\leq \lfloor\frac{n+t+1}{2}\rfloor$
	(resp.\ $|S_r|\leq \lfloor\frac{n+t}{2}\rfloor$) and (b) all
	except possibly $\lfloor \frac{n+1}{2}\rfloor$ 
	(resp.\ $\lfloor \frac{n}{2}\rfloor$) vectors in $S_r$
	are in $\Span(\bigcup_{i<r} S_i)$.
	To see (a), note that $|S_r|=\min\{\lfloor\frac{r}{2}\rfloor,\lfloor\frac{2n+2t+2-r}{2}\rfloor\}$.
	Thus, if $n+t+1$ is even, then $\max\{|S_r|\,:\,\text{$r$ even}\}=\lfloor\frac{n+t+1}{2}\rfloor$
	and $\max\{|S_r|\,:\,\text{$r$ odd}\}=\lfloor\frac{n+t}{2}\rfloor$, as required.
	On the other hand, if $n+t+1$ is odd, then
	$\max\{|S_r|\,:\,\text{$r$ even}\}=\lfloor\frac{n+t}{2}\rfloor=\lfloor\frac{n+t+1}{2}\rfloor$
	and $\max\{|S_r|\,:\,\text{$r$ odd}\}=\lfloor\frac{n+t+1}{2}\rfloor=\lfloor\frac{n+t}{2}\rfloor$.
	The proof of (b) is similar to the argument in (i) and
	reduces to bounding the number of  pairs $(m_i,m_j)$ ($m_1,\dots,m_n$
	as in (i)) satisfying $m_i\leq m_j$ and $m_i+m_j=r$. For every $r$, the
	number of such pairs is at most $\lfloor \frac{n+1}{2}\rfloor$.
	However, for odd $r$, we cannot have $m_i+m_i=r$, and so
	there are at most $\lfloor \frac{n}{2}\rfloor$ such pairs.
	
	We omit the straightforward verification that $\sum_{r=2}^{2n+2t} |A_{r\bmod 2}\star S_r|=
	{n+1\choose 2}+nt$.
\end{proof}

\begin{remark}\label{RM:UB_general_Schur}
	The proofs of Theorems~\ref{thm:UB_EXT_n} and~\ref{thm:UB_EXT_2}
	extend  to all Schur functors $S^\lambda$ with $\ell(\lambda)\leq n$.
	Indeed, start with $n+t$ global sections $v_1,\dots,v_{n+t}$
	generating $V/X$.
	Let $\tilde{\lambda}$ denote the conjugate partition
	and put $\ell=\ell(\tilde{\lambda})$.
	Then
	$S^\lambda V$ is a quotient of $\extp^{\tilde{\lambda}_1}V\otimes\cdots\otimes \extp^{\tilde{\lambda}_\ell}V$ (see \cite[Dfn.~4.9]{Efimov2017_derived_cats_grassmannians}).
	Let $\mathrm{SSYT}(\lambda,n+t)$
	denote the set of  semistandard Young tableaux with labels in $\{1,\dots,n+t\}$.
	Every   $T\in \mathrm{SSYT}(\lambda,n+t)$ gives
	rise to a global section $v_T\in \Gamma(X,S^\lambda V)$, defined
	as the image of $\bigotimes_{j=1}^{\ell}(v_{T(1,j)}\wedge \dots\wedge v_{T(\tilde{\lambda}_j,j)})$
	in $SV$. We can now let $S_r$ be the set of $v_T$ with $T\in  \mathrm{SSYT}(\lambda,n+t)$
	whose labels add up to $r$.  
	When $V$ is an $n$-dimensional vector space and we put $m_i=\min\{m\in\ZZ_{\geq 0}\mid \dim \Span\{v_1,\dots,v_m\}=i\}$, all members of $S_r-\{v_T\,|\, T\in \mathrm{SSYT}(\lambda,\{m_1,\dots,m_n\})\} $
	are in fact in $\Span(S_1\cup \dots\cup S_{r-1})$. 
	Consequently, all but possibly 
	\[k_r:= \max_{ 1\leq m_1<\dots<m_n\leq n+t}\left|\left\{T\in \mathrm{SSYT}(\lambda,\{m_1,\dots,m_n\})\,:\,\sum_{(i,j)\in \lambda} T(i,j)=r\right\}\right|\] 
	elements in $S_r$ are in $\Span(S_1\cup \dots\cup S_{r-1})$.
	Returning to the general case, setting
	$p_r =|S_r|$,
	and assuming $A_r\in \Mat_{k_r\times \max\{p_r,k_r\}}(\Gamma(X,\calO_X))$
	exhibits $C_{k_r,\max\{p_r,k_r\}}$ for $X$, this means that the
	set $\bigcup_{r\in \NN} (A_r\star S_r)$ generates $S^\lambda V$.

	For $\lambda\in\{(1^n), (1^{n-1}), (1^2), (2)\}$, this   recovers
	the proofs of Theorems~\ref{thm:UB_EXT_n} and~\ref{thm:UB_EXT_2}.
	Unfortunately,  the numbers $k_r$, $p_r$ and $\sum_{r} |A_r\star S_r|=\sum_r\min\{|S_r|,k_r\}$
	are difficult to compute in general, and computation of particular examples
	suggests that the upper bound $\gen SV \leq \sum_r\min\{|S_r|,k_r\}$ is usually
	poorer than the Basic Bound.
\end{remark}

\section{A General Lower Bound on Number of Generators}
\label{sec:lower-bound}

Let $S:\VB_{n_1,\dots,n_r}\to \VB_N$ be a functor,
and let $P_1,\dots,P_r/R$ be the generic family of projective modules with
$\rank P_i=n_i$ and $\gen P_i\leq n_i+t_i$ over a field $K$. 
In this section, we establish a lower bound on $\gen S(P_1,\dots,P_r)$ (Corollary~\ref{CR:lower-bound-for-n-essential}) which matches
the Basic Bound \eqref{EQ:basic_bound_family}, and applies to all \emph{polynomial} 
functors $S$  satisfying a mild assumption.

We begin with introducing a property  
of multifunctors.
Throughout, let $\vecsp $ denote the category of finite-dimensional complex vector spaces,
and let $\vecsp^r=\vecsp\times\dots\times\vecsp$ ($r$ times).

\begin{defn}\label{DF:n-essential}
	Let $F: \vecsp^r \to \vecsp$ be  a multifunctor.

	(i) Let $V_1,\dots,V_r$ be $\CC$-vector spaces, 
	and for every $i=1,\dots,r$, let $U_i$ be a subspace of $V_i$.
	We say that $v\in F(V_1,\dots,V_r)$ is defined over $(U_1,\dots,U_r)$
	if $v$ is in the image of the map $F(U_1,\dots,U_r)\to F(V_1,\dots,V_r)$
	induced by the inclusions $U_i\to V_i$.
	
	(ii) We say that $v\in F(V_1,\dots,V_r)$ is \emph{essential} if whenever
	it is defined over $(U_1,\dots,U_r)$ as above, we have $U_i=V_i$ for all $i$.
	
	(iii) We say that $F$ is $(n_1,\dots,n_r)$-essential if $F(\CC^{n_1},\dots,\CC^{n_r})$ 
	contains an essential vector. 
\end{defn}

\begin{example}\label{EX:essential-functors}
	(i) 
	It is straightforward to check
	that the $k$-fold direct sum functor $\id^{\oplus k}:\vecsp\to \vecsp$
	is $n$-essential if and only if $k\geq n$.

	(ii) The functor $\extp^n$ is $n$-essential, because it vanishes on $(n-1)$-dimensional subspaces.
	
	(iii) The bifunctor $(U,V)\mapsto U\otimes V:\vecsp^2\to \vecsp$
	is $(n,n)$-essential for every $n$, because for any basis $e_1,\dots,e_n$
	of $\CC^n$, the tensor $t=\sum_{i=1}^n e_i\otimes e_i$ is essential.
	This holds because the standard isomorphism $\CC^n \otimes \CC^n \cong \Mat_n(\CC)$
	sends non-essential tensors to matrices of rank $< n$.

	(iv) Let $F:\vecsp^{r-1}\to \vecsp$ be a functor, and let
	$G:\vecsp^r\to \vecsp$ be defined by $G(V_1,\dots,V_r)=F(V_1,\dots,V_{r-1})\otimes V_r$
	and similarly on morphisms. If $n_r > \dim F(\CC^{n_1},\dots,\CC^{n_{r-1}})$,
	then $G$ is not $(n_1,\dots,n_r)$-essential.
	Indeed, letting $e_1,\dots,e_N$ be a basis for $U:=F(\CC^{n_1},\dots,\CC^{n_{r-1}})$,
	every $w\in U\otimes \CC^{n_r}$ can be written as $w=\sum_{i=1}^N e_i\otimes v_i$
	for some $v_1,\dots,v_N\in \CC^{n_r}$. Writing $V=\Span\{v_1,\dots,v_N\}$,
	we see that $w$ is defined over $(\CC^{n_1},\dots,\CC^{n_{r-1}},V)$, and $V\neq \CC^{n_r}$
	because $\dim V=N<n_r$. 
	This shows that the bifunctor
	$(U,V)\mapsto U\otimes V:\vecsp^2\to\vecsp$ from (iii)
	is \emph{not} $(n_1,n_2)$-essential if $n_1\neq n_2$.
\end{example}

More examples will be given later.

For the next results, recall that one can associate with every
Schur positive multisymmetric polynomial $g\in\Lambda(n_1,\dots,n_r)$
a Schur multifunctor $S^g:\vecsp^r\to \vecsp$ (\S\ref{subsec:multisim}).

\begin{lemma}\label{LM:Schur-of-intersection}
	Let $g\in\Lambda(n_1,\dots,n_r)$ be a Schur positive multisymmetric polynomial.
	Let
	$V_1,\dots,V_r\in \vecsp$, and for every $i=1,\dots,r$,
	let $U_i$ and $U'_i$ be subspaces of $V_i$.
	We abbreviate $V_\bullet =(V_1,\dots,V_r)$.
	Then the induced maps $S^g(U_\bullet)\to S^g(V_\bullet)$, $S^g(U'_\bullet)\to S^g(V_\bullet)$
	are injective and   $S^g(U_\bullet)\cap S^g (U'_\bullet)=
	S^g(U_1\cap U'_1,\dots,U_r\cap U'_r)$.
\end{lemma}

\begin{proof}
	It is enough to check this when $g=s^{n_1,\dots,n_r}_{\mu_1,\dots,\mu_r}$
	(notation as in \S\ref{subsec:multisim}).
	In this case $S^g (V_\bullet)=S^{\mu_1}V_1\otimes \dots\otimes S^{\mu_r} V_r$.
	We give the remainder of the proof for $r=1$, since 
	the general case is similar and just requires keeping track of more indices. 
	
	Write $\lambda=\mu_1$ and   $S=S^\lambda$, $U=U_1$, $U'=U'_1$. 
	There is a basis $B$ of $V$ with subsets $C,C'\subseteq B$
	such that $U=\Span C$, $U'=\Span C'$ and $U\cap U'=\Span (C\cap C')$.
	Fix a linear ordering on $B$.
	By \cite[Thm.~II.2.16]{AkinBuchsbaumWeyman1982} (for instance),
	one can construct from $B$ a basis $\hat{B}$ to $SV$ 
	whose elements are indexed by $\mathrm{SSYT}(\lambda,B)$, the 
	semistandard Young tableaux of shape $\lambda$ with labels from $B$.
	(Here, `semistandard'   should be interpreted w.r.t.\ the linear ordering on $B$.)
	That construction also shows that the similarly defined $\hat{C}$, $\hat{C}'$ and $(C\cap C')\hat{\,}$ are bases
	for $SU$, $SU'$ and $S(U\cap U')$, respectively. However, it is clear
	from the construction in {\it op.\ cit.} that $\hat{C}\cap \hat{C}'=(C\cap C')\hat{\,}$ (because
	$\mathrm{SSYT}(\lambda,C)\cap \mathrm{SSYT}(\lambda,C')=
	\mathrm{SSYT}(\lambda,C\cap C')$). This means that $SU\to SV$ and $SU'\to SV$ 
	are injective and that $SU\cap S U'=S(U\cap U')$.
\end{proof}

\begin{cor}\label{CR:defining-subspace}
	Let $g,V_1,\dots,V_r$ be as in Lemma~\ref{LM:Schur-of-intersection},
	and let $\phi\in S^g(V_\bullet)$.
	Then the set of subspaces $U_\bullet=(U_1,\dots,U_r)$ with $U_i\subseteq V_i$
	such that $\phi$ is defined over $U_\bullet$ has a unique minimal element (w.r.t.\ component-wise inclusion).
\end{cor}

We denote the minimal $U_\bullet=(U_1,\dots,U_r)$ such that $\phi$ is defined over $U_\bullet$
by $\langle \phi \rangle$. We also write $\langle \phi\rangle_i$ for $U_i$.

The corollary says
that a Schur multifunctor $S^g:\vecsp^r\to\vecsp$ 
is $(n_1,\dots,n_r)$-essential if and only if there exists $\phi\in S^g(\CC^{n_1},\dots,\CC^{n_r})$
such that   $\langle \phi\rangle=(\CC^{n_1},\dots,\CC^{n_r})$. Of course, one can replace
$\CC^{n_1},\dots,\CC^{n_r}$ with other complex vector spaces of the same dimension.

Let $g\in \Lambda(n_1,\dots,n_r)$ be Schur positive, put $\vec{n}=(n_1,\dots,n_r)$,
and let $\vec{m}=(m_1,\dots,m_r)$ be another vector  of natural numbers with $n_i\leq m_i$
for all $i$. We associate with $S=S^g$ an irreducible complex  projective variety
\[
Z(S,\vec{n},\vec{m})
\]
as follows. Let $H=S(\CC^{m_1},\dots,\CC^{m_r})$,
and let $\BP(H)$ be the projective space of one-dimensional subspaces of $H$.
The variety $Z(S,\vec{n},\vec{m})$ is the set of classes $[\phi]\in \BP(H)$
such that $\dim\langle\phi\rangle_i\leq n_i$ for all $i=1,\dots,r$.
At this point, it is not clear why $Z(S,\vec{n},\vec{m})$  is closed and irreducible
in $\BP(H)$, and hence has the structure of a complex irreducible projective variety; this will be shown in the next theorem. 
Taking that for granted, 
we first note that the varieties $Z(S,\vec{n},\vec{m})$ include   famous examples featuring
in enumerative geometry, e.g., some determinantal varieties.

\begin{example}\label{EX:ZSn}
	(i) For integers $k,m\geq n$,
	let $X_{\leq n}(k,m)$ denote the projective complex variety
	of $k\times m$ matrices of rank $\leq n$, that is, the variety of 
	$[M]\in \BP(\Mat_{k\times m}(\CC))$ with $\rank M\leq n$.
	Consider the functor $\id^{\oplus k}:\vecsp\to\vecsp$.
	Then the pair 
	$X_{\leq n}(k,m)\subseteq \BP(\Mat_{k\times m}(\CC))$
	is isomorphic to the pair $Z(\id^{\oplus k},n,m)\subseteq \BP((\CC^m)^{\oplus k})$.
	To see this, identify   $M\in \Mat_{k\times m}(\CC)$
	with $(R_1(M),\dots,R_k(M))\in (\CC^m)^{\oplus k}$, where
	$R_i(M)$ is the $i$-th row of $M$.

	The pair 
	$X_{\leq n}(k,m)\subseteq \BP(\Mat_{k\times m}(\CC))$ is also isomorphic
	to  $Z(T,(n,n),(k,m))\subseteq \BP(\CC^k\otimes \CC^m)$
	for the  bifunctor $T (V_1,V_2)= V_1\otimes V_2$.
	For this, identify $\CC^k\otimes \CC^m$ with $\Mat_{k\times m}(\CC)$
	in the usual way, i.e., by linearly extending  $u\otimes v\mapsto u  v^T$
	($u\in \CC^k$ and $v\in \CC^m$ are column vectors).
	
	(ii) 
	Let $\Skew_m(\CC)$ denote the  vector space
	of complex skew-symmetric $m\times m$ matrices,
	and let $X_{\leq n}^-(m)$ be the closed subvariety
	of $\BP(\Skew_m(\CC))$ consisting of classes
	of matrices of   rank $\leq n$.
	Then the pair $X_{\leq n}^{-}(m)\subseteq \BP(\Skew_{m}(\CC))$
	is isomorphic
	to   $Z(\extp^2,n,m)\subseteq \BP(\extp^2\CC^m)$.
	To see this,  replace
	$\CC^m$ with
	$V:=(\CC^m)^\vee$ in the definition of $Z(\extp^2,n,m)$.
	Then   $\extp^2V$ is the vector space  of alternating bilinear forms
	on $\CC^m$, which can be   identified with $\Skew_m(\CC)$.
	All subspaces of $V$ have the form $U^\perp:=\{\vphi\in V:\vphi(U)=0\}$
	for some subspace $U\subseteq \CC^m$,
	and
	an alternating bilinear form $b\in \extp^2V$ is defined on $U^\perp$
	if and only if $U$ is contained in its radical.
	This means that the skew-symmetric matrix corresponding to $b\in\extp^2 V$
	has rank $\leq n$ if and only if $b$ is defined on an $n$-dimensional
	subspace of $V$.

	(iii) 
	Let $\Sym_m(\CC)$ denote the  vector space
	of complex symmetric $m\times m$ matrices,
	and let $X_{\leq n}^+(m)$ be the closed subvariety
	of $\BP(\Sym_m(\CC))$ consisting of classes
	of matrices of   rank $\leq n$.	
	Then   $X_{\leq n}^{+}(m)\subseteq \BP(\Sym_{m}(\CC))$
	is isomorphic
	to   $Z(S^2,n,m)\subseteq \BP(S^2\CC^m)$.
	This  is shown as in  (ii), using symmetric bilinear forms.

	(iv) The variety $Z(\extp^n,n,m)\subseteq \BP(\extp^n \CC^m)$ ($n\leq m$)
	is just the image of the Pl\"ucker embedding $\Gr(n,m) \to \BP^{{m\choose n}-1}$ over $\CC$.
\end{example}

Under some assumptions, 
the next key theorem says
that
the degree of $Z(S^g,\vec{n},\vec{m})$ is precisely
the Schur coefficient of a logarithmic plethysm appearing in Corollary~\ref{CR:pleth-supp-lower-bound}.

\begin{thm}\label{TH:lower-bound-for-n-essential}
	Let $\vec{n}=(n_1,\dots,n_r)$
and   $\vec{m}=(m_1,\dots,m_r)$ be vectors of natural numbers such
that $t_i:=m_i-n_i\geq 0$  
for all $i=1,\dots,r$. 
	Let $g\in \Lambda(n_1,\dots,n_r)$ be Schur positive, and put 
	$H=S^g(\CC^{m_1},\dots,\CC^{m_r})$.
	Then $ Z(S^g,\vec{n},\vec{m})$ is a closed irreducible subvariety
	of $\BP(H)$. Moreover,
	if $S^g$ is $\vec{n}$-essential, then $\dim Z(S^g,\vec{n},\vec{m})=N-1+\sum_{i=1}^r n_it_i$,
	where $N=\dim S^g(\CC^{n_1},\dots,\CC^{n_r})=g(1^{n_1},\dots,1^{n_r})$,
	and
	\[
	\deg_{\BP(H)} Z(S^g,\vec{n},\vec{m})=[s_{(t_1^{n_1}),\dots,(t_r^{n_r})}]h_{n_1t_1+\dots +n_rt_r}\{g\}
	\]
	(notation as in \S\ref{subsec:multisim} and Section~\ref{sec:plethysm}).
\end{thm}

\begin{proof}
	Put   $S=S^g$ and $Z=Z(S^g,\vec{n},\vec{m})$.
	Let $V_1,\dots,V_r/X$ be the universal
	family of vector bundles of ranks $\vec{n}$
	and numbers of generators $\vec{m}$ over $\CC$ (\S\ref{subsec:families}).
	Then $X=\Gr(n_1,\CC^{m_1})\times\dots\times \Gr(n_r,\CC^{m_r})$,
	where $\Gr(n,\CC^m)$ is the complex Grassmannian of $n$-spaces in $\CC^m$,
	and all products are   over $\CC$.

\smallskip
	
	{\it Step 1.} 
	Recall that $V_i^{\vee}$ is the pullback of the tautological vector  
	bundle on $\Gr(n_i,\CC^{m_i})$ to $X$. Thus, 
	we may view $V_i^{\vee}$ as a subbundle of $\calO_X^{m_i}$.
	Put $W=S(V_1^{\vee},\dots,V_r^{\vee})$, and let $Y:=\BP(W/X)$ be the projective
	bundle associated to $W/X$.
	The embeddings $V_i^{\vee}\to \calO_X^{m_i}$ give rise
	to a vector-bundle morphism $W\to S(\calO_X^{m_1},\dots,\calO_X^{m_r})$.
	This, in turn, gives rise to a morphism
	$\vphi:Y\to \BP(H)$
	defined as the composition
	\begin{equation}\label{EQ:vphi-dfn}
	Y=\BP(W/X)\to \BP(S(\calO_X^{m_1},\dots,\calO_X^{m_r})/X)=X\times  \BP(H)\xrightarrow{\mathrm{pr}_2} \BP(H).
	\end{equation}
	On the level of complex points, $\vphi$ has the following explicit description.
	A (complex) point of $Y$ consists of a pair $(U_\bullet,[\phi])$, where $\phi\in H=S(\CC^{m_1},\dots,\CC^{m_r})$,
	and $U_\bullet=(U_1,\dots,U_r)$ is 
	a tuple of subspaces of $(\CC^{m_1},\dots,\CC^{m_r})$ of dimensions $(n_1,\dots,n_r)$ 
	over which $\phi$
	is defined. The morphism $\vphi$ maps $(U_\bullet,[\phi])$ to $[\phi]\in \BP(H)$.
	From this description, we see that
	the (set-theoretic) image of $\vphi:Y\to \BP(H)$ is precisely $Z=Z(S^g,\vec{n},\vec{m})$.
	Since $Y$ is irreducible and proper over $\CC$, this means that $Z $
	is a closed irreducible subvariety of $\BP(H)$.
	
\smallskip
	
	For the remainder of the proof, suppose that $S=S^g$ is $\vec{n}$-essential.
	
\smallskip	
	
	{\it Step 2.} 
	We  
	claim that $\vphi:Y\to Z $ is a birational
	equivalence. Since $\vphi$ is a surjective morphism of complex varieties, 
	it is enough to check that for a general $[\phi]\in Z$,
	the fiber $\vphi^{-1}([\phi])$ consists of a single point.
	Note first that any   $[\phi]\in Z$ satisfying $\dim  \langle \phi\rangle_i=n_i$
	for every $i=1,\dots,r$ has this property. Indeed, if $[\phi]=\vphi(U_\bullet,[\phi])=\vphi(U'_\bullet,[\phi])$ for $(U_\bullet,[\phi]), (U'_\bullet,[\phi])\in Y$,
	then Corollary~\ref{CR:defining-subspace} implies
	$\langle \phi\rangle_i\subseteq U_i\cap U'_i$ for every $i$.
	Dimension considerations   force $U_i=\langle \phi\rangle_i=U'_i$, hence $U_\bullet=U'_\bullet$.
	Observe further that our assumption that 
	$S^g$ is $\vec{n}$-essential implies that there is some $[\phi]\in Z$ with
	$\dim  \langle \phi\rangle_i=n_i$
	for all $i$ --- take the image of an essential $w\in S^g(U_\bullet)$ in $S^g(\CC^{m_1},\dots,\CC^{m_r})$.
	To see that a general $[\phi]$ has this property, let $\vec{n}[i]=(n_1,\dots,n_{i-1},n_i-1,n_{i+1},\dots,n_r)$, and consider $Z_i:=Z(S^g,\vec{n}[i],\vec{m})$.
	Then $Z':= Z-\bigcup_{i=1}^r Z_i$ is precisely the set of $[\phi]\in Z$
	satisfying $\dim  \langle \phi\rangle_i=n_i$
	for all $i$.
	The argument proving that $Z$ is closed in $\BP(H)$ also
	shows that the $Z_i$ are closed in $\BP(H)$, so $Z'$ is Zariski open in $Z$.
	We already  saw that $Z'\neq\emptyset$, hence our claim.
	
	Our claim implies that $\dim Z=\dim Y=\dim X + N-1=N-1+\sum_{i=1}^r n_i t_i$. 
	
\medskip

	{\it Step 3.} Let $\calO_Y(-1)$ be the tautological line bundle
	on $Y=\BP(W/X)$, and let $\xi=c_1(\calO_Y(1))\in \CH^1Y$.
	Put $d=\dim Y= N-1+\sum_{i=1}^r n_i t_i$. Then  $\xi^d$ is a $0$-cycle
	on $Y$.
	We claim that
	\begin{equation}\label{EQ:xi-d-degree}
	\deg  \xi^{d}=
	\deg_{\BP(H)} Z.
	\end{equation}
	To see this, observe that by the definition of $\vphi$, see \eqref{EQ:vphi-dfn}, we have
	\begin{equation*}\label{EQ:vphi-star}
	\vphi^*\cal O_{\BP(H)}(1)\cong    \cal O_Y(1),
	\end{equation*} 
	because 
	$\mathrm{pr}_2^*\cal O_{\BP(H)}(-1)=\cal O_{\BP(S(\cal O_X^{m_1},\dots,\calO_X^{m_r})/X)}(-1)$ and the pullback
	of the latter along $\BP(W/X)\to  \BP(S(\cal O_X^{m_1},\dots,\calO_X^{m_r})/X)$ is $\cal O_{\BP(W/X)}(-1)=\cal O_Y(-1)$. Letting $h=c_1(\calO_{\BP(H)}(1))$, this means that
	$\vphi^*h=\xi$, and hence $\vphi^*(h^d)=\xi^d$ in $\CH^d Y=\CH_0 Y$. 
	The morphism $\vphi:Y\to \BP(H)$ is proper, and by Step~2, $\vphi_*[Y] =[Z]$ in $\CH_d\BP(H)$.
	Therefore, by the projection formula \cite[Proposition~2.5(c)]{Fulton1998_intersection_theory_2nd_ed},
	\[
	\vphi_*(\xi^{d} )=\vphi_*(\vphi^* (h^{d})\cap [Y])=h^{d} \cap \vphi_*[Y]=
	h^{d}\cap [Z ] 
	\]
	in  $\CH_0\BP(H)$. Taking the degrees of both sides, and using that $\vphi_*$ preserves
	degrees of $0$-cycles gives \eqref{EQ:xi-d-degree}.
	
	\smallskip
	
	{\it Step 4.} 
	Let $\alpha=[s_{(t_1^{n_1}),\dots,(t_r^{n_r})}]h_{n_1t_1+\dots +n_rt_r}\{g\}$.
	By \eqref{EQ:xi-d-degree}, in order to finish the proof, it is enough
	to show that 
	\[
	\deg \xi^d=\alpha.
	\]
	Let $\pi:Y=\BP(W/X)\to X$ be the structure morphism, and put $k:=\sum_{i=1}^r n_it_i$.
	By the definition of Segre classes (see \cite[Chp.~3]{Fulton1998_intersection_theory_2nd_ed}),\footnote{
		The  factor $(-1)^k$  occurs because of our sign conventions. See Remark~\ref{RM:Segre-sign-convention}.
	}
	\[
	\pi_* (\xi^d)=\pi_*(\xi^{N-1+k})=(-1)^{k} s_{k}(W) 
	\]
	in $\CH_0 X=\CH^k X$.
	Taking the degrees of both sides gives
	\begin{align*}
	\deg \xi^d &= (-1)^k \deg s_k(W)=(-1)^k \deg s_k(S(V_1^{\vee},\dots,V_r^{\vee}))
	\\
	&=(-1)^k \deg s_k(S(V_1 ,\dots,V_r )^{\vee})=\deg s_k(S(V_1 ,\dots,V_r )) .
	\end{align*}
	By Theorem~\ref{TH:Segre_classes_of_Schur_func}, 
	$s_k (S(V_1 ,\dots,V_r ))=h_k\{g\}(V_1,\dots,V_r)$.
	Since $h_k\{g\}$ is homogeneous of degree $k=\sum_{i=1}^r n_i t_i$,
	Proposition~\ref{PR:Chow_ring_of_generic_family}  (see also Proposition~\ref{PR:rel_P_V_family}) tells us that
	\[
	h_k\{g\}(V_1,\dots,V_r)=
	\alpha \,s_{(t_1^{n_1})}(V_1)\cdots s_{(t_r^{n_r})}(V_r).
	\]
	By the same proposition,
	$\CH_0 X=\CH^k X$ is a rank-$1$ free abelian group generated
	by $ s_{(t_1^{n_1})}(V_1)\cdots s_{(t_r^{n_r})}(V_r)$, so the latter has degree $1$
	or $-1$ (because $X$ has $\CC$-points). This means that
	\[
	\deg s_k(S(V_1 ,\dots,V_r )) =
	\alpha \deg s_{(t_1^{n_1})}(V_1)\cdots s_{(t_r^{n_r})}(V_r)=\pm \alpha,
	\]
	and it follows that $\deg \xi^d =\pm \alpha$.
	However, by Corollary~\ref{CR:Schur_pos},
	$\alpha\geq 0$, and by
	Step~3, $\deg \xi^d=\deg_{\BP(H)} Z\geq 0$, so we must have $\deg \xi^d=\alpha$,
	and the proof
	is complete.
	(This   also shows that $ s_{(t_1^{n_1})}(V_1)\cdots s_{(t_r^{n_r})}(V_r)$ has
	degree $1$, a fact which can also be checked directly with more work.) 
\end{proof}

	\begin{cor}\label{CR:lower-bound-for-n-essential}
		Let $n_1,\dots,n_r\in \NN$, $t_1,\dots,t_r\in \ZZ_{\geq0}$, and let 
		$P_1,\dots,P_r/R$ be the generic family
		of projective modules with $\rank P_i=n_i$ and $\gen P_i\leq n_i+t_i$
		over a field $K$.
		Let $S:\VB_{n_1,\dots,n_r}\to \VB_N$ be a \emph{polynomial} functor
		and let $g=g_S\in \Lambda(n_1,\dots,n_r)$ be its  
		multisymmetric polynomial (see \S\ref{subsec:VBn-dfn}).
		If the Schur multifunctor $S^g$ is $\vec{n}$-essential, then
		\[
		\gen S(P_1,\dots,P_r)=N+\sum_{i=1}^r n_it_i.
		\]
	\end{cor}

	\begin{proof}
		By Theorem~\ref{TH:lower-bound-for-n-essential}, $[s_{(t_1^{n_1}),\dots,(t_r^{n_r})}]h_{n_1t_1+\dots+n_rt_r}\{g\}$ is the degree of an irreducible projective variety, hence nonzero.
		The corollary now follows from Corollary~\ref{CR:pleth-supp-lower-bound}
		and the Basic Bound (Theorem~\ref{TH:basic_bound}(ii)).
	\end{proof}
	
	When  Corollary~\ref{CR:lower-bound-for-n-essential} applies, it says that the Basic Bound \eqref{EQ:basic_bound_family} cannot be improved for the given $S$ and $n_1,\dots,n_r$.
	Unfortunately, the corollary does not address non-polynomial functors, and it would 
	be interesting to have a result of the same flavor in the non-polynomial case. 
	
	\begin{example}
		Let $P/R$ be the generic $(n+t)$-generated rank-$n$ projective module
		over a field $K$. Then $\gen(\extp^n P)=1+nt$ and $\gen(P^{\oplus k})=nk+nt$
		for all $k\geq n$. This follows from Example~\ref{EX:essential-functors}(i)--(ii) and Corollary~\ref{CR:lower-bound-for-n-essential}. (Note that $\extp^n =S^g$ for $g=x_1\cdots x_n$ and $\id^{\oplus k}=S^g$
		for $g=k(x_1+\dots+x_n)$.) More direct proofs of these statements
		will be given in Section~\ref{sec:Schur-expansions}.
	\end{example}
	
	We finish with noting that the condition
	``$S^g$ is $\vec{n}$-essential''
	holds under very mild assumptions on $g$ and $\vec{n}$.
	
	\begin{prop}\label{PR:n-essen-crit-multi}
	Let $g\in \Lambda(n_1,\dots,n_r)$ be a Schur-positive multisymmetric polynomial.
	Suppose that for every $i=1,\dots,r$, we have
	\[g(1^{n_1},\dots, 1^{n_{i-1}},1^{n_i-1},1^{n_{i+1}},\dots,1^{n_r})+n_i\leq g(1^{n_1},\dots,1^{n_r}),\]
	or equiv., 
	$\dim S^g(\CC^{n_1},\dots,\CC^{n_i-1},\dots,\CC^{n_r})+n_i\leq \dim S^g(\CC^{n_1},\dots,\CC^{n_r})$.	
	Then $S^g$ is $(n_1,\dots,n_r)$-essential.
\end{prop}

	We classify the $n$-essential Schur functors $S^g:\vecsp\to \vecsp$
	in the next section (Theorem~\ref{TH:n-essential-classification}).
	That classification implies that the sufficient condition in Proposition~\ref{PR:n-essen-crit-multi} is 
	not necessary in general.

\begin{proof}
	We use notation introduced in Steps~1 and~2 of the proof of Theorem~\ref{TH:lower-bound-for-n-essential}
	with $\vec{m}=\vec{n}=(n_1,\dots,n_r)$.
	In particular, $H  =S(\CC^{n_1},\dots,\CC^{n_r})$.
	By Step~2 of that proof, if $\BP(H)-\bigcup_{i=1}^r Z_i$ is nonempty,
	then there is $\phi\in H $
	such that $\dim \langle\phi\rangle_i=n_i$ for all $i$, meaning that $S$ is 
	$\vec{n}$-essential.
	However, we have $\dim \BP(H)= g(1^{n_1},\dots,1^{n_r})-1$, while
	\begin{align*}
	\dim Z_i & \leq \dim S(\CC^{n_1},\dots,\CC^{n_i-1},\dots,\CC^{n_r})-1
	\\
	&\qquad +
	\dim [\Gr(n_1,\CC^{n_1})\times \dots \times \Gr(n_i-1,\CC^{n_i})\times \dots \times \Gr(n_r,\CC^{n_r})]
	\\
	&=g(1^{n_1},\dots, 1^{n_{i-1}},1^{n_i-1},1^{n_{i+1}},\dots,1^{n_r})-1+n_i-1.
	\end{align*}
	Our assumption therefore means that $\dim Z_i<\dim \BP(H)$ for all $i$,
	hence $\BP(H)-\bigcup_{i=1}^r Z_i\neq \emptyset$ and we are done.
\end{proof}

\begin{example}\label{EX:LB-tensor-essential}
	Let $n_1,\dots,n_r\in \NN$ ($r\geq 2$) be natural numbers such that $n_i\leq \prod_{j\neq i}n_j$
	for all $i=1,\dots,r$ (e.g., if $n_1=\dots=n_r$).
	One readily checks that the Schur multifunctor $S(V_1,\dots,V_r)=V_1\otimes \cdots \otimes V_r$
	(corresponding to $g=\prod_{i=1}^r (x_{i,1}+\dots+x_{i,n_i})$) satisfies
	the condition of Proposition~\ref{PR:n-essen-crit-multi}, and is therefore
	$(n_1,\dots,n_r)$-essential. Thus, with notation as in Corollary~\ref{CR:lower-bound-for-n-essential}, $\gen(P_1\otimes\dots\otimes P_r)=n_1\cdots n_r+\sum_{i=1}^r n_it_i$.
\end{example}

\section{Classification of $n$-Essential Schur Functors and Proof of Theorem~\ref{TH:main}}
\label{sec:classification-of-n-ess}

As in Section~\ref{sec:lower-bound}, let $\vecsp$ denote the category of finite-dimensional complex
vector spaces.
In \S\ref{subsec:n-ess-classification}, we classify the $n$-essential Schur functors $S^g :\vecsp\to \vecsp$  
(Definition~\ref{DF:n-essential}). Then, in \S\ref{subsec:proof-of-main}, we use this and our previous results, notably Corollary~\ref{CR:lower-bound-for-n-essential}, to establish the lower-bound part of Theorem~\ref{TH:main}, thus completing its proof.

It is likely that with more work, our methods could classify
the $(n_1,\dots,n_r)$-essential Schur multifunctors
$S^g :\vecsp^r\to \vecsp$, but we do not attempt it here.

In what follows, we will only consider Schur functors associated to symmetric polynomials
in $n$ variables (rather than countably many), but this captures the general case 
by Remark~\ref{RM:Schur-func-sym-poly-in-fin-many-vars}.

\subsection{Classification of $n$-Essential Schur Functors}
\label{subsec:n-ess-classification}

	Let $g\in \Lambda(n)$ be Schur positive.
	Recall that  Proposition~\ref{PR:n-essen-crit-multi} says that $S^g$ is $n$-essential
	if $g(1^n)\geq g(1^{n-1})+n$. Basing on that,
	the next two lemmas classify all partitions $\mu$ of length $\leq n$
	for which $S^\mu$ is $n$-essential.

	\begin{lemma}\label{LM:dim-diff-Shcur-funcs}
		Let  $n\in\NN$ and let $\mu$ be a partition with $\ell(\mu)<n$. 
		Then $s_\mu(1^n)< s_\mu(1^{n-1})+n$ if and only
		if $\mu=(1^k)$ for $k\in\{0,1,2,n-1\}$.
	\end{lemma}
	
	\begin{proof}
		We omit the easy verification of the ``if'' statement and focus on the ``only if'' statement.
		Suppose henceforth that $s_\mu(1^n)< s_\mu(1^{n-1})+n$. We need
		to show that $\mu=(1^k)$ for $k\in\{0,1,2,n-1\}$.
		
		Suppose first that $\mu=(1^k)$ with $0\leq k<n$. If $k=0$, we are done, 
		so assume $k\geq 1$. In this case, 
		\begin{align*}
		s_\mu(1^n)-s_\mu(1^{n-1})={n\choose k}-{n-1\choose k}=\frac{k}{n-k} {n-1\choose k}
		\end{align*}
		If $2<k<n-2$ (and hence $n\geq 6$), we have
		\[
		\frac{k}{n-k} {n-1\choose k}\geq \frac{3}{n-3}{n-1\choose 2}=
		\frac{3(n-1)(n-2)}{2(n-3)}>n-1,
		\]
		so $s_\mu(1^n)-s_\mu(1^{n-1})\geq n$. In addition, if $k=n-2>2$, we get 
		\[
		\frac{k}{n-k} {n-1\choose k}=\frac{n-2}{2}\cdot(n-1)>n-1,
		\]
		so again $s_\mu(1^n)-s_\mu(1^{n-1})\geq n$. We conclude that we must have $k\leq 2$ or $k=n-1$,
		as required.
		
		Until the end of the proof, suppose that $\mu$ is not of the form $(1^k)$, i.e., its Young diagram has $2$ or more columns. We will show that in this case $s_\mu(1^n)-s_\mu(1^{n-1})\geq n$,
		and therefore this case cannot occur.
		
		Recall that $s_\mu(1^n)$ is the number of semistandard Young tableaux of shape $\mu$
		with labels from $\{1,\dots,n\}$, cf.\ \eqref{EQ:Schur-poly-dfn}. We call them semistandard $n$-labelings of $\mu$
		for short. Then $s_\mu(1^n)-s_\mu(1^{n-1})$ is the number of semistandard $n$-labelings of $\mu$
		in which the label $n$ occurs.
		Let $\nu=(1^k)$ be the left-most column of $\mu$ (so that $k=\ell(\mu)$).
		Then any semistandard $n$-labeling of $\nu$ can be extended to a  semistandard $n$-labeling of $\mu$
		in which the label $n$ occurs. (Indeed, if the second-to-left column of $\mu$
		has length $t$, fill it with the numbers $n-t+1, n-t+2,\dots,n$, and repeat this pattern on columns to the right.)
		Thus, $s_\mu(1^n)-s_\mu(1^{n-1})\geq s_\nu(1^n)$.
		However, $s_\nu(1^n)={n\choose k}\geq {n\choose 1}=n$, so 
		$s_\mu(1^n)-s_\mu(1^{n-1})\geq n$.
	\end{proof}

	\begin{lemma}\label{LM:n-essential-Smu}
		Let $n\in\NN$, and let $\mu$ be a partition with $\ell(\mu)\leq n$.
		Then $S^\mu$ is \emph{not} $n$-essential if and only if one of the following hold:
		\begin{enumerate}[(1)]
			\item $\mu=\emptyset$, equiv.\ $S^\mu=S^0$;
			\item $\mu=(1)$, equiv.\ $S^\mu=\id$, and $n>1$;
			\item $\mu=(1^2)$, equiv.\ $S^\mu=\extp^2$, and $n\geq 3$ is odd;
			\item $\mu=(1^{n-1})$, equiv.\ $S^\mu=\extp^{n-1}$, and $n\geq 4$.
		\end{enumerate}
	\end{lemma}
	
	\begin{proof}
		Suppose   that none of (1)--(4) hold. We need to show that $S^\mu$ is $n$-essential.
		If $\ell(\mu)<n$ and $\mu\neq (1^2)$, then this follows
		from Lemma~\ref{LM:dim-diff-Shcur-funcs} and Proposition~\ref{PR:n-essen-crit-multi}.
		If $\ell(\mu)=n$, then $S^\mu(\CC^n)\neq 0$
		while $S^\mu(U)=0$ for any proper subspace of $\CC^n$, hence $S^\mu$ is $n$-essential.
		It  remains to consider the case where $\mu=(1^2)$. Since (3) does not hold, 
		$n$ must be even.

		Set 
		$V=(\CC^n)^\vee$.
		It will be more convenient to work with $S^\mu(V)=\extp^2 V $,
		which is the space of alternating bilinear forms on $\CC^n$.
		We observed in Example~\ref{EX:ZSn}(ii) that $b\in \extp^2 V$
		is defined on an $r$-dimensional subspace of $V$
		if and only if it is represented by a skew-symmetric matrix of rank $\leq r$.
		Since $n$ is even, there  are nonsingular alternating bilinear forms
		on $\CC^n$ (e.g., let $m=n/2$ and take  $b(x,y)=\sum_{i=1}^{m}(x_iy_{i+m}-x_{i+m}y_i)$),
		and therefore $\extp^2$ is $n$-essential.
		
\smallskip
		
		Next, suppose that one of (1)--(4) holds. We need to show that $S^\mu$
		is not $n$-essential. This is straightforward in cases (1) and (2).
		
		Suppose we are in case (3), i.e., $S^\mu=\extp^2$ and $n$ is odd.
		As before, it will be convenient to work with $V=(\CC^n)^\vee$,
		and think of  $ \extp^2 V$ as the space of alternating bilinear forms on $\CC^n$.
		It is well-known that every 
		alternating bilinear form on the odd-dimensional vector space
		$\CC^n$ 		
		has a nontrivial radical. By Example~\ref{EX:ZSn}(ii), such forms
		are defined on a proper subspace of $V$, meaning that $\extp^2$ is not $n$-essential.

		Finally, suppose we are in case (4), i.e., $S^\mu=\extp^{n-1}$.
		Set $U=\CC^n$, and
		let $\phi\in \extp^{n-1}  U $. We need to show
		that $\phi\in \extp^{n-1}U'$ for some $(n-1)$-dimensional subspace $U'\subseteq U$.
		Choose an isomorphism $\alpha:\extp^n U\to \CC$
		and consider the perfect bilinear pairing $(\omega,v)\mapsto \alpha(\omega \wedge v):\extp^{n-1} U\times U\to  \CC$. 
		Let $f\in U^\vee$ be defined by 	  $f(x)=\alpha(\phi \wedge x) $,
		let   $u_1,\dots,u_{n-1}$ be linearly independent vectors in $\ker f$,
		and let $U'$ be their span. 
		Put $\omega =u_1\wedge \dots \wedge u_{n-1}$, and define
		$g\in U^\vee$ by
		$g(x)=\alpha(\omega \wedge x)$. Then $\ker g= U'\subseteq \ker f$, and hence
		$f\in \CC g$. 
		This means that $\phi\in \CC\omega \subseteq \extp^{n-1}U'$, as required.
	\end{proof}
	
	We pass from   indecomposable Schur functors $S^\mu$
	to general Schur functors  using the following straightforward lemma.
	
	\begin{lemma}\label{LM:n-essential-direct-sum}
		Let $F,G:\vecsp\to \vecsp$ be   functors.
		\begin{enumerate}[(i)]
			\item If $F$ is $n$-essential, then so is $F\oplus G$.
			\item $F$ is $n$-essential if and only if $F\oplus S^0$ is $n$-essential.
		\end{enumerate}
	\end{lemma}

	We   now have all we need to classify the $n$-essential Schur functors.

	\begin{thm}\label{TH:n-essential-classification}
		Let $g\in\Lambda(n)$ be Schur positive. 
		Then $S^g$ is \emph{not} $n$-essential if and only if one
		of the following holds:
		\begin{enumerate}
			\item $g=ke_1(x_1,\dots,x_n)+r$ (equiv.\ $S^g= \id^{\oplus k}\oplus (S^0)^{\oplus r}$)
			for $k\in\{0,1,\dots,n-1\}$ and $r\in \ZZ_{\geq 0}$ not both $0$;
			\item $g=e_2(x_1,\dots,x_n)+r$ (equiv.\ $S^g=\extp^2\oplus (S^0)^{\oplus r}$)
			for $r\in\ZZ_{\geq 0}$ and $n\geq 3$ is odd;
			\item $g=e_{n-1}(x_1,\dots,x_{n})+r$ (equiv.\ $S^g=\extp^{n-1}\oplus (S^0)^{\oplus r}$)
			for $r\in\ZZ_{\geq 0}$, and $n\geq 4$.
		\end{enumerate}
	\end{thm}
	
	\begin{proof}
		That $g$ is not $n$-essential if one of (1)--(3) holds follows
		from Lemma~\ref{LM:n-essential-direct-sum}(ii), Lemma~\ref{LM:n-essential-Smu},
		and Example~\ref{EX:essential-functors}(i).

		Suppose henceforth that $S^g$ is not $n$-essential. We need to prove that one of (1)--(3)
		holds.
	
		Write $g=\sum_{i=1}^r s_{\mu_i}(x_1,\dots,x_n)$, where $\mu_1,\dots,\mu_r$
		are partitions of length $\leq n$.
		By Lemma~\ref{LM:n-essential-direct-sum}(i),  all the $S^{\mu_i}$
		are not $n$-essential. By Lemma~\ref{LM:n-essential-Smu}, this means
		that all the $\mu_i$ are of the form $(1^k)$ for $k\in \{0,1,2,n-1\}\cap [0, n-1]$,
		and $\mu_i=(1,1)$ is possible only for odd $n\geq 3$.
		Consequently, 
		\[\textstyle S^g\cong (S^0)^{\oplus r}\oplus \id^{\oplus k}\oplus (\extp^2)^{\oplus a}
		\oplus (\extp^{n-1})^{\oplus b}\]
		for $r,k,a,b\in \ZZ_{\geq 0}$ not all $0$, and such that $a=0$ unless $n\geq 3$ and is
		odd, 
		and $b=0$ unless $n\geq 4$.
		
		Let $F$ be one of the Schur functors $\id\oplus \extp^2$,
		$\id\oplus \extp^{n-1}  $,
		$\extp^2\oplus \extp^2$,
		$\extp^2\oplus \extp^{n-1}$,
		$\extp^{n-1}\oplus \extp^{n-1}$
		and suppose $n\geq 3$.
		It is straightforward to check that $\dim F(\CC^n)\geq \dim F(\CC^{n-1})+n$,
		so these functors are all $n$-essential by Proposition~\ref{PR:n-essen-crit-multi}.
		Since $S^g$ is not $n$-essential, 
		none of these functors can be summands of $S^g$ (Lemma~\ref{LM:n-essential-direct-sum}(i)).
		Thus, $S^g$ must have one of the following forms:
		$\id^{\oplus k}\oplus (S^0)^{\oplus r}$, 
		$\extp^2\oplus (S^0)^{\oplus r}$ ($n\geq 3$ is odd),
		$\extp^{n-1}\oplus (S^0)^{\oplus r}$ ($n\geq 4$). In the last two cases, 
		(2) or (3) hold. In the first case, we must have  $k<n$, because
		otherwise, the $n$-essential functor $\id^{\oplus n}$ is a summand of $S^g$,
		so (1) holds.
	\end{proof}
	
	Combining Theorem~\ref{TH:n-essential-classification} with Corollary~\ref{CR:lower-bound-for-n-essential} allows us to complete the proof of  
	Theorem~\ref{TH:main}.

\subsection{Proof of Theorem~\ref{TH:main} }
\label{subsec:proof-of-main}

	The theorem is contained in the next two more detailed propositions.
	Throughout, assume $S:\VB_n\to \VB_N$ is a \emph{polynomial} functor
	and $t\in \Z_{\geq 0}$.
	We shall frequently reference the following exceptional
	cases:
	\begin{enumerate}[(1)]
		\item $S\cong \id^{\oplus k}\oplus (S^0)^{\oplus r}$ for $k\in\{0,1,\dots,n-1\}$ and $r\in \ZZ_{\geq 0}$;
		\item $S\cong \extp^2\oplus (S^0)^{\oplus r}$ for odd $n\geq 3$ and $r\in\ZZ_{\geq 0}$;
		\item $S\cong \extp^{n-1}\oplus (S^0)^{\oplus r}$ for $n\geq 4$ and $r\in\ZZ_{\geq 0}$.
	\end{enumerate}
	
	\begin{prop}
		Let $V $ be an $(n+t)$-generated rank-$n$ vector bundle over a scheme $X$ over a field $K$.
		If $X$ is not affine, suppose that $K$ is infinite,
		and if $S$ is as in case (2), suppose that $|K|\geq \lfloor \frac{t+n}{2}\rfloor -1$.
		Then the inequality \eqref{EQ:main-upper-bound} holds with $V$ in place of $P$.
	\end{prop}
	
	\begin{proof}
		If $S$ is as in case (1), then the statement is the naive
		upper bound $\gen(V^k \oplus \calO_X^r)\leq k(n+t)+r=N+kt$.
		If $S$ is as in case  (2), then 
		$\gen (SV)=\gen(\extp^2 V\oplus \calO_X^r)\leq \gen(\extp^2 V)+r$,
		and by
		Theorem~\ref{thm:UB_EXT_2}(i), the latter is upper-bounded by 
		${n\choose 2}+(n-1)t+r=N+(n-1)t$. 
		Case (3) follows similarly, by using Theorem~\ref{thm:UB_EXT_n}(ii).
	When $S$ is not as in cases (1), (2), (3), the upper bound
	\eqref{EQ:main-upper-bound} on $\gen (SV)$ is the Basic Bound,
	established in Theorem~\ref{TH:basic_bound}.
	\end{proof}

	\begin{prop}
		Let $P/R$ be the generic $(n+t)$-generated rank-$n$ projective module
		over a field $K$ (see \S\ref{subsec:generic_bun}). 
		Then the \emph{opposite} inequality to \eqref{EQ:main-upper-bound} holds for $P/R$.
	\end{prop}

	We recall that $R$ is smooth over $K$ by Proposition~\ref{PR:rel_between_Pnm_Vnm}.	
	
	\begin{proof}
	Let $g=g_S\in \Lambda(n)$
	be the   symmetric polynomial of $S$. 	
	Suppose first that we are not in cases (1)--(3). Then, by Proposition~\ref{PR:poly-char-dir-sum-and-ext-power}, $g$ is not one of the polynomials listed in items (1)--(3) of Theorem~\ref{TH:n-essential-classification}, and as a result $S^g$ is $n$-essential.
	Now, by Corollary~\ref{CR:lower-bound-for-n-essential},
	$\gen SP\geq N+nt$, which is exactly what we need to show.
	Moreover, in this case, Theorem~\ref{TH:lower-bound-for-n-essential} tells
	us that:
	\begin{equation}\label{EQ:tn-in-support}
	\text{$g $   not as in Theorem~\ref{TH:n-essential-classification}(1)--(3)}
	~
	\implies
	~
	\text{$
	(t^n)\in \supp h_{nt}\{g\}$
	for all $t\geq 0$}.
	\end{equation}

	It remains to treat   cases (1)--(3).
	By Corollary~\ref{CR:pleth-supp-lower-bound}, in order to show
	that $\gen SP\geq N+m$, it is enough to show that $\supp h_m \{g\}$
	contains some $\lambda\subseteq (t^n)$. We will establish this  for appropriate
	values of $m$  using Proposition~\ref{PR:plethysm-zero-sub} and \eqref{EQ:tn-in-support}.
	
	Suppose (1) holds. 
	If $k=0$, then clearly $\gen S(P)=\gen_R (R^r)= r=N$,
	so 
	assume henceforth that $k>0$.
	We have $g=k(x_1+\dots+x_n)+r$ with $n>k$,
	and
	it follows from the definition of logarithmic plethysm that $h_m\{g\}=h_m\{k (x_1+\dots+x_n)\}$.
	Furthermore,
	repeated application of Proposition~\ref{PR:plethysm-zero-sub} implies
	that
	\begin{align*}
	\supp h_{kt}\{k (x_1+\dots+x_n) \} &\supseteq  \supp h_{kt}\{k (x_1+\dots+x_{n-1}) \}
	\\
	\supseteq \dots & \supseteq \supp h_{kt} \{k(x_1+\dots+x_k)\}.
	\end{align*}
	The final set includes $(t^k)$ by \eqref{EQ:tn-in-support} (applied with $n=k$),
	so $\gen SP\geq N+tk$ (Corollary~\ref{CR:pleth-supp-lower-bound}), as required.
	
	Suppose (2) holds. Then $g=e_2(x_1,\dots,x_n)+r$ and $n\geq 3$ is odd.
	As in case (1), we find that
	\[
	\supp h_{m}\{g\}=\supp h_m\{e_2(x_1,\dots,x_n)\}\supseteq \supp h_m\{e_2(x_1,\dots,x_{n-1})\}.
	\]
	Taking $m=t(n-1)$, the right hand side includes $(t^{n-1})$ by \eqref{EQ:tn-in-support}
	(applied with $n-1$ in place of $n$)
	and we get $\gen SP\geq N+(n-1)t$, as required.
	
	Finally, case (3) is handled in the same manner, with $e_{n-1}$ instead of $e_2$.
\end{proof}

\section{Schur Expansions of Some Logarithmic Plethysms}
\label{sec:Schur-expansions}

In this section, we compute the Schur expansion of $h_m\{g\}$
for some symmetric polynomials $g\in \Lambda(n)$.
By Corollary~\ref{CR:pleth-supp-lower-bound}, our computations  give alternative proofs
to some special cases of the equality statement in Theorem~\ref{TH:main}.
Moreover, by Theorem~\ref{TH:lower-bound-for-n-essential}, they provide a formula for the degree of the projective variety
$Z(S^g,n,m)$ defined in Section~\ref{sec:lower-bound}.
In particular, we recover  the well-known formulas for the degrees of
ordinary  and skew-symmetric determinantal
varieties, as well as the formula for the degree of the Pl\"ucker embedding.

The $g$-s that we treat are $k\cdot e_1(x_1,\dots,x_n)$,
$e_n(x_1,\dots,x_n)$, $e_{n-1}(x_1,\dots,x_n)$ and $e_2(x_1,\dots,x_n)$.
The first two cases are consequences of elementary manipulations of symmetric functions, 
the third follows from a  
result of Libman and Orelowitz \cite[Thm.~3.6]{Libman2024_comb_reps_Chern_plethysm},
and the last one is somewhat involved. Interestingly,
it turns out that the support of 
$h_m\{e_2(x_1,\dots,x_n)\}$ for odd $n$ and
$h_m\{e_{n-1}(x_1,\dots,x_n)\}$ for general $n$
contains no partitions of length exactly $n$.

\medskip

Let $\lambda$ be a partition.
By \eqref{EQ:Schur-poly-dfn}, $s_\lambda(1^k)$ is  the number of semistandard Young tableaux
of shape $\lambda$ with labels from $\{1,\dots,k\}$. By the Hook Content Formula
\cite[Cor.~7.21.4]{Stanley2024_enumerative_comb_vol2}, this number is
\[
s_\lambda(1^k)=\prod_{(i,j)\in \lambda}\frac{k-i+j}{h_\lambda(i,j)},
\]
where $h_\lambda(i,j)$ is the hook-length of $(i,j)$ in the Young diagram of $\lambda$. In the special
case $\lambda=(t^n)$ and $k\geq n$, this simplifies
to
\begin{equation}\label{EQ:simplified-hook-content}
s_{(t^n)}(1^k) = 
\prod_{i=1}^{n} {n+t-i \choose t}^{-1} {k+t-i \choose t}. 
\end{equation}

\begin{prop}\label{prop:direct_sum_coeff}
    For all integers  \(m\geq 0\), $n\geq 1$, $k\geq 1$,
    \[
        h_m\{ke_1(x_1,\dots,x_n)\}
        =
        \sum_{\lambda\vdash m}
        s_\lambda(x_1,\dots,x_n)s_\lambda(1^k).
    \]
    In particular, if \(r=\min\{n,k\}\), then 
	\((t^r)\in \supp h_{rt}\{ke_1(x_1,\dots,x_n)\}\).
\end{prop}

\begin{proof}
    By definition,
    \[
        h_m\{ke_1\}
        =
        h_m(\underbrace{x_1,\dots,x_1}_{k},
        \underbrace{x_2,\dots,x_2}_{k},
        \dots,
        \underbrace{x_n,\dots,x_n}_{k}).
    \]
    Hence,
    \[
        \sum_{m\geq 0} h_m\{ke_1\}z^m
        =
        \prod_{i=1}^n\prod_{j=1}^k \frac{1}{1-x_iz}.
    \]
    By the Cauchy identity \cite[Thm.~7.12.1]{Stanley2024_enumerative_comb_vol2},
    \[
        \prod_{i=1}^n\prod_{j=1}^k \frac{1}{1-x_iy_j}
        =
        \sum_{\lambda}s_\lambda(x_1,\dots,x_n)s_\lambda(y_1,\dots,y_k).
    \]
    Setting \(y_1=\cdots=y_k=z\), and taking the coefficient of $z^m$, gives
    \[
        h_m\{ke_1\}
        =
        \sum_{\lambda\vdash m}
        s_\lambda(x_1,\dots,x_n)s_\lambda(1^k).
    \]
    Taking \(m=rt\) and \(\lambda=(t^r)\), we have $\ell(t^r)\leq n$
    and \(s_{(t^r)}(1^k)>0\), since \(r\leq k\). Thus, 
	\((t^r)\in \supp h_{rt}\{ke_1(x_1,\dots,x_n)\}\).    
\end{proof}

\begin{remark}
	Let  $P/R$ be the generic rank-$n$, $(n+t)$-generated projective module over a field $K$ (\S\ref{subsec:generic_bun}). Proposition~\ref{prop:direct_sum_coeff} and Corollary~\ref{CR:pleth-supp-lower-bound} give an alternative proof of the fact that $ \gen(P^{\oplus k} )\ge kn + \min\{n,k\}t$,
	contained in Theorem~\ref{TH:main}. 
\end{remark}

\begin{remark}\label{RM:deg-of-mk-det-var}
	Let $k,m\geq n$ be positive integers.
	Recall from Example~\ref{EX:ZSn}(i)
	that $Z(\id^{\oplus k},n,m)\subseteq \BP(\CC^{mk})$
	can be identified with the 
	complex projective variety $X_{\leq n}(k,m)$ of $k\times m$ matrices of rank $\leq n$.
	Since $k\geq n$, the functor $\id^{\oplus k}:\vecsp\to \vecsp$
	is $n$-essential.
	Thus, by 
	Proposition~\ref{prop:direct_sum_coeff}
	and Theorem~\ref{TH:lower-bound-for-n-essential},
	the degree of $X_{\leq n}(k,m)$ is
	\[
	s_{((m-n)^n)}(1^k)=
	\prod_{i=1}^{n} {m-i \choose m-n}^{-1} {m+k-n-i \choose m-n}.	
	\]
	This formula is well-known, e.g., see 
	\cite[Prop.~12(a)]{Harris1984_sym_skeysym_det_var}. Our algebraic proof is different, though.
\end{remark}

The next theorem gives the Schur expansions of 
$h_m\{e_i(x_1,\dots,x_n)\}$ for $i=n$ and $i=n-1$,
of which the latter is due to Libman and Orelowitz \cite[Thm.~3.6]{Libman2024_comb_reps_Chern_plethysm}.
For a partition $\lambda$, let $f^\lambda$ denote the number of standard Young tableaux of shape $\lambda$.
By the Hook Length Formula \cite[Cor.~7.21.6]{Stanley2024_enumerative_comb_vol2}, 
\[
f^\lambda=\frac{|\lambda|!}{\prod_{(i,j)\in\lambda}h_\lambda(i,j)}. 
\]

\begin{thm}\label{thm:h_e1k_Schur_expansion}
	For every  $m,n\in\NN$ we have 
	\begin{enumerate}[(i)]
		\item $h_m\{e_n(x_1,\dots,x_n)\}=\sum_{\lambda\vdash m}f^\lambda s_\lambda(x_1,\dots,x_n)$, and
		\item $h_m\{e_{n-1}(x_1,\dots,x_n)\}=\sum_{\lambda\vdash m,\, \ell(\lambda)<n} f^{\lambda+(1^{n-1})}s_\lambda(x_1,\dots,x_n)$.
	\end{enumerate}
\end{thm}

\begin{proof}
	(i) By definition, $h_m\{e_n(x_1,\dots,x_n)\}=h_m(x_1+\dots+x_n)=(x_1+\dots+x_n)^m=e_1^m(x_1,\dots,x_n)$.
	The claim follows from the well-known fact
	that $e_1^m=\sum_{\lambda\vdash m}f^\lambda s_\lambda$, which can be seen by repeatedly applying Pieri's formula.
	
	(ii) We have   $h_m\{e_{n-1}(x_1,\dots,x_n)\}=h_m((-x_j+\sum_{i=1}^n x_i)_{j=1,\dots,n})$. The result is now \cite[Thm.~3.6]{Libman2024_comb_reps_Chern_plethysm}.
\end{proof}

\begin{remark}\label{RM:LB_EXT_n}
	Theorem~\ref{thm:h_e1k_Schur_expansion} implies
	that $(t^n)\in \supp h_{nt}\{e_n(x_1,\dots,x_n)\}$
	and $(t^{n-1})\in \supp h_{(n-1)t}\{e_{n-1}(x_1,\dots,x_n)\}$.
	Together with  Corollary~\ref{CR:pleth-supp-lower-bound},
	this shows that the generic $(n+t)$-generated rank-$n$ projective module $P/R$
	over a field $K$ satisfies $\gen(\extp^n P)\geq 1+nt$ and $\gen(\extp^{n-1} P)\geq n+(n-1)t$.
	This is an alternative proof to   special cases of Theorem~\ref{TH:main}.
\end{remark}

\begin{remark}\label{RM:deg-Z-Extn}
	Let $m\geq n\geq 2$ be integers.
	By Example~\ref{EX:ZSn}(iv), the complex variety
	$Z(\extp^n, n,m) $
	is the image $X$ of the Pl\"ucker embedding $\Gr(n,m)_{\CC}\to \BP(\extp^n \CC^m)$.
	Since $ \extp^n$ is $n$-essential,   Theorem~\ref{TH:lower-bound-for-n-essential}
	and Theorem~\ref{thm:h_e1k_Schur_expansion}(i) imply that
	the degree of   $X$ is $ f^{((m-n)^n)}$.
	This formula is very well-known,
	e.g., see \cite[Prop.~5.12]{Michalek2021_inv_nonlinear_alg}, and goes back to Schubert, who discovered it in the late 19th century.
\end{remark}

The remainder of this section is dedicated to describing the Schur expansion
of $h_{m}\{e_2(x_1,\dots,x_n)\}$. As usual, given a power-series $f$ in
$x_1,\dots,x_n$, we shall write $[x_1^{a_1}\cdots x_n^{a_n}]f$
for the coefficient of the monomial $x_1^{a_1}\cdots x_n^{a_n}$ in $f$.

\begin{thm}\label{prop:CoefficientPfaffian}
    Let $n\in\NN$, $m\in\ZZ_{\geq 0}$. For a partition  $\lambda $ and $i,j\in\{1,\dots,n\}$,
	denote 
	\[A_{i,j}  = \binom{\lambda_i+\lambda_j+2n-i-j-1}{\lambda_i+n-i-1}-\binom{\lambda_i+\lambda_j+2n-i-j-1}{\lambda_j+n-j-1}\]
	(with the convention that $\lambda_i=0$ if $i>\ell(\lambda)$),
	and let $P_\lambda(n)$ be the Pfaffian  of the skew-symmetric matrix $(A_{i,j})_{1\le i,j\le n}$.
	Then:
	\begin{enumerate}[(i)]
		\item For $n$ even,  
		$h_{m}\{e_2(x_1,\dots,x_n)\}=\sum_{\lambda \partof m, \ell(\lambda)\leq n}P_\lambda(n)s_\lambda(x_1,\dots,x_n) $. 
		\item For $n$ odd,   
		$h_{m}\{e_2(x_1,\dots,x_n)\}=\sum_{\lambda \partof m, \ell(\lambda)\leq n-1}P_{\lambda+(1^{n-1})}(n-1)s_\lambda(x_1,\dots,x_n)$. 	
	\end{enumerate}
\end{thm}

\begin{proof}
	Set $c_\lambda(n)= [s_\lambda]h_{m}\{e_2(x_1,\dots,x_n)\}$,
	and
    let $\Delta = \prod_{1\le i<j\le n}(x_i-x_j)$. By \cite[Theorem 7.15.1]{Stanley2024_enumerative_comb_vol2}, we have $s_\lambda(x_1,\dots,x_n)\cdot \Delta = \det\left(\left[x_j^{\lambda_i+n-i}\right]_{1\le i,j\le n}\right)$. Thus, for a fixed partition $\lambda$ of length $\leq n$, the only partition $\mu$  with $\ell(\mu)\leq n$
    for which the polynomial $s_\mu(x_1,\dots,x_n)\cdot  \Delta$ contains the monomial $x_1^{\lambda_1+n-1}\dots x_n^{\lambda_n}$ is $\lambda$. 
Using this and the expansion $\sum_{\ell\geq 0}h_\ell(y_1,\dots,y_r)=\prod_{i=1}^r \frac{1}{1-y_i}$,
we get
\begin{align*}
c_\lambda(n) \,=\,&\left[x_1^{\lambda_1+n-1}\cdots x_n^{\lambda_n}\right]\left(\Delta\cdot h_m(\{x_i+x_j\}_{1\le i< j \le n})\right)\\
=\,&\left[x_1^{\lambda_1+n-1}\cdots x_n^{\lambda_n}\right]\left(\sum_{\ell=0}^\infty\Delta\cdot h_\ell(\{x_i+x_j\}_{1\le i< j \le n})\right)\\
=\,&\left[x_1^{\lambda_1+n-1}\cdots x_n^{\lambda_n}\right]\left(\Delta\cdot \prod_{1\le i<j\le n}\frac{1}{1-(x_i+x_j)}\right).
\end{align*}
Letting $y_i = x_i-\frac{1}{2}$, this becomes
\begin{equation}\label{EQ:c-lambda-is-Ay}
c_\lambda(n) \,=\,\left[x_1^{\lambda_1+n-1}\cdots x_n^{\lambda_n}\right]\left((-1)^{\binom{n}{2}}\cdot \prod_{1\le i<j\le n}\frac{y_i-y_j}{y_i+y_j}\right).
\end{equation}
Denote $A(y_1,\dots,y_n) = \prod_{1\le i<j\le n}\frac{y_i-y_j}{y_i+y_j}$.

We now prove (i). Suppose $n$ is even. By an identity of Schur \cite[p.\ 227]{Schur1911}, we have  
\[
A(y_1,\dots,y_n) = \text{Pf}\left(\left[\frac{y_i-y_j}{y_i+y_j}\right]_{1\le i,j\le n}\right).
\]
Hence, setting $\ell=\frac{n}{2}$, 
\begin{align*}
c_\lambda(n)\,=\,&\left[x_1^{\lambda_1+n-1}\dots x_n^{\lambda_n}\right]\left((-1)^{\binom{n}{2}}\Pf\left(\left[\frac{y_i-y_j}{y_i+y_j}\right]_{1\le i,j\le 2\ell}\right)\right)\\
=\,&\left[x_1^{\lambda_1+n-1}\dots x_n^{\lambda_n}\right]\left((-1)^{\binom{n}{2}}\frac{1}{2^\ell \ell!}\sum_{\sigma\in S_{2\ell}}\sgn(\sigma)\prod_{i=1}^\ell\frac{y_{\sigma(2i-1)}-y_{\sigma(2i)}}{y_{\sigma(2i-1)}+y_{\sigma(2i)}}\right)\\
=\,&\frac{1}{2^\ell \ell!}\sum_{\sigma\in S_{2\ell}}\sgn(\sigma)\left[x_1^{\lambda_1+n-1}\dots x_n^{\lambda_n}\right]\left(\prod_{i=1}^\ell\frac{x_{\sigma(2i-1)}-x_{\sigma(2i)}}{1-(x_{\sigma(2i-1)}+x_{\sigma(2i)})}\right)\\
=\,&\frac{1}{2^\ell \ell!}\sum_{\sigma\in S_{2\ell}}\sgn(\sigma)\prod_{i=1}^\ell\left[x_{\sigma(2i-1)}^{\lambda_{\sigma(2i-1)}+n-\sigma(2i-1)}x_{\sigma(2i)}^{\lambda_{\sigma(2i)}+n-\sigma(2i)}\right]\left(\frac{x_{\sigma(2i-1)}-x_{\sigma(2i)}}{1-(x_{\sigma(2i-1)}+x_{\sigma(2i)})}\right)\\
\overset{\star}{=}\,&\frac{1}{2^\ell \ell!}\sum_{\sigma\in S_{2\ell}}\sgn(\sigma)\prod_{i=1}^\ell A_{\sigma(2i-1),\sigma(2i)}\\
=\,&\Pf\left(\left[A_{i,j}\right]_{1\le i,j\le n}\right)=P_\lambda(n).
\end{align*}
Here, the equality marked with $\star$ follows from the fact that for all $i\neq j$
and  $a,b\in \ZZ_{\geq 0}$, 
\begin{align*}
    \left[x_{i}^{a}x_{j}^{b}\right]\left(\frac{x_{i}-x_{j}}{1-(x_{i}+x_{j})}\right)
    & = \left[x_{i}^{a}x_{j}^{b}\right]\left((x_i-x_j)\sum_{r=0}^\infty(x_i+x_j)^r\right)\\
    & = \left[x_{i}^{a}x_{j}^{b}\right]\left(x_i(x_i+x_j)^{a+b-1}\right) 
    -\left[x_{i}^{a}x_{j}^{b}\right]\left(x_j(x_i+x_j)^{a+b-1}\right)\\
    & = \binom{a+b-1}{a-1}-\binom{a+b-1}{b-1}
    .
\end{align*}
This proves (i).

We turn to prove (ii). Suppose that $n$ is odd. By another identity of Schur \cite[Eqn.\ 88]{Schur1911}, we have
\[A(y_1,\dots,y_n) = A(y_2,\dots,y_n)-A(y_1,y_3,\dots,y_n)+\dots+A(y_1,\dots,y_{n-1})\]
so
\begin{multline*}
    \left[x_1^{\lambda_1+n-1}\cdots x_n^{\lambda_n}\right]A(y_1,\dots,y_n) = \left[x_1^{\lambda_1+n-1}\cdots x_n^{\lambda_n}\right]A(y_2,\cdots,y_n)\\
    -\left[x_1^{\lambda_1+n-1}\cdots x_n^{\lambda_n}\right]A(y_1,y_3,\dots,y_n)+\dots+\left[x_1^{\lambda_1+n-1}\cdots x_n^{\lambda_n}\right]A(y_1,\dots,y_{n-1})
\end{multline*}
Note that none of the summands on the right-hand side 
involves all of the variables $x_1,\dots,x_n$ simultaneously. Thus, when $\lambda_n>0$ we have   $c_\lambda(n)=0$. 
Suppose henceforth that $\lambda_n=0$.
Since the only summand  
featuring all of the variables $x_1,\dots,x_{n-1}$ 
is the last one,  
\[\left[x_1^{\lambda_1+n-1}\cdots x_n^{\lambda_n}\right]A(y_1,\dots,y_n) =\left[x_1^{(\lambda_1+1)+n-2}\cdots x_{n-1}^{(\lambda_{n-1}+1)}\right]A(y_1,\dots,y_{n-1}).\]
Plugging this into \eqref{EQ:c-lambda-is-Ay}, and using \eqref{EQ:c-lambda-is-Ay} with $n-1$ in place
of $n$, 
we obtain
\begin{align*}
    c_\lambda(n) & = (-1)^{\binom{n}{2}}\left[x_1^{\lambda_1+n-1}\cdots x_n^{\lambda_n}\right]A(y_1,\dots,y_n)\\
    & = (-1)^{\binom{n}{2}}\left[x_1^{(\lambda_1+1)+n-2}\cdots x_{n-1}^{(\lambda_{n-1}+1)}\right]A(y_1,\dots,y_{n-1})\\
    & =(-1)^{\binom{n}{2}}(-1)^{-\binom{n-1}{2}}c_{\lambda+(1^{n-1})}(n-1)=c_{\lambda+(1^{n-1})}(n-1).
\end{align*}
By (i), $c_{\lambda+(1^{n-1})}(n-1)=P_{\lambda+(1^{n-1})}(n-1)$, so we proved (ii).
\end{proof}

\begin{remark}
	For a vector bundle $V/X$,
	Lascoux \cite{Lascoux1978_Chern_classes_ten_prod} expressed
	the Chern classes of $\extp^2V$ in terms of Schur classes of $V$.
	His result is equivalent to describing the Schur expansion of
	$e_m\{e_2(x_1,\dots,x_n)\}$; as in our case, the coefficients
	are determinants of matrices with entries involving binomial coefficients.
\end{remark}

\begin{remark}\label{RM:LB-Extp2}
	Suppose that $n$ is even, $t\geq 0$, and write $m=n+t$.
	In the special case $\lambda=(t^n)$,
	Theorem~\ref{prop:CoefficientPfaffian}(i) gives
	\begin{equation}\label{EQ:crit-coef-ext2}
	[s_{(t^n)}]h_{nt}\{e_2(x_1,\dots,x_n)\}=
	\Pf{\textstyle{\left({2m-i-j-1\choose m-i-1}-{2m-i-j-1\choose m-j-1}\right)_{1\leq i,j\leq n}}}.
	\end{equation}
	By   Lemma~\ref{lem:PfaffianPascalTriangle} below, the right hand side simplifies
	further to 
	\begin{align*}
	\det {\textstyle{\left({2m-2(i+j) \choose m-(i+j) }-{2m-2(i+j)\choose m-(i+j)-1}\right)_{1\leq i,j\leq \frac{n}{2}}}}
	&=
	\det (C_{m-(i+j)})_{1\leq i,j\leq \frac{n}{2}}
	\\	
	&=
	\det (C_{t+i+j})_{0\leq i,j<\frac{n}{2}},
	\end{align*}
	where $C_r=\frac{1}{r+1}{2r \choose r}$ is the $r$-th Catalan number.
	By a formula of de Sainte-Catherine and Viennot
	\cite{DeSainte1986_Young_tab_certain_height}, the last determinant
	evaluates to 
	\begin{equation}\label{EQ:final-crit-coef-ext2}
	\prod_{1\leq i\leq j<t}\frac{i+j+n}{i+j}
	\end{equation}
	(with the convention that the product of $0$ terms is $1$).
	As a result, 
	the right hand side 
	of \eqref{EQ:crit-coef-ext2} is positive,
	which by
	Corollary~\ref{CR:pleth-supp-lower-bound} implies that $\gen\extp^2 P\geq {n \choose 2}+nt$
	when $P/R$ is the generic $(n+t)$-generated rank-$n$ projective module over a field $K$.
	This gives another proof to a special case of Theorem~\ref{TH:main}.

	On the other hand, since $\extp^2$ is $n$-essential (Theorem~\ref{TH:n-essential-classification}),
	Theorem~\ref{TH:lower-bound-for-n-essential} says that the left
	hand side of \eqref{EQ:crit-coef-ext2} 
	is the degree of $Z(\extp^2,n,m)$ in $\BP(\extp^2\CC^m)$.
	By   Example~\ref{EX:ZSn}(ii), this is also the degree  of $X^-_{\leq n}(m)$, the complex projective  
	variety of skew-symmetric $m\times m$ matrices of rank $\leq n$.
	The degree of the latter was computed by Harris and Tu \cite[Prop.~12]{Harris1984_sym_skeysym_det_var} (and implicitly in \cite{Jozefiak1982_determinantal_varieties_sym_skey_sym})
	and shown to be
	\[
	2^{1-t}\prod_{i=0}^{t-2}{m+i \choose t-1-i} {2i + 1 \choose i}^{-1}.
	\] 
	That this expression agrees with \eqref{EQ:final-crit-coef-ext2} can be checked
	by induction on $t$. Consequently, our arguments give another proof for the computation
	of $\deg X^-_{\leq n}(m)$.
	
	We remark that \cite[Prop.~12]{Harris1984_sym_skeysym_det_var} and \cite{Jozefiak1982_determinantal_varieties_sym_skey_sym} also compute the degree
	of the complex projective variety of symmetric $m\times m$ matrices of rank $\leq n$.
\end{remark}

\begin{lemma}\label{lem:PfaffianPascalTriangle}
    Let $A$ be a $2m\,\times\, 2m$ matrix over a field $K$ such that $A_{i,i}=0$ for all $1\le i\le 2m$ and $A_{i,j}=A_{i+1,j}+A_{i,j+1}$ for all $1\leq i,j<2m$; in particular, $A$ is skew-symmetric. Then the Pfaffian of $A$ equals the determinant of the matrix $\left(A_{i+j-1,i+j}\right)_{1\le i,j\le m}$.
\end{lemma}

\begin{proof}
	Let $K[x]_{\leq n}$ denote the $K$-vector space of polynomials of degree $n$ or less.
	For every $i,j\in \NN$, define $u_{i,j}=x^{i-1}(1-x)^{j-1}\in K[x]$.
	Observe that the $u_{i,j}$ satisfy the same relation as the $A_{i,j}$,
	namely, $u_{i,j}=u_{i+1,j}+u_{i,j+1}$.
	We denote by $\sigma$ the $K$-linear involution of $K[x]$	
	given by $\sigma(f)=f(1-x)$. Then $\sigma(u_{i,j})=u_{j,i}$.
	
	We first claim that there is a $K$-linear map $L:K[x]_{\leq 4m-2}\to K$
	satisfying $L (u_{i,j})=A_{i,j}$ for all $i,j\in \{1,\dots,2m\}$.
	Indeed, let $L$ be the linear transformation mapping the $K$-basis
	$u_{1,1},\dots,u_{2m,1},u_{2m,2},\dots,u_{2m,2m}$ to
	$A_{1,1},\dots,A_{2m,1}$, $A_{2m,2},\dots,A_{2m,2m}$ (respectively).
	The relations $u_{i,j}=u_{i+1,j}+u_{i,j+1}$ and
	$A_{i,j}=A_{i+1,j}+A_{i,j+1}$ then imply inductively
	that $L(u_{i,j})=A_{i,j}$ for all $i,j$.
	
	Put $U=K[x]_{\leq 2m-1}$. We define a bilinear pairing $b:U\times U\to K$
	by $b(f,g)=L(f\cdot \sigma(g))$. 
	Consider the ordered basis  $E=(1,x,\dots,x^{2m-1})$ of $U$.
	Then  the  presentation matrix of $b$ w.r.t.\ $E$, denoted $[b]_E$, is
	precisely $A$, because $b(x^{i-1}, x^{j-1})=L(x^{i-1}(1-x)^{j-1})=A_{i,j}$.
	(Consequently, $b$ is alternating.)
	Write $u=x(1-x)$, let $F$ be the ordered basis $ (1,u,\dots,u^{m-1},x,xu,\dots,xu^{m-1})$,
	and put $A'=[b]_F$.
	Then $A'=  P^T AP$, where $P$ is the $2m\times 2m$ matrix whose $i$-th column
	is the coefficients of the $i$-th polynomial in $F$.
	As a result, $\Pf(A') = \Pf(A)\det(P)$.
	The top-left $m\times m$-block of $A'$ is $0$, because
	$b(u^{i-1},u^{j-1})=b(u_{i+j-1,i+j-1})=A_{i+j-1,i+j-1}=0$
	for all $i,j\in \{1,\dots,m\}$. 
	Thus, $\Pf(A')=(-1)^{{m\choose 2}} \det(B)$, where $B$
	is the top-right $m\times m$-block of $A'$. Since
	$B=(b(u^{i-1},xu^{j-1}))_{1\leq i,j\leq m}=(L(u_{i+j-1,i+j}))_{i,j}=
	(A_{i+j-1,i+j})_{i,j}$, it is enough
	to show that $\det(P)=(-1)^{m\choose 2}$.
	
	Let   $P'$ be the $2m\times 2m$
	matrix
	whose columns are the coefficients
	of the polynomials $1,x,u,xu,\dots,u^{m-1},xu^{m-1}$.
	Then $P'$ is upper-triangular and its determinant
	is the product of the leading coefficients of $1,x,u,xu,\dots,u^{m-1},xu^{m-1}$,
	which is $1$. Since $P$ is obtained from $P'$ by $ {m\choose 2}$ column swaps,
	it follows that $\det(P)=(-1)^{m\choose 2}$.
\end{proof}

\section{Direct Sum and Tensor Product of Several Vector Bundles}
\label{sec:multi}

In this last section, we consider the number
of generators of   direct sum and tensor product
of  several vector bundles, each having a prescribed rank
and number of generators. In particular, we prove
Theorem~\ref{TH:main-tensor} from the introduction.

We mention that for general operations on several vector bundles,
Corollary~\ref{CR:lower-bound-for-n-essential} and Proposition~\ref{PR:n-essen-crit-multi}
already tell us that in `many' cases, the Basic Bound   
\eqref{EQ:basic_bound_family}
will give us an optimal upper bound on the number of generators.
However,   Corollary~\ref{CR:lower-bound-for-n-essential} does not apply (with arbitrary
ranks)
for the operations we consider in this section.

\medskip

Let $V_1,\dots,V_r/X$ be globally generated vector bundles.
We first show that, as expected, the straightforward upper bound 
\[
\gen(V_1\oplus\dots\oplus V_r)\leq \gen(V_1)+\dots+\gen(V_r)
\]
cannot be improved in general for any prescribed choice of the ranks
and numbers of generators of $V_1,\dots,V_r$.

\begin{prop}\label{PR:dir-sum-diff}
	Let $P_1,\dots,P_r/R$ be the generic family of projective modules
	with $\rank P_i=n_i$ and $\gen(P_i)=n_i+t_i$
	over a field $K$ (see \S\ref{subsec:families}).
	Then
	\[
	\gen(P_1\oplus \dots\oplus P_r)=\sum_{i=1}^r(n_i+t_i).
	\]
\end{prop}

\begin{proof}
	We only need to show that  $
	\gen(P_1\oplus \dots\oplus P_r)\geq \sum_{i=1}^r(n_i+t_i)$.
	Put $t=t_1+\dots+t_r$.
	By Proposition~\ref{PR:Segre_obstruction},
	it is enough to check that $s_{t}(P_1\oplus \dots\oplus P_r)\neq 0$ in $\CH^*R$.
	Since $s_\bullet(P_1\oplus \dots\oplus P_r)=\prod_{i=1}^r s_\bullet(P_i)$,
	we have
	\[
	s_{t}(P_1\oplus \dots\oplus P_r)=\sum_{\substack{m_1,\dots,m_r\geq 0 \\ m_1+\dots+m_r=t}} 
	s_{(m_1)}(P_1)\cdots s_{(m_r)}(P_r)=:(\star).
	\]
	By Proposition~\ref{PR:Chow_ring_of_generic_family}, $s_{(m_1)}(P_1)\cdots s_{(m_r)}(P_r)=0$
	if and only if $m_i>t_i$ for some $i$. This means that $(\star)=s_{t_1}(P_1)\cdots s_{t_r}(P_r)\neq 0$,
	and we are through.
\end{proof}

In the remainder of this section, we consider tensor product.
We prove   Theorem~\ref{TH:main-tensor} from the introduction
by establishing the next two   results.
 
\begin{thm}\label{TH:UB-tensor}
	Let $1\leq n_1\leq n_2\leq \dots\leq n_r $ and $t_1,\dots,t_r\geq 0$ be integers
	($r\geq 2$),
	and let
	$V_1,\dots,V_r/X$ be globally generated vector bundles over a scheme $X$
	such that $\rank V_i=n_i$ and $\gen V_i\leq n_i+t_i$ for all $i=1,\dots,r$.
	Suppose that one of the following hold:
	\begin{enumerate}[(1)]
		\item $X$ is over an infinite field;
		\item $X$ is affine and over a field;
		\item $r=2$ and $X$ has $C_{n_1,\min\{n_1+t_1,n_2+t_2\}}$ (Definition \ref{defn:UB_RingCondition}); or
		\item $n_1=\dots=n_r=1$.
	\end{enumerate}
	Then
	\[
		\gen(V_1\otimes\dots\otimes V_r)\leq n_1\cdots n_r+n_1t_1+\dots+n_{r-1}t_{r-1}+\min\{n_1\cdots n_{r-1},n_r\}t_r.
	\]
\end{thm}

\begin{proof}
	Suppose first that (1) or (2) hold. 
	If $n_r\leq n_1\cdots n_{r-1}$, then the theorem follows from the Basic Bound (Theorem~\ref{TH:basic_bound}(i)--(ii)).
	Assume now that $n_r>n_1\cdots n_{r-1}$.
	Since $\gen(V_r)\leq n_r+t_r$, there is an $\calO_X$-module surjection $\calO_X^{n_r+t_r}\to V_r$.
	Consequently, there is a surjection from $(V_1\otimes \dots\otimes V_{r-1})^{n_r+t_r}\cong
	V_1\otimes \dots\otimes V_{r-1}\otimes \calO_X^{n_r+t_r}$ to $V_1\otimes\dots\otimes V_r$.
	It is therefore enough to prove that
	$\gen ((V_1\otimes \dots\otimes V_{r-1})^{n_r+t_r})\leq n_1\cdots n_r+\sum_{i=1}^{r-1}n_it_i+n_1\cdots n_{r-1}t_{r}$. This follows by applying the Basic Bound
	to the functor $S'(V_1,\dots,V_{r-1})=(V_1\otimes \dots\otimes V_{r-1})^{n_r+t_r}$.
	
	The case where (3) holds is shown similarly. The $\calO_X$-module
	$V_1\otimes V_2$ is a quotient of $V_1^{n_2+t_2}$,
	which by Theorem \ref{thm:UB_DirectSum} can be generated by $n_1(n_2+t_2)+n_1t_1$ elements
	when  $X$ has $C_{n_1,\min\{n_1+t_1,n_2+t_2\}}$.
	
	Finally, suppose (4) holds.
	For an $\cal O_X$-module $V$, let $V[x]$ denote the $\cal O_X$-module of polynomials in $x$
	with coefficients from $V$. If $U$ is another $\cal O_X$-module, then there
	is an $\cal O_X$-bilinear product operation $U[x]\times V[x]\to (U\otimes V)[x]$
	determined by additively extending $u x^i\cdot v x^j=(u\otimes v) x^{i+j}$.
	
	For each $i=1,\dots,r$, let $v_{i0},\dots,v_{it_i}$
	be global sections generating $V_i$, and put 	
	$v_i:=\sum_{j=0}^{t_i} v_{ij} x^j\in\Gamma(X,V_i[x])$.
	Let 
	\[f= v_1v_2\cdots v_r\in (V_1\otimes \dots\otimes V_r)[x] ,\]
	and write $f=\sum_{j=0}^{t_1+\dots +t_r} f_jx^j$ with $f_0,f_1,\dots\in V_1\otimes\dots\otimes V_r$.
	The theorem will follow
	if we prove that $f_0,\dots,f_{t_1+\dots +t_r}$ generate $V_1\otimes\dots\otimes V_r$.
	
	By Proposition~\ref{PR:local_generation}, it is enough to check
	the generation at the residue fields of $X$, so assume henceforth that $X=\Spec K$ for a field
	$K$, and $V_1,\dots,V_r$ are $1$-dimensional vector spaces. 
	In fact,
	we may assume that $V_1=\dots=V_r=K$, and identify $V_1\otimes\cdots\otimes V_r$ with $K$
	via $\alpha_1\otimes\dots\otimes \alpha_r\mapsto \prod_j \alpha_j$. Then $v_1,\dots,v_r\in K[x]$
	and $f$ is the product of $v_1,\dots,v_r$ in $K[x]$. Since the coefficients of $v_i$
	generate $K$ (as a $K$-vector space), $v_i\neq 0$. This holds for every $i$,
	so $f\neq 0$. Thus, there is $j\in\{0,1,\dots,\sum_i t_i\}$ such that $f_j\neq 0$.
	This means that the coefficients of $f$ generate $K$, which is what we want.
\end{proof}

\begin{thm}\label{TH:LB-tensor}
	Let $1\leq n_1\leq n_2\leq \dots\leq n_r $ and $t_1,\dots,t_r\geq 0$ be integers.
	Let $P_1,\dots,P_r/R$ be the generic family of projective modules 
	with $\rank P_i=n_i$ and $\gen P_i\leq n_i+t_i$
	over a field $K$. Then, provided $r\geq 2$,
	\[
	\gen(P_1\otimes\dots\otimes P_r)\geq  n_1\cdots n_r + n_1t_1+\dots + n_{r-1} t_{r-1}+
	\min\{n_1\cdots n_{r-1},n_r\}t_r.
	\]
\end{thm}

\begin{proof}
	Put $m:=n_1t_1+\dots + n_{r-1} t_{r-1}+
	\min\{n_1\cdots n_{r-1},n_r\}t_r$.  

	Suppose first that $n_r\leq n_1\cdots n_{r-1}$.
	Then $n_i\leq \prod_{j\neq i} n_j$ for every $i=1,\dots,r$.
	In this case, the theorem follows from Example~\ref{EX:LB-tensor-essential}.
	In fact, the argument in that example shows more.
	Let
	$g_{n_1,\dots,n_r} =\prod_{i=1}^r (x_{i,1}+\dots+x_{i,n_i})$ be the multisymmetric polynomial of the tensor-product
	functor $T: \VB_{n_1,\dots,n_r}\to \VB_{n_1\cdots n_r}$.
	The example shows that $T$ is $(n_1,\dots,n_r)$-essential, and thus, by
	Theorem~\ref{TH:lower-bound-for-n-essential},
	\[
	(t_1^{n_1},\dots,t_r^{n_r})\in \supp h_{m}\{g_{n_1,\dots,n_r}\}.
	\]
	We shall use this stronger conclusion to prove the remaining case $n_r> n_1\cdots n_{r-1}$.
	
	Suppose henceforth that $n_r> n_1\cdots n_{r-1}$.	
	By Corollary~\ref{CR:pleth-supp-lower-bound}, in order
	to prove the theorem, it is enough to show that 
	$(t_1^{n_1},\dots,t_{r-1}^{n_{r-1}},t_r^{n_1\cdots n_{r-1}})\in \supp h_m\{g_{n_1,\dots,n_r}\}$.
	Observe that $g_{n_1,\dots,n_{r-1},n_r-1}=g_{n_1,\dots,n_r}|_{x_{r,n_r}=0}$.
	Repeated  application of Proposition~\ref{PR:plethysm-zero-sub} now gives
	\[
	\supp h_m\{g_{n_1,\dots,n_r}\}\supseteq
	\supp h_m\{g_{n_1,\dots,n_{r-1},n_r-1}\}
	\supseteq 
	\dots
	\supseteq
	\supp h_m\{g_{n_1,\dots,n_{r-1},n_1\cdots n_{r-1}}\}.
	\]
	By the previous paragraph, the right hand side includes $(t_1^{n_1},\dots,t_{r-1}^{n_{r-1}},t_r^{n_1\cdots n_{r-1}})$, so we are done.
\end{proof}

\begin{remark}\label{RM:Manivel}
	Let $g_{n_1,n_2}=(x_{1,1}+\dots+x_{1,n_1})(x_{2,1}+\dots+x_{2,n_2})\in \Lambda(n_1,n_2)$.
	The Schur-basis expansion of $h_m\{g_{n_1,n_2}\}$ was determined by Manivel  \cite[Thm.~2]{Manivel2012}\footnote{
	This theorem appears only in the {\tt arxiv} version of the paper, and not in the published version. 
}
	and is given as follows:\footnote{
		More precisely, Manivel expressed $ s_m(V_1\otimes V_2)$ in terms of the Schur
	classes of $V_1$ and $V_2$. The statement given here follows by taking $V_1$, $V_2$
	whose Chern roots are algebraically independent up to a sufficiently large degree
	as was done in the proof of Theorem~\ref{TH:Schur_pos}.
	}
	\begin{equation}\label{EQ:Manivel}
		\sum_{m\geq 0} h_m \{g_{n_1,n_2}\}
		=\sum_{\lambda, \mu} Q_{\lambda, \mu}(n_1,n_2) s_\lambda(x_{1,1},\dots,x_{1,n_1})s_\mu(x_{2,1},\dots,x_{2,n_2}),
    \end{equation}
    where 
    \[
        Q_{\lambda, \mu}(n_1,n_2) = \sum_{\nu} c_{\lambda,\mu}^\nu (n_1 \mid \nu - \lambda)(n_2 \mid  \nu - \mu)/h(\nu),
	\]
	$c_{\lambda,\mu}^\nu$ is the  Littlewood--Richardson  coefficient,
	$h(\nu)$ is the product of hook lengths of cells of $\nu$,
	and $
    (e \mid \lambda) := \prod_{(i,j) \in \lambda} (e + j - i)$.
    This formula can be used (repeatedly)  with Corollary~\ref{CR:pleth-supp-lower-bound} to
    prove Theorem~\ref{TH:LB-tensor} when $r=2$ and the equality
    part of Theorem~\ref{TH:main} for $S=(-)^{\otimes k}$; we omit the details.
	It can also be coupled with Theorem~\ref{TH:lower-bound-for-n-essential} to get the following corollary.
\end{remark}

\begin{cor}\label{CR:Z-tensor-power-2}
	Let $m\geq n\geq 1$ be integers and put $t=m-n$.
	Let $X$ be the complex projective subvariety
	of $\BP((\CC^{m})^{\otimes 2})$ consisting of classes  
	of tensors $w\in (\CC^{m})^{\otimes 2}$ that are defined on a $n$-dimensional
	subspace of $\CC^m$. Then $X$ is irreducible of dimension
	$n^2+nt-1$ and degree 
	\[
	\deg X = \sum_{\substack{\lambda, \mu
	\\ |\lambda|+|\mu|=nt}} Q_{\lambda, \mu}(n ,n ) c_{\lambda,\mu}^{(t^n)},
	\]
	with $Q_{\lambda, \mu}(n,n)$ and $c_{\lambda,\mu}^{(t^n)}$ as in Remark~\ref{RM:Manivel}.
\end{cor}

\begin{proof}
	The variety $X$ is $Z(\id^{\otimes 2},n,m)$.
	By Proposition~\ref{PR:n-essen-crit-multi}, the Schur functor $\id^{\otimes 2}=S^{e_1^2}:\vecsp\to\vecsp$
	is $n$-essential, so by Theorem~\ref{TH:lower-bound-for-n-essential},
	$\dim X = n^2+nt-1$ and $\deg X=[s_{(t^n)}]h_{nt}\{(x_1+\dots+x_n)^2\}$.
	The latter can be evaluated using
	\eqref{EQ:Manivel}
	by setting $n_1=n_2=n$ and substituting
	$x_{i,j}=x_j$ for $i\in\{1,2\}$, $j\in \{1,\dots,n\}$.
\end{proof}

\bibliographystyle{amsalpha}
\bibliography{Bibliography}

\end{document}